\documentclass[12pt]{article} 
\usepackage[utf8]{inputenc}
\usepackage[margin=2.0cm]{geometry}
\usepackage{appendix}
\usepackage[inline]{enumitem}
\usepackage{amssymb}
\usepackage{hyperref}
\usepackage{amsmath}
\usepackage[nameinlink]{cleveref}
\usepackage{bbm}
\usepackage{comment}
\usepackage{standalone}
\usepackage{tikz}
\usetikzlibrary{calc}
\usepackage{setspace}
\usepackage{enumitem}
\usepackage{ulem} 
\usepackage{soul}
\allowdisplaybreaks
\usepackage{mathtools}
\usepackage{graphicx}
\usepackage{caption}
\usepackage{ mathrsfs }
\usepackage{pgf}
\usepackage{ dsfont }
\usepackage{amsthm}

\let\originalnewtheorem\newtheorem

\usepackage{thmtools}
\usepackage{thm-restate}

\let\newtheorem\originalnewtheorem
\theoremstyle{definition}
\hypersetup{linktocpage=true}
\newtheorem{theorem}{Theorem}
\numberwithin{theorem}{section}
\newtheorem{lemma}[theorem]{Lemma}
\newtheorem{question}[theorem]{Question}
\numberwithin{equation}{section}
 
\newcommand{\vertiii}[1]{{\left\vert\kern-0.25ex\left\vert\kern-0.25ex\left\vert #1 
    \right\vert\kern-0.25ex\right\vert\kern-0.25ex\right\vert}}
 
\newtheorem{corollary}[theorem]{Corollary}
\newtheorem{prop}[theorem]{Proposition}

\newtheorem{notation}[theorem]{Notation}
\newtheorem{example}[theorem]{Example}
\newtheorem{remark}[theorem]{Remark}
\newtheorem*{remark*}{Remark}
\newtheorem{conjecture}[theorem]{Conjecture}
\newtheorem{definition}[theorem]{Definition}

\newcommand{\R}{\mathbb{R}}
\newcommand{\C}{\mathbb{C}}

\newcommand{\myV}{M}
\newcommand{\dih}[1]{D_{#1}}

\newcommand{\T}[1]{T(#1)}
\newcommand{\sgn}{\text{sgn}}
\newcommand{\V}{\mathbb{V}}
\newcommand{\myalpha}{J}
\newcommand{\mybeta}{S}
\newcommand{\symmetry}{R}
\newcommand{\length}{L}
\newcommand{\myx}{u}
\newcommand{\myy}{v}
\newcommand\restr[2]{{
  \left.\kern-\nulldelimiterspace 
  #1 
  \vphantom{\big|} 
  \right|_{#2} 
  }}

\title{Norm-equilateral polygons in Minkowski planes}
\author{Ricky Hutchins \and Olga Maleva}
\date{}

\begin{document}

\maketitle
\begin{abstract}
	For a norm on the plane and an integer $n\ge3$, we investigate the existence and uniqueness of norm-equilateral $n$-gons inscribed in the unit sphere. We establish general structural properties of the sets of their vertices and the dependence of the edge length on the position of the $n$-gon inside the sphere. These are closely related to classical geometric constants of the space, including the James and Sch\"affer constants. In the case where the unit sphere is a Euclidean regular $m$-gon, we derive a combinatorial criterion that completely characterises those pairs $(n,m)$ for which all inscribed equilateral $n$-gons have the same edge length. For the remaining pairs, we determine the configurations attaining the maximum and minimum possible edge lengths.
	Finally, we present partial results on the edge lengths of inscribed equilateral polygons in $2$-dimensional $\ell_p$ for all $p\in[1,\infty]$.
\end{abstract}

\section{Introduction}\label{section: introduction}

Regular polygons are one of the purest manifestations of symmetry in Euclidean geometry. 
In this paper, we investigate regular polygons for non-Euclidean norms on the plane, where ``regular'' is understood as an equilateral polygon inscribed in the unit sphere of the norm. We also show how this investigation is related to James and Sch\"affer constants, traditionally used to measure uniform non-squareness of a normed space.

A particular case of results presented in this paper concerns inscribing a norm-regular polygon $P_\text{in}$ in another (Euclidean) regular polygon $P_\text{out}$. This question, although similar in nature to
\cite{Wilbrink,Dilworth1,Dilworth2, Nussbaum}, has a different level of complexity since the lengths of sides of $P_\text{in}$ are measured with respect to the norm determined by $P_\text{out}$, and this norm is not Euclidean. In Theorem~\ref{theorem:main} we provide a combinatorial criterion, in terms of the numbers of vertices of $P_\text{in}$ and $P_\text{out}$, for deciding when the edge length of a norm-regular $P_\text{in}$ is the same across all possible configurations of $P_\text{in}$; when this is not the case, we determine which configurations yield the smallest and largest edge lengths of $P_\text{in}$.
In the more general case when $P_\text{out}$ is replaced by an arbitrary norm unit ball $B$, we show in Theorem~\ref{theorem: l_n is 1-Lipschitz} that the edge length $\length_n(x)$ of an $n$-gon $P_\text{in}$ containing $x\in\partial B$ is $1$-Lipschitz continuous on $\partial B$, provided $n\geq 4$ or $n=3$ and $\partial B$ is not a parallelogram. Moreover, for all strictly convex and most of polygonal norms, each individual vertex $x_k$ of such a polygon is a continuous function, see Theorem~\ref{theorem: continuity of x_k} and Question~\ref{qu:uniqueness}\ref{qu:it:uniqueness:i:polygon}, and even $C^r$-smooth if $B$ is strictly convex and $\partial B$ is $C^r$-smooth, see Theorem~\ref{theorem:cr-smooth}.

The study of polygons inscribed in the unit sphere of a planar norm has been a topic of interest in recent decades, see~\cite[Chapter~4]{Thompson} and~\cite{Lv,survery1Mink,survey2Mink,Wu}. Some of  results
are very precise, such as the celebrated result in the planar Minkowski geometry~\cite{Kelly} that for any $x\in\partial B$ there exists a hexagon of edge length $1$ inscribed in $B$ which contains the vertex $x$.
More recently, in~\cite[Lemma~2.4]{Doyle}, this result was extended to show the existence of equilateral $n$-gons which contain a given unit vector $x$ of a Minkowski disk and that the edge length of such polygons is uniquely determined by $x$, in cases of all two-dimensional norms and all $n\ge3$. However, the latter statement is incorrect in full generality, see Remark~\ref{remark: problem with 3-rectilinear} 
of the present paper. The mistake concerning uniqueness of side lengths was addressed in~\cite[Theorem~6]{Wu}, see also Lemma~\ref{lemma: edge length of polygons containing a fixed vector is constant} 
below,
where the equivalence between the uniqueness of the side length $\length_n(x)$ of an inscribed equilateral $n$-gon, containing $x\in\partial B$, and the condition that $n\ge4$ or the norm is non-rectilinear is considered.

Unlike the case of the Euclidean norm,
the function $\length_n$ is not constant even in many standard examples where the unit ball $B$ of the norm is strictly convex, such as the $\ell_p$-norm with $p\in(1,\infty)\setminus\{2\}$, see  
Remark~\ref{rem:lp-nonconstant} and Conjecture~\ref{conj:lp}.
It turns out, however,  that for any \textit{polygonal} norm, $\length_n$ 
is a constant function for infinitely many $n$. 
In Theorem~\ref{theorem:main} we give a complete description of pairs $(n,m)$ where $B$ is a regular $m$-gon and $\length_n$ is a constant function on $\partial B$.

Importantly, in Theorem~\ref{theorem:main} we also identify specific points $x$ of regular polygons $\partial B$ where $\length_n(x)$ attains its minimum and maximum values, in case $L_n$ is not a constant. Such quantities prove useful in a particular case of the Polygon Containment Problem, see~\cite{Chazelle}. 
A simpler case where the two polygons are regular in the Euclidean setting has been considered in~\cite{Dilworth2}. 

The minimum value of $\length_n$ is closely related to the famous Hadwiger's covering problem, or the equivalent Illumination conjecture~\cite{Excursions, CombProb}, when instead of covering the centrally symmetric convex body one is interested in covering its boundary, see~\cite{Bezdek}. Namely, $\min_{x\in\partial B}\length_n(x)$ is exactly twice larger than the minimum positive homothety ratio $\gamma_n$ such that it is possible to cover $\partial B$ by $n$ translations of $\gamma_n B$, see~\cite[Proposition~14]{Lv}. 
Theorem~\ref{theorem:main} identifies the positions of $x\in\partial B$ where this minimum is attained.

We also show that the James and Sch{\"a}ffer constants of the space~\cite{Casini,Gao1,Gao2,Kato_etal}
are the supremum and infimum, respectively, of extreme edge lengths of equilateral quadrilaterals inscribed in planar sections of the unit sphere, see Lemma~\ref{lem:James constant}. 

\section{Inscribed polygons} 
For any given Minkowski plane $X=(\R^2,\|\cdot\|)$, we define $B_X=B_{\|\cdot\|}=\{x\in\mathbb{R}^2:\|x\|\le1\}$ and $\partial B_X=\partial B_{\|\cdot\|}=\{x\in\mathbb{R}^2:\|x\|=1\}$. If it is clear from context, we simply write $B$ and $\partial B$, respectively. 

Let $n\geq 2$ and $P=(x_1,\dots,x_n)\subseteq \partial B^n$ be an $n$-tuple of distinct unit vectors ordered in the anti-clockwise direction. 
For each $1\leq j\leq n$, we say $x_j$ is a \textit{vertex} of $P$, the line segment $[x_j,x_{j+1}]$ is an \textit{edge} of $P$ of \textit{length} $\|x_{j+1}-x_j\|$ (we let $x_{n+1}:=x_1$), and $P$ is a \textit{polygon inscribed in} $X$.

Somewhat abusing notation we sometimes treat $P$ as a set $\{x_1,\dots,x_n\}$ of its vertices, still meaning that the vertices $x_1$ to $x_n$ are ordered in the counter-clockwise direction; 
if $x_j$ is a vertex of $P$ we write $x_j\in P$ and may consider polygons $P\setminus\{x_j\}$, for example. If $P$ is an inscribed polygon such that $|P|=n$, then $P$ is said to be an (inscribed) \textit{$n$-gon}. If $n=3$ or $n=4$ we say that $P$ is a \textit{triangle} or a \textit{quadrilateral}, respectively. 

We say a polygon $Q=(z_1,\dots,z_n)$ is \textit{equivalent} to the polygon $P$, denoted $P\sim_{X} Q$, if the sets of vertices $P$ and $Q$ coincide; this defines an equivalence relation on the collection of all $n$-gons inscribed in $X$, which we denote as $\mathcal{F}_n^{X}$.

We say that $P\in\mathcal{F}_n^X$ is a \textit{$X$-equilateral $n$-gon} if every edge of $P$ has the same length $e_{X}(P)$, i.e. there exists $d>0$ such that $\|x_{i+1}-x_i\|=d$ for every $i=1,\dots,n$. 
Define 
\begin{equation*}
	E_n^{X}:=\left\{P\in\mathcal{F}_n^{X}: P\text{ is an $X$-equilateral $n$-gon}\right\}
\end{equation*}
to be the collection of all equilateral $n$-gons inscribed in $X$. If it is clear from context we simply write $n$-gon, equilateral $n$-gon, $\mathcal{F}_n$, $E_n$ and $e(P)$.

The collection of 
equilateral polygons is non-empty, see Corollary~\ref{corollary: existence of a polygon containing a fixed vector}, and is preserved under linear transformations between Minkowski planes. In the standard Euclidean geometry, i.e. $\|\cdot\|=|\,\cdot\,|$, for each $n\geq 3$ and every $x\in\partial B$ there exists a unique, up to equivalence, $P\in E_n$ such that $x\in P$, and $e(P)=2\sin(\pi/n)$ is constant over all $P\in E_n$. 
This no longer holds for other norms; if, for example,
$\|\cdot\|=\|\cdot\|_\infty$, then both $P=\{(\pm \sigma,\pm(1-\sigma)):\sigma=0,1\}$ and $Q=\{(1,\pm1),(-1,\pm1)\}$
are equilateral quadrilaterals inscribed in $(\mathbb{R}^2,\|\cdot\|_\infty)$, i.e. $P,Q\in E_4$, but $e(P)=1\ne2=e(Q)$.

\begin{notation}\label{notation: theta notation introducing}
	Let $X$ be a Minkowski plane, $z_0$ be the intersection of the boundary $\partial B$ and the positive $x$-axis. Let $\theta:[0,1]\to\partial B$ denote a continuous parametrisation of $\partial B$ in the anticlockwise direction
	such that $\theta(0)=\theta(1)=z_0$.

	For  $x\in\partial B$, let $\tau_x\in[0,1)$ be such that $\theta(\tau_x)=x$, then define  $\theta_x(t)=\theta(\tau_x+t\pmod1)$, $t\in[0,1]$ to be the parametrisation of $\partial B$ which starts and ends at $x$, i.e. $\theta_x(0)=\theta_x(1)=x$. 
	
	Finally, for $y\in\partial B$ let $t_y\in(0,1]$ be such that $y=\theta_x(t_y)$, then let $\langle x,y\rangle_{X}=\theta_x(\langle 0,t_y\rangle)$ denote respective arcs of $\partial B$ formed by $x$ and $y$, starting at $x$ and traversed in the anticlockwise direction towards $y$ which may or may not include end points depending on whether we write $[x,y]_{X}$, $(x,y)_{X}$, etc. Note that this way we have, for example, that $[x,x]_{X}=\partial B$, $(x,x)_{X}=\partial B\setminus\{x\}$ and, for any $P=(x_1,\dots,x_n)\in\mathcal F_n^{X}$, $x_i\in(x_{i-1},x_{i+1})_{X}$ for all $1\le i\le n$, where $x_0=x_n$ and $x_{n+1}=x_1$.
	
	We also remark that the sets $\langle x,y\rangle_X$ are independent of the specific continuous parametrisation $\theta$ chosen beforehand.
\end{notation}

The following simple
yet very useful geometric lemma focuses on the underlying symmetry of inscribed arcs.

\begin{lemma}\label{lemma: arc lemma}
	Let $X$ be a Minkowski plane and $x,y,v\in\partial B$ be distinct. Then
	\begin{enumerate}[label=(\roman*)]
		\item $x\in (v,-v)_{X}$ if and only if $v\in (-x,x)_{X}$. \label{part: arc lemma part i}
		\item $x\in (y,v)_{X}$ if and only if $v\in (x,y)_{X}$\label{part: arc lemma part iii}
		and if and only if $-x\in (-y,-v)_{X}$.\label{part: arc lemma part iv}
		\item\label{part: arc lemma part new}
		If $x\in (y,-x)_{X}$ then $x\in(y,-y]_{X}$.
	\end{enumerate}
\end{lemma}

\begin{proof}
	Part~\ref{part: arc lemma part i}  of the present lemma follows from Notation~\ref{notation: theta notation introducing}. 
	
	For~\ref{part: arc lemma part iii}, suppose that $x\in (y,v)_{X}$. Given $\theta_y:[0,1]\to\partial B$, find $t_z\in (0,1)$ such that $\theta_y(t_z)=z$ for $z\in\{v,x\}$. Since $x\in (y,v)_{X}$ and $v\neq y$, note $0<t_x<t_v<1$. In particular, as $\theta_y(1)=y$, this implies $v=\theta_y(t_v)\in \left(\theta_y(t_x),\theta_y(1)\right)_{X}=(x,y)_{X}$, the middle statement of~\ref{part: arc lemma part iii}.
	The reverse direction follows by the arbitrariness of $x,y,v$. 
	The last condition of~\ref{part: arc lemma part iv} follows by the central symmetry of $\partial B$.  
	
	For~\ref{part: arc lemma part new}, assume $x\in (y,-x)_{X}\setminus (y,-y]_{X}$, then $x\in(-y,y)_{X}$, so $-x\in (y,-y)_{X}$ by~\ref{part: arc lemma part iii}. Hence $x\in(y,-x)_{X}\subseteq(y,-y)_{X}\subseteq(y,-y]_{X}$, a contradiction. 
\end{proof}

The following result, referred to as the Monotonicity Lemma, is attributed to many different authors, for example~\cite{AlonsoBenitez, Grunbaum, survery1Mink,Schaeffer, Thompson}. Following~\cite[Proposition~31]{survery1Mink}, we apply this specifically to unit vectors and include both a second application of the Monotonicity Lemma, now traversing the unit disc in the `reverse' direction, and also explicitly consider the boundary cases. 

\begin{lemma}\label{lemma: distance function around boundary in non-decreasing}
	Let $X$ be a Minkowski plane, $x\in\partial B$, $y\in (x,-x]_{X}$ and $w=\frac{y-x}{\|y-x\|}\in\partial B$. If $z\in (x,y)_{X}$, then $\|x-z\|\leq \|x-y\|$ with equality if and only if $\left[w,z\right]\subseteq\partial B$.
	Moreover, $\|y-z\|\leq \|y-x\|$ with equality if and only if $\left[-w,z\right]\subseteq\partial B$. 
\end{lemma}

\begin{proof}
	The case when $y\neq -x$ is given by~\cite[Proposition~31]{survery1Mink}. 
	Suppose now that $y=-x$, then $\|x-y\|=2$ and $w=-x=y$. If $\|x-z\|=2$ let $s\in (z,y)_{X}$ be arbitrary. Thus, by considering the triple $(x,z,s)$, $2\geq \|x-s\|\geq \|x-z\|\geq 2$ and so $\|x-z\|=\|x-s\|$. Therefore, $[(s-x)/\|s-x\|,z]\subseteq \partial B$. As $z$ is fixed and $\partial B$ is closed, $[w,z]\subseteq \partial B$. 
	
	Suppose now that $y=-x$ and $[w,z]=[y,z]\subseteq \partial B$. Let $s=(y+z)/2\in [y,z]$ and so $\|s\|=1$. Hence, $\|y-x\|=2=\|s-(-s)\|=\|z+y\|=\|z-x\|$. Therefore, in either case $\|x-z\|=\|x-y\|$ if and only if $[w,z]\subseteq \partial B$.
	
	For the other inequality, 
	consider the Minkowski plane $\overline{X}=(\mathbb{R}^2,\|\cdot\|_{\overline{X}})$ where $\|x\|_{\overline{X}}:= \|\symmetry(x)\|$ for $\symmetry(\begin{smallmatrix} a \\ b \end{smallmatrix})=(\begin{smallmatrix} a \\ -b \end{smallmatrix})$, a reflection in the $x$-axis.
	As $z\in (x,y)_{X}$ note $\symmetry(z)\in (\symmetry(y),\symmetry(x))_{\overline{X}}$ and so $\|y-z\|_{X}=\|\symmetry(y)-\symmetry(z)\|_{\overline{X}}\leq\|\symmetry(y)-\symmetry(x)\|_{\overline{X}}=\|y-x\|_{X}$. Moreover, $\|y-z\|_{X}=\|y-x\|_{X}$ if and only if $\|\symmetry(y)-\symmetry(z)\|_{\overline{X}}=\|\symmetry(y)-\symmetry(x)\|_{\overline{X}}$, hence if and only if $[-\symmetry(w),\symmetry(z)]\subseteq \partial B_{\overline{X}}$. Therefore, $\|y-x\|_X=\|y-x\|_X$ if and only if $[-w,z]\subseteq \partial B$. 
\end{proof}

\begin{lemma}\label{lemma: arc trapped}
	Let $X$ be a Minkowski plane, $x\in\partial B$ and $w\in (x,-x]_{X}$. If $y,z\in (x,w)_{X}$ with $y\in (x,z)_{X}$, then $\|x-w\|\geq \|y-z\|$. Further, if $\|x-w\|=\|y-z\|$, then $[x,y],[z,w]\subseteq \partial B$.
\end{lemma}

\begin{proof} 
	Observe  $z\in (x,-x)_{X}$ implies $x\in (-z,z)_{X}$ by Lemma~\ref{lemma: arc lemma}\ref{part: arc lemma part i}, so $\|x-w\|\geq \|x-z\|\geq\|y-z\|$ by Lemma~\ref{lemma: distance function around boundary in non-decreasing}.
	
	If $\|x-w\|=\|y-z\|$, then $\|z-\eta\|=\|z-x\|$ for every $\eta\in [x,y)_{X}$ by Lemma~\ref{lemma: distance function around boundary in non-decreasing}, thus $\left[p,\eta\right]\subseteq \partial B$ where $p=(x-z)/\|x-z\|$. As $p$ is fixed, $[x,y]\subseteq \partial B$. 
	Observing $\|y-w\|=\|y-\eta\|$ for each $\eta\in (z,w]_{X}$, one gets
	$[z,w]\subseteq \partial B$ as above. 
\end{proof}

\begin{remark}
	Following Lemma~\ref{lemma: arc trapped} observe that $[x,y],[z,w]\subseteq \partial B$ is not sufficient to conclude that $\|x-w\|=\|y-z\|$. Indeed, consider $\|(x,y)\|=\max(|x|,|y|,|x-y|)$ and $x=(1,1)$, $y=(0,1)$, $z=(-1,0)$ and $w=(-1,-1)$. Then $[x,y],[z,w]\subseteq \partial B$, but $\|x-w\|=2$ and $\|y-z\|=1$.
\end{remark}

As an immediate consequence of Lemma~\ref{lemma: distance function around boundary in non-decreasing}, we obtain the following minimality constraints for the edge lengths of inscribed polygons. 

\begin{corollary}\label{corollary: distance two implication result}
	Let $X$ be a Minkowski plane, $n\geq 3$ and $P=(x_1,\dots,x_n)\in\mathcal{F}_n^{X}$. 
	\begin{enumerate}[label=(\roman*)]
		\item\label{eq:i} 
		\label{corollary: minimum is attained for adjacent edge}
		For each $j\in\{1,\dots,n\}$, we have $\min\{\|x_{j+1}-x_{j}\|,\|x_{j-1}-x_{j}\|\}=\min_{i\neq j}\|x_i-x_j\|$. 	
		\item\label{eq:ii} If $P\in E_n^{X}$, then $\|x_i-x_j\|\ge e(P)$ for all $i\ne j$. 
		\item\label{eq:iii} If $P\in E_n^{X}$ and $x_2,\dots,x_n\in[-x_1,x_1)_{X}$ 
		or if $P\in E_n^{X}$ and $e(P)=2$, then $\|x_i-x_j\|=e(P)$ for all $i\ne j$.
	\end{enumerate}
\end{corollary}
\begin{proof}
	\ref{eq:i} Consider whether $x_i$ belongs to $(x_j,-x_j]_{X}$ or $(-x_j,x_j)_{X}$. By Lemma~\ref{lemma: distance function around boundary in non-decreasing} we get in either case $\|x_i-x_j\|\ge \min\{\|x_{j+1}-x_{j}\|,\|x_{j-1}-x_{j}\|\}$; 
	\ref{eq:ii} follows from~\ref{eq:i}; \ref{eq:iii} follows from~\ref{eq:ii} and Lemma~\ref{lemma: arc trapped}. 
\end{proof}

The following class of planar norms often behave in an exceptional way, see, for example, \cite{Hadwiger2,Levi}.

\begin{definition}\label{def:rectilinear}
	A Minkowski plane $X$, and its norm $\|\cdot\|$, is called \textit{rectilinear} if $\partial B$ is a parallelogram; 
	$(n,\|\cdot\|)$ and $(n,X)$ are referred to as an \textit{$n$-rectilinear pair} if $n\geq 3$ and $\|\cdot\|$ is rectilinear. 
\end{definition}

\begin{lemma}\label{lemma: equilateral triangle in one half implies rectilinear}
	Let $X$ be a Minkowski plane and $P=(a,b,c)\in E_3^{X}$. If there exists $x\in \partial B$ such that $[a,c]_{X}\subseteq [x,-x]_{X}$, then $X$ is rectilinear, 
	i.e.\ $\partial B$ is a parallelogram, and $b$ is a vertex of $\partial B$. 
\end{lemma}

\begin{proof}
	Note $[a,c]_{X}\subseteq [x,-x]_{X}$ implies $[a,c]_{X}\subseteq [a,-a]_{X}$, so without loss of generality consider when $x=a$. Since $c\in(a,-a]_{X}$ and $b\in(a,c)_{X}$, by Monotonicity Lemma~\ref{lemma: distance function around boundary in non-decreasing} applied to $(x,y,z)=(a,c,b)$, 
	since $\|a-b\|=\|a-c\|\ne0$ it follows that $\partial B$ contains the straight line segment $[v,b]$ where $v=(c-a)/\|c-a\|$. Similarly, $[-v,b]\subseteq \partial B$, as $\|c-b\|=\|c-a\|$. 
	
	Since $[v,b],[-v,b]\subseteq \partial B$ observe that $b\neq \pm v$ as otherwise $0\in[v,-v]\subseteq \partial B$. Now, by central symmetry, $[-v,-b],[v,-b]\subseteq \partial B$. So $\partial B$ is a parallelogram with vertices $v,-v,b,-b$, i.e. $X$ is rectilinear and $b$ is a vertex of $\partial B$. 
\end{proof}

\begin{lemma}\label{lemma: two polygons which spread with min smaller than max, then we have specific regions}
	Let $X$ be a Minkowski plane and $n\geq 3$. Suppose polygons $P=(x_1,\dots,x_n)$ and $Q=(y_1,\dots,y_n)$ share a common vertex $x_1=y_1$. If
	\begin{enumerate}[label=(\alph*)] 
		\item\label{eq:item:a} 
		$x_{k+1}\in (x_k,-x_k]_{X}$ and $y_{k+1}\in (y_k,-y_k]_{X}$ for each $1\le k\le n-1$; and 
		\item\label{eq:item:b} 
		$\max_{1\leq k\leq n-1}\|x_{k+1}-x_k\|<\min_{1\leq k\leq n-1}\|y_{k+1}-y_k\|$
	\end{enumerate}
	then $x_k\in (x_1,y_k)_{X}$ for each $2\le k \le n$. 
\end{lemma}

\begin{proof}
	Since $x_1=y_1$ note by~\ref{eq:item:a} that $x_2,y_2\in (x_1,-x_1]_{X}$. Since 
	$\|x_2-x_1\|_{X}
	<\|y_2-y_1\|_{X}=\|y_2-x_1\|_{X}$,
	by~\ref{eq:item:b}, 
	we get $x_2\in (x_1,y_2)_{X}$, 
	by
	the Monotonicity Lemma~\ref{lemma: distance function around boundary in non-decreasing}. 
	
	Suppose $x_k\in (x_1,y_k)_{X}$ for some $k\in\{2,\dots,n-1\}$.
	If $x_{k+1}\in (x_1,y_k)_{X}$ too, then $x_{k+1}\in(x_1,y_k)_{X}\subseteq (x_1,y_{k+1})_{X}$. If, on the other hand, $x_{k+1}\notin (x_1,y_k)_{X}$, then $y_k\in(x_k,x_{k+1}]_{X}\subseteq(x_k,-x_{k}]_{X}$, where the latter inclusion follows by~\ref{eq:item:a}. Thus by~\ref{eq:item:b}  it is impossible to have $y_{k+1}\in (x_k,x_{k+1}]_{X}$ by Lemma~\ref{lemma: arc trapped}, therefore $x_{k+1}\in (x_1,y_{k+1})_{X}$ in this case too.
\end{proof}

The notion of \textit{acute visibility} introduced in the next definition makes it impossible for a polygon to be a subset of a half of the unit sphere. 
To motivate the nomenclature, recall that in the Euclidean plane, for every vertex $v$ of an equilateral polygon, the side originating at $v$ forms an acute angle with the normal to the straight line that passes through both the origin and $v$. 
This concept has been considered implicitly in the proof of~\cite[Theorem~6]{Wu}, where the authors show the equivalence of the `minor arcs' and `directed arcs' for equilateral $n$-gons with $n\geq 4$, for exact definitions refer to~\cite[p. 140]{Wu} and~\cite[p. 145]{Wu}, respectively. Below in Lemma~\ref{lemma: all equilateral polygons have acute visibility} we show all equilateral polygons in a Minkowski plane $X$ possess such a property, provided $(n,X)$ is not a $3$-rectilinear pair.

\begin{definition}\label{def:actute visibility equiv}
	Let $X$ be a Minkowski plane, $n\geq 3$ and $P=(x_1,\dots,x_n)\in\mathcal{F}_n^{X}$. We say $P$ 
	has \textit{acute visibility} if
	$x_{k+1}\in(x_k,-x_k]_{X}$ for every $1\le k\le n$.
\end{definition}

\begin{remark}\label{remark: problem with 3-rectilinear}
	It is easy to construct an example of an equilateral triangle inscribed in a rectilinear norm which does not have acute visibility. Indeed, if $\|\cdot\|=\|\cdot\|_\infty$, for every $c\in [0,1)$, let
	$T_c=(x_1(c),x_2,x_3(c))=((1,c),(1,1),(c,1))$. Then $T_c\in E_3$ are all equilateral  with $e(T_c)=1-c$, however 
	$x_1(c)\notin(x_3(c),-x_3(c)]_{X}$. A similar construction works in any rectilinear norm.
\end{remark}

\begin{lemma}\label{lemma: all equilateral polygons have acute visibility}
	Let $X$ be a Minkowski plane and $n\geq 3$ be such that $(n,X)$ is not a $3$-rectilinear pair. If $P\in E_n^{X}$, then $P$ has acute visibility.
\end{lemma}

\begin{proof}
	Suppose 
	$x_{m+1}\notin(x_m,-x_m]_{X}$
	for some $m$; without loss of generality we may assume $m=1$, then $x_k\in [x_2,x_1]_{X}\subseteq[-x_1,x_1]_{X}$ for all $1\le k\le n$. Together with $P\in E_n^{X}$ this implies,
	by  Corollary~\ref{corollary: distance two implication result}\ref{eq:iii},  
	that $\|x_j-x_k\|=\|x_2-x_1\|=e(P)$ whenever $j\ne k$. Thus $Q_j=(x_2,x_j,x_1)\in E_3^{X}$ for each $3\le j\le n$ and $[x_2,x_1]_{X}\subseteq [-x_1,x_1]_{X}$. Hence, by Lemma~\ref{lemma: equilateral triangle in one half implies rectilinear}, $X$ is rectilinear and $x_j$ is a vertex of $\partial B$ for all $3\le j\le n$. 
	
	Thus $(n,X)$ is an $n$-rectilinear pair, so  
	$n\ge4$. Therefore, $x_3\ne x_4$ are vertices of $\partial B$ thus $e(P)=2$. Since $x_1,x_2\in [x_2,x_1]_{X}\subseteq [-x_1,x_1]_{X}$ and $\|x_i-x_j\|=2$ for $i\in\{1,2\}$ and $j\in\{3,4\}$, this implies both $x_1,x_2$ are vertices of $\partial B$ too, a contradiction.
\end{proof}

\begin{remark}\label{remark: strict acute visibility for equilaterals}
	We remark that 
	in the premises of Lemma~\ref{lemma: all equilateral polygons have acute visibility} a stronger conclusion may be made:
	any
	$P=(x_1,\dots,x_n)\in E_n^{X}$ has \textit{strict} acute visibility, namely, $x_{k+1}\in(x_k,-x_k)_{X}$ for every $1\le k\le n$.

	By Lemma~\ref{lemma: all equilateral polygons have acute visibility}, it is enough to show $x_2\neq -x_1$ for any $P\in E_n$. If $x_2=-x_1$, then $e(P)=2$ and $Q=(x_1,x_2,x_3)\in E_3$ by Corollary~\ref{corollary: distance two implication result}\ref{eq:iii} with $Q\subseteq [-x_1,x_1]_{X}$. Thus $B$ is rectilinear by Lemma~\ref{lemma: equilateral triangle in one half implies rectilinear}.
	Moreover, if $n>3$ then  
	Lemma~\ref{lemma: equilateral triangle in one half implies rectilinear} implies that $x_3\ne x_4$ are vertices of the parallelogram $\partial B$,
	and $\|x_i-x_j\|=2$ for all $1\le i\ne j\le 4$ by
	Corollary~\ref{corollary: distance two implication result}\ref{eq:iii}. Such configuration is impossible with $x_1=-x_2$. 
\end{remark}

In the next lemma we show that when a vertex of a polygon satisfying the acute visibility property is perturbed to within a given neighbourhood, the new polygon maintains acute visibility.

\begin{lemma}\label{lemma: perturbation to preserve acute visibility}
	Suppose $X$ is a Minkowski plane, $n\geq 3$ and $P=(x_1,\dots,x_n)\in F_n^{X}$ has acute visibility.
	Then $Q_y:=(y,x_2,\dots,x_n)\in\mathcal{F}_n^{X}$ has acute visibility for each $y\in (x_n,-x_n]_{X}\cap[-x_2,x_2)_{X}$. 
\end{lemma}

\begin{proof}
	Fix $y\in U=:(x_n,-x_n]_{X}\cap[-x_2,x_2)_{X}$. To verify $Q_y$ has acute visibility via Definition~\ref{def:actute visibility equiv}, it suffices to show that $y\in (x_n,-x_n]_{X}$ and $x_2\in (y,-y]_{X}$.
	The latter follows by Lemma~\ref{lemma: arc lemma}\ref{part: arc lemma part i},\ref{part: arc lemma part iv}.
\end{proof}

\begin{lemma}\label{lemma: acute visibility and share vertex implies min less than max}
	Let $X$ be a Minkowski plane and $n\geq 3$. If $P=(x_1,\dots,x_n),Q=(y_1,\dots,y_n)\in\mathcal{F}_n^{X}$ both have acute visibility and share a common vertex,
	then 
	\begin{equation*}
		\min\limits_{1\leq i\leq n}\|y_{i+1}-y_i\|\leq \max\limits_{1\leq i\leq n}\|x_{i+1}-x_i\| 
		\qquad\text{and} \qquad 
		\min\limits_{1\leq i\leq n}\|x_{i+1}-x_i\|\leq \max\limits_{1\leq i\leq n}\|y_{i+1}-y_i\|. 
	\end{equation*}
\end{lemma}

\begin{proof}
	It suffices to prove that $d^-(Q):=\min\limits_{1\leq i\leq n}\|y_{i+1}-y_i\|\leq \max\limits_{1\leq i\leq n}\|x_{i+1}-x_i\|=:d^+(P)$. Suppose, for a contradiction, $d^-(Q)>d^+(P)$.
	Let $P=(x_1,\dots,x_n)$ and $Q=(y_1,\dots,y_n)$ where $x_1=y_1$. From the acute visibility of $P$ and $Q$ we deduce that condition~\ref{eq:item:a} of Lemma~\ref{lemma: two polygons which spread with min smaller than max, then we have specific regions} is satisfied, and, from $d^-(Q)>d^+(P)$, that condition~\ref{eq:item:b} of Lemma~\ref{lemma: two polygons which spread with min smaller than max, then we have specific regions} is also satisfied. 
	Hence by Lemma~\ref{lemma: two polygons which spread with min smaller than max, then we have specific regions}, 
	$x_n\in (y_1,y_n)_{X}$, implying $y_n\in (x_n,y_1)_{X}$ by Lemma~\ref{lemma: arc lemma}\ref{part: arc lemma part iii}. Also, since $P$ and $Q$ have acute visibility, by Definition~\ref{def:actute visibility equiv}, $x_1=y_1\in (x_n,-x_n]_{X}\cap(y_n,-y_n]_{X}$. Thus, by Lemma~\ref{lemma: arc lemma}\ref{part: arc lemma part i}, $x_n,y_n\in [-y_1,y_1)_{X}$. Hence $x_n,y_n\in [x_n,y_1)_{X}\cap [-y_1,y_1)_{X}$, which implies $\|y_1-y_n\|\leq \|y_1-x_n\|$ by the Monotonicity Lemma~\ref{lemma: distance function around boundary in non-decreasing}. Therefore, we get a contradiction, since
	\begin{equation*}
		d^+(P)<d^-(Q)\leq \|y_n-y_1\|\leq \|x_n-y_1\|=\|x_n-x_1\|\leq d^+(P).\qedhere 
	\end{equation*} 
\end{proof}

The following strengthens and corrects~\cite[Lemma~9]{Lv}. Specifically, Corollary~\ref{corollary: min and max of inscribed versus equilateral} fails without the assumption of acute visibility of $Q$, even for strictly convex and smooth norms $\|\cdot\|$.
Indeed, there exist triangles inscribed in the Euclidean circle with all edge lengths less than 
$\sqrt{3}$, the edge length of the inscribed (Euclidean) equilateral triangle. Moreover, to ensure that all inscribed polygons have acute visibility Corollary~\ref{corollary: min and max of inscribed versus equilateral} works only for non $3$-rectilinear pairs. Otherwise, if $X$ is $3$-rectilinear (and without loss of generality, letting $\|\cdot\|=\|\cdot\|_\infty$), $Q=((1,1),(-1,1),(0,-1))$ and $P=T_c$ be as in Remark~\ref{remark: problem with 3-rectilinear} then $d^-(Q)>e(T_c)$. 

\begin{corollary}\label{corollary: min and max of inscribed versus equilateral}
	Let $X$ be a Minkowski plane,  $n\geq 3$ be such that $(n,X)$ is not a $3$-rectilinear pair and let $Q\in\mathcal{F}_n^{X}$ have acute visibility. If $P\in E_n^{X}$ shares a vertex with $Q$, then $d^-(Q)\leq e(P)\leq d^+(Q)$, where $d^-(Q)$ and $d^+(Q)$ denote the smallest and largest edge length of $Q$. 
\end{corollary}

\begin{proof}
	By Lemma~\ref{lemma: acute visibility and share vertex implies min less than max}, $e(P)=d^+(P)\geq d^-(Q)$ and $e(P)=d^-(P)\leq d^+(Q)$. 
\end{proof}

To finish this section, we consider what happens when two equilateral polygons have edges which `overlap', proving in Lemma~\ref{lem:polygon uniqueness property} that no such overlap can exist for a specific class of Minkowski planes. 

\begin{corollary}\label{corollary: trapped arc for equilateral polygons}
	Let $X$ be a Minkowski plane, $n\geq 3$ be such that $(n,X)$ is not a $3$-rectilinear pair and let $P=(x_1,\dots,x_n)\in E_n^{X}$ and $Q=(y_1,\dots,y_n)\in E_n^{X}$. 
	If $x_k,x_{k+1}\in (y_j,y_{j+1})_{X}$ for some $1\leq j,k\leq n$, then $e(P)=e(Q)$. 
\end{corollary}

\begin{proof}
	Applying Lemma~\ref{lemma: arc trapped} to 	$(x_k,x_{k+1})_{X}\subseteq (y_j,y_{j+1})_{X}\subseteq (y_j,-y_j]_{X}$, where the last inclusion follows from  Lemma~\ref{lemma: all equilateral polygons have acute visibility}, we note $e(P)\leq e(Q)$.
	
	Since both $P$ and $Q$ have equal number of vertices and $|(y_j,y_{j+1})_X\cap P|\ge2$, by the pigeonhole principle, there exists $j'$ such that $(y_{j'},y_{j'+1})_X\cap P=\emptyset$, i.e.\ $y_{j'},y_{j'+1}\in (x_{k'},x_{k'+1})_X$ for some $k'$. From above, the latter implies $e(Q)\le e(P)$.
\end{proof}

In later sections we show that many Minkowski planes satisfy the following uniqueness property. For more details see Lemma~\ref{lemma: edge length of polygons containing a fixed vector is constant}, Question~\ref{qu:uniqueness}\ref{qu:it:uniqueness:i:polygon}, Corollary~\ref{cor:m=4, n-uniqueness of polygon} and Proposition~\ref{prop: difference between edges for P0}.

\begin{definition}\label{def:polygon uniqueness property}
	We say that a Minkowski plane $X$ has the \textit{$n$-gon uniqueness property}, for some $n\geq 3$, if whenever $P,Q\in E_n^{X}$ and $P\cap Q\neq \emptyset$, then $P\sim_{X}Q$. 
\end{definition}

\begin{remark}\label{remark: 3-rectilinear pair cannot have 3-non u.p}
Corollary~\ref{corollary: trapped arc for equilateral polygons} cannot hold true for $3$-rectilinear pairs and any $3$-rectilinear pair cannot have the $3$-gon uniqueness property. As in Remark~\ref{remark: problem with 3-rectilinear} for every $c\in [0,1)$, let $T_c=(x_1(c),x_2,x_3(c))=((1,c),(1,1),(c,1))\in E_3^{\|\cdot\|_\infty}$. Observe for $0\leq c<c'<1$ that $(x_2(c'),x_3(c'))_X\subseteq (x_2(c),x_3(c))_X$, but $e(T_{c'})<e(T_c)$. 
\end{remark}

\begin{lemma}\label{lem:polygon uniqueness property}
	Let $X$ be a non-rectilinear Minkowski plane which has the $n$-gon uniqueness property for some $n\geq 3$ and 
	$P,Q\in E_n^{X}$ with $P\not\sim_{X}Q$.
	Then $|P\cap (y_j,y_{j+1})_{X}|=|Q\cap (x_j,x_{j+1})_{X}|=1$ for every $1\leq j\leq n$, where $P=(x_1,\dots,x_n)$ and $Q=(y_1,\dots,y_n)$.  
\end{lemma}

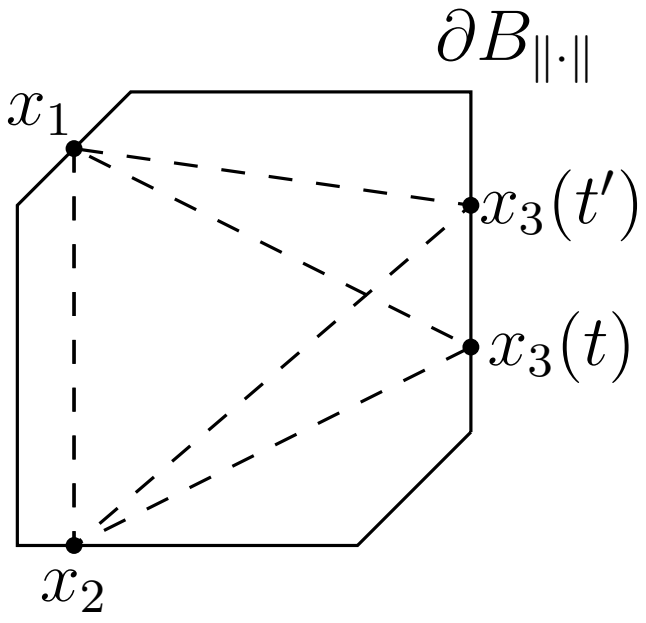
\begin{figure}[ht]
	\begin{center}
		        \begin{tikzpicture}
            \coordinate (A) at (1,-1/2); 
            \coordinate (B) at (1,1); 
            \coordinate (C) at (-1/2,1); 
            \coordinate (D) at (-1,1/2); 
            \coordinate (E) at (-1,-1); 
            \coordinate (F) at (1/2,-1); 
            \coordinate (O) at (0,0);
            \draw (A)--(B)--(C)--(D)--(E)--(F)--(A); 
\node at (B)[shift={(0.2,0.2)}, scale=0.75]{$\partial B_{\|\cdot\|}$};            
            \coordinate (G) at (-3/4,3/4);
            \coordinate (H) at (-3/4,-1); 
            \coordinate (I) at (1,-1/8);
            \coordinate (J) at (1,1/2);
                \foreach \n in {(G),(H),(I),(J)}
                    \node at \n[circle, fill, inner sep=0.75pt]{}; 
            \foreach \n in {(I),(J)}
                \draw[dashed] (G)--(H)--\n--(G); 
            \node at (G)[shift={(-0.15,0.15)}, scale=0.75]{$x_1$}; 
            \node at (H)[shift={(0,-0.2)}, scale=0.75]{$x_2$};
            \node at (I)[shift={(0.4,0)}, scale=0.75]{$x_3(t)$}; 
            \node at (J)[shift={(0.4,0)},scale=0.75]{$x_3(t')$}; 
        \end{tikzpicture}
	\end{center}
	\caption{Example of two non-equivalent equilateral triangles inscribed in a non-rectilinear norm}
	\label{fig:non-uniqueness in skewed hexagon}
\end{figure}

\begin{proof}
	For each $1\leq j\leq n$, let $c_j:=|Q\cap (x_j,x_{j+1})_{X}|$ be the number of vertices of $Q$ in $(x_j,x_{j+1})_X$. Note that $P\cap Q=\emptyset$ as $X$ has the $n$-gon uniqueness property and $P\not\sim_{X}Q$. Therefore it is enough to show that $c_j=1$ for each $1\le j\le n$. 
	
	Assume this is not satisfied, then 
	$\max_{1\le j\le n} c_j	\geq 2$ and so $e(P)=e(Q)$ from Corollary~\ref{corollary: trapped arc for equilateral polygons}. 
	Since $X$ is not rectilinear, we conclude, by Lemma~\ref{lemma: arc trapped}, Lemma~\ref{lemma: equilateral triangle in one half implies rectilinear} and Lemma~\ref{lemma: all equilateral polygons have acute visibility}, that $c_j\leq 2$ for all $1\leq j\leq n$, thus $2\in\{c_j\colon 1\le j\le n\}\subseteq\{0,1,2\}$. Since $|Q|=|P|$, note that $c_j=0$ for some $1\le j\le n$. By relabelling indices if required, we may assume that $c_n=2$, $y_n,y_1\in(x_n,x_1)_{X}$, $c_k=0$ for some $1\le k\le n-1$ and $c_j=1$ whenever $1\le j\le k-1$. Hence $x_k,x_{k+1}\in(y_k,y_{k+1})_{X}$.
	This implies 
	that
	$e(Q)=\|y_n-y_1\|\le\|x_n-y_1\|\le\|x_n-x_1\|=e(P)$ and 
	$e(P)=\|x_k-x_{k+1}\|\le\|y_k-x_{k+1}\|\le\|y_k-y_{k+1}\|=e(Q)$, so $W=(y_1,\dots,y_k,x_{k+1},\dots,x_n)\in E_n^{X}$ and $W\not\sim_{X}P$, as $x_n\in P\cap W$ and $y_1\notin P$, a contradiction with the $n$-gon uniqueness property.
\end{proof}
We are now able to deduce the following corollary, if we identify the given Minkowski plane with the complex plane and consider the arguments of vertices of these equilateral inscribed polygons.
\begin{corollary}\label{cor:increasing arg for equilateral polygons}
	Let $X$ be a non-rectilinear Minkowski plane which has the $n$-gon uniqueness property for some $n\geq 3$. Let
	$P=(x_1,\dots,x_n),Q=(y_1,\dots,y_n)\in E_n^{X}$ be such that 
	\begin{equation*}
		-\pi\le\arg x_1<\arg x_2<\dots<\arg x_n<\pi 
		\quad\text{and}\quad 
		\arg x_1<\arg y_1<\arg x_2.
	\end{equation*}
	Then 
	\begin{enumerate}
		\item 
		$\arg x_k<\arg y_k<\arg x_{k+1}$ for all $1\le k\le n$, considering the continuous branch of the argument with $\arg x_1$ as the initial value.
		\item 
		$\arg (x_{k+1}-x_k)\le\arg (y_{k+1}-y_k)$
		for all $1\le k\le n$, considering the continuous branch of the argument with $\arg (x_2-x_1)$ as the initial value. 
	\end{enumerate}
\end{corollary}
\begin{proof}
	While (1) follows directly from Lemma~\ref{lem:polygon uniqueness property}, we note for (2) that $|u||v|\sin(\arg v-\arg u)=\det(u;v)$ for any $u,v\in\C$ and therefore we verify increasing of the argument as follows:
	\begin{align*}
		\det(x_{k+1}-x_k;y_{k+1}-y_k)
		&=\det(x_{k+1}-x_k;y_{k+1}-x_k)-
		\det(x_{k+1}-x_k;y_k-x_k)\\
		&=\det(x_{k+1}-x_k;y_{k+1}-x_k)+
		\det(y_k-x_k;x_{k+1}-x_k)\ge0,
	\end{align*}
	using the convexity of the unit ball $B_X$ and $\arg y_k<\arg x_{k+1}<\arg y_{k+1}$. 
\end{proof}
\begin{remark}\label{rem:no uniqueness property}
	Observe that if a non-rectilinear Minkowski plane does not satisfy the $n$-gon uniqueness property, then the conclusion of Lemma~\ref{lem:polygon uniqueness property} may no longer hold.
	
	Indeed, consider the non-rectilinear norm $\|(x,y)\|=\max\left(|x|,|y|,\frac23|x-y|\right)$; its unit sphere $S$ is shown in Figure~\ref{fig:non-uniqueness in skewed hexagon}. For each $t\in[-1/8,3/4]$, let $Q_t=(x_1,x_2,x_3(t))$ where
	\begin{equation*}
		x_1=\left(-\frac34,\frac34\right),\quad x_2=\left(-\frac34,-1\right)\quad\text{ and }\quad 
		x_3(t)=\left(1,t\right). 
	\end{equation*}
	Observe that $\|x_1\|=\|x_2\|=\|x_3(t)\|=1$ and $\|x_1-x_2\|=\|x_2-x_3(t)\|=\|x_3(t)-x_1\|=7/4$. So $Q_t\in E_3^X$. Now, if $-1/8\leq t<t'\leq 3/4$, observe that $Q_t\not\sim_X Q_{t'}$, see Figure~\ref{fig:non-uniqueness in skewed hexagon}. Further, $|Q_t\cap (x_1,x_2)_X|=|Q_{t'}\cap (x_1,x_2)_X|=0$. 
	
	A similar effect is achieved with the equilateral triangles inscribed in the unit sphere of the norm whose unit ball is Euclidean-regular octagon, see Example~\ref{example_3_8}. In that construction we let $u_i=\frac12(v_i+v_{i+1})$ and define a family of equilateral inscribed triangles $(u_1,x_2(t),x_3(t))$ where $x_2(t)=v_4+t(u_4-v_4)$, $x_3(t)=u_6+t(v_7-u_6)$ with $t\in[0,1]$.
	Letting $P=(u_1,v_4,u_6)$ and $Q=(u_1,u_4,v_7)$ we see that $|P\cap(v_7,v_1)|=|Q\cap(u_1,v_4)|=0$.
\end{remark}

We now show that 
given a Minkowski plane $X$, any two unit vectors $x,y$ and any $n\ge2$ one can divide the closed arc $[x,y]_X$ into $n$ sub-arcs $[x_j,x_{j+1}]_X$ of equal length,
see Lemma~\ref{lemma: existence of an equilateral polygonal line containing a fixed vector} below.
This extends~\cite[Lemma~2.4]{Doyle}, and~\cite[Theorem~6]{Wu}, where only the case $x=y$ is considered.
As a consequence, this 
not only proves the existence of a $X$-equilateral $n$-gon containing any unit vector, but also the existence of such a polygon with rotational symmetry, assuming $n$ is divisible by the order of rotational symmetry of the unit sphere $\partial B$,
see Theorem~\ref{theorem: rotational symmetry}. 
In general, 
even under these conditions not all equilateral $n$-gons have rotational symmetry, 
see Figure~\ref{figure: non-rotationally symmetric equilateral polygons} below, which provides an example of an equilateral hexagon inscribed in $(\R^2,\ell_1)$ with no rotational symmetry. 

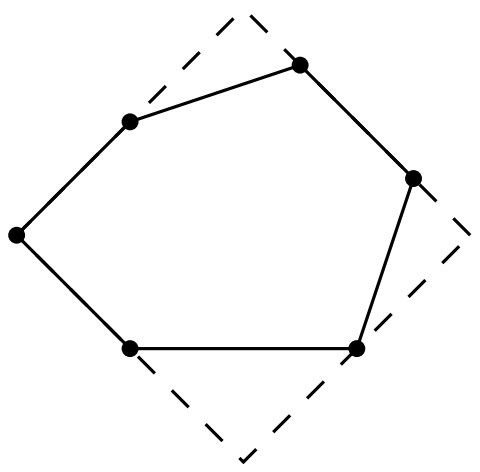
\begin{figure}[ht] 
	\begin{center} 
		        \begin{tikzpicture}
            \coordinate (A) at (1,0); 
            \coordinate (B) at (0,1); 
            \coordinate (C) at (-1,0); 
            \coordinate (D) at (0,-1); 
            \coordinate (E) at (0.75, 0.25);
            \coordinate (F) at (0.25,0.75);
            \coordinate (G) at (-0.5,0.5);
            \coordinate (H) at (-1,0);
            \coordinate (I) at (-0.5,-0.5); 
            \coordinate (J) at (0.5,-0.5); 
            \draw[dashed] (A)--(B)--(C)--(D)--(A);
            \foreach \n in {(E),(F),(G),(H),(I),(J)}
                \node at \n[circle,fill,inner sep=0.75pt]{};
            \draw (E)--(F)--(G)--(H)--(I)--(J)--(E); 
        \end{tikzpicture}
	\end{center}
	\caption{Equilateral hexagon inscribed in $(\R^2,\ell_1)$,  with no rotational symmetry; $\gcd(6,4)=2$.}
	\label{figure: non-rotationally symmetric equilateral polygons}
\end{figure}    

\begin{definition}\label{definition: defining the pointwise constant alpha}
	Let $X$ be a Minkowski plane and $n\geq 2$. For any pair $x,y\in\partial B$,  let
	\begin{equation*} 
		L(x,y,n,X)=\left\{(x_1,\dots,x_{n+1})\colon x_1=x,x_{n+1}=y\ne x_n, (x_1,\dots,x_n)\in\mathcal{F}_n^{X}, (x_1,x_n)_{X}
		\subseteq  (x,y)_{X}
		\right\}
	\end{equation*}
	be the collection of polygonal lines consisting of $n$ edges and connecting $x$ with $y$.
	In case $x=y$, recall that $(x,x)_X=\partial B\setminus\{x\}$.
	Define 
	\[
	\myalpha(x,y,n,X):=\sup\left\{\min_{1\leq j\leq n}\|x_{j+1}-x_j\|_X\colon (x_1,\dots,x_{n+1})\in L(x,y,n,X)\right\}. 
	\]
\end{definition}

\begin{lemma}\label{lemma: for each vector there exists an inscribed polygon which attains pointwise alpha}
	Let $X$ be a Minkowski plane, $n\geq 2$ and $x,y\in\partial B$. Then there exists
	$(x_1,\dots,x_{n+1})\in L(x,y,n,X)$ such that 	$\min\limits_{1\le j\le n}\|x_{j+1}-x_j\|=\myalpha(x,y,n,X)$. 
\end{lemma}
\begin{proof}
	Such $(x_1,\dots,x_{n+1})$ exists due to the compactness of $\partial B$.
\end{proof}

\begin{lemma}\label{lemma: existence of n-gon containing a fixed vector with n-1 edges being the same length} 
	Let $X$ be a Minkowski plane, $n\geq 2$ and $x,y\in\partial B$. Let $\myalpha=\myalpha(x,y,n,X)$, then
	\begin{equation}\label{equation: set of polygons which contains n-1 edges of the same length containing a fixed vector} 
		\mathcal{L}_{x,y,n}:=\left\{
		(z_1,\dots,z_{n+1})\in L(x,y,n,X)\colon\|z_{n+1}-z_{n}\|\ge\|z_{k+1}-z_k\|=\myalpha\text{ for all }1\le k\le n-1\right\}
	\end{equation}
	is non-empty.
\end{lemma}

\begin{proof}
	If $\myalpha=2$ then the statement is trivial. Assume $\myalpha<2$. 
	
	Let $z_1=x$. Using $\myalpha<2$ and continuity of the norm and the function $\theta$ from Notation~\ref{notation: theta notation introducing},
	for each $1\le k\le n-1$ let  $\tau_k=\min\{t\in(0,1/2):\|z_k-\theta_{z_k}(t)\|=\myalpha\}$, then $z_{k+1}=\theta_{z_k}(\tau_k)\in(z_k,-z_k)_X$.
	Let $z_{n+1}=y$ and $L'=(z_1,z_2,\dots,z_n,z_{n+1})$.
	By construction 
	\begin{equation}
		z_1=x, z_{n+1}=y
		\quad\text{and}\quad 
		\|z_1-z_2\|=\|z_2-z_3\|=\dots=\|z_{n-1}-z_{n}\|=\myalpha. 
	\end{equation}
	To get $L'\in \mathcal{L}_{x,y,n}$ it is enough to show $z_{n}\in(x,y)_{X}$ and $\|z_{n+1}-z_n\|=\|y-z_n\|\geq \myalpha$. 
	
	Let $L=(x_1,\dots,x_{n+1})\in L(x,y,n,X)$ be 
	given by Lemma~\ref{lemma: for each vector there exists an inscribed polygon which attains pointwise alpha}.
	Since $\|x_2-x_1\|\ge\myalpha$, we have $z_2\in (x_1,x_2]_{X}$. Fix $k\in\{2,\dots,n-1\}$ and suppose $z_k\in (x_1,x_k]_{X}$. If $z_{k+1}\notin (x_1,x_{k+1}]_{X}$, then $(x_k,x_{k+1})_{X}\in(z_k,z_{k+1})_{X}\subseteq (z_k,-z_k)_{X}$, so 
	by two application of Lemma~\ref{lemma: distance function around boundary in non-decreasing}, 
	\begin{equation*}
		\myalpha
		=\min\limits_{1\le j\le n}\|x_{j+1}-x_j\|	
		\leq \|x_{k+1}-x_k\|
		\leq \|z_k-x_{k+1}\|
		\leq \|z_{k+1}-z_k\|=\myalpha.
	\end{equation*}
	So, $\|z_k-x_{k+1}\|=\myalpha$, 
	a contradiction with minimality of $\tau_{k+1}$ and thus $z_k\in (x_1,x_k]_{X}$ for all $k\le n$. 
	
	In particular, 
	$z_{n}\in (x_1,x_{n}]_{X}\subseteq(x,y)_{X}$, which was our first aim. 
	If $z_{n}\in[-y,y)_{X}$, we get $x_{n}\in [z_{n},y)_{X}\subseteq[-y,y)_{X}$, hence by Lemma~\ref{lemma: distance function around boundary in non-decreasing} 
	$\|y-z_n\|\ge
	\|y-x_n\|
	\ge\myalpha$, by our choice of $L$.
	If $z_{n}\in(y,-y)_{X}$, then using $z_{n}\in(x,y)_{X}$ we get
	$x\in(y,-y)_{X}$ too, thus $z_2\in(x,z_{n}]_{X}\subseteq(y,-y)_{X}$; so by Lemma~\ref{lemma: arc trapped}, $\|y-z_n\|\ge
	\|z_2-x\|=\myalpha$.
	Thus $L'\in \mathcal{L}_{x,y,n}$. 	
\end{proof}

We now show in Lemma~\ref{lemma: existence of an equilateral polygonal line containing a fixed vector} that any arc of $\partial B$ can be divided into $n\ge2$ parts of equal length.

\begin{lemma}\label{lemma: existence of an equilateral polygonal line containing a fixed vector}
	Let $X$ be a Minkowski plane, $n\geq 2$ and $x,y\in\partial B$. There exists $(x_1,\dots,x_{n+1})\in L(x,y,n,X)$ such that $\|x_{j+1}-x_j\|=\myalpha(x,y,n,X)$ for each $j=1,\dots, n$. 
\end{lemma}
\begin{proof}
	Let $\theta$ be a continuous parametrisation of $\partial B$ and, for any $\myx\in\partial B$, let $\theta_{\myx}$ be  as in Notation~\ref{notation: theta notation introducing}.
	Using Lemma~\ref{lemma: existence of n-gon containing a fixed vector with n-1 edges being the same length}, for each $k\ge 2$, each pair $\myx,\myy\in \partial B$ and each $L=({\myx}_1,\dots,{\myx}_{k+1})\in \mathcal{L}_{\myx,\myy,k}$ let $t_{\myx,\myy,k}(L)\ge0$ be such that $\theta_{\myx}(t_{\myx,\myy,k}(L))={\myx}_k$, the penultimate vertex of $L$. By compactness of $\partial B$, the following set is non-empty:
	\begin{equation}\label{eq:L_max}
		\mathcal{L}_{\myx,\myy,k}^{\max}
		=\Bigl\{M\in \mathcal{L}_{\myx,\myy,k}\colon 
		t_{\myx,\myy,k}(M)=\sup_{L\in\mathcal{L}_{\myx,\myy,k}}t_{\myx,\myy,k}(L)
		\Bigr\}.
	\end{equation}
	
	We now prove, for all $k\ge2$,
	by induction on $k$ the following statement 
	$\Delta(k)$: For any $\myx,\myy\in\partial B$, 
	if $({\myx}_1,\dots,{\myx}_{k},\myy)\in\mathcal{L}_{\myx,\myy,k}^{\max}$, then $\|\myy-{\myx}_k\|=\myalpha(\myx,\myy,k,X)$. Then, using~\eqref{equation: set of polygons which contains n-1 edges of the same length containing a fixed vector} and $\mathcal{L}_{\myx,\myy,k}^{\max}\subseteq \mathcal{L}_{\myx,\myy,k}$, the statement $\Delta(n)$ applied to $x,y\in\partial B$ proves the lemma. 
	
	Assume $k=2$ or assume $k\geq 3$ and $\Delta(k-1)$ holds. The argument below shows that $\Delta(k)$ holds, which will ascertain that both the base case and the inductive step are proved.
	
	Let $\myx,\myy\in\partial B$ and $L_1=(\myx_1,\dots,\myx_k,\myy)\in\mathcal{L}_{\myx,\myy,k}^{\max}$ be fixed; 
	let $\myalpha=\myalpha(\myx,\myy,k,X)$.
	Using  $\mathcal{L}_{\myx,\myy,k}^{\max}\subseteq \mathcal{L}_{\myx,\myy,k}$ and Lemma~\ref{lemma: existence of n-gon containing a fixed vector with n-1 edges being the same length}, in order to prove $\Delta(k)$ it is enough to show $\|\myy-\myx_k\|\leq \myalpha$.
	
	If $\myx_{k}\in[-\myx_{k-1},\myx_{k-1})_{X}$, then $\myy\in(\myx_k,\myx_1]_{X}\subseteq 
	(\myx_k,\myx_{k-1}]_{X}\subseteq (-\myx_{k-1},\myx_{k-1}]_{X}$ hence $\|\myy-\myx_k\|\leq \|\myx_k-\myx_{k-1}\|=\myalpha$ by Lemma~\ref{lemma: distance function around boundary in non-decreasing}. Also, 	
	if $\myalpha=2$, then $\|\myy-\myx_k\|\le \myalpha$ is trivial. 
	
	Hence assume $\myalpha<2$ and
	$\myx_{k}\in(\myx_{k-1},-\myx_{k-1})_{X}$.
	Suppose for contradiction $\|\myy-\myx_k\|>\myalpha$. Let 
	$t_w\in(0,1)$ be such that $\theta_{\myx_k}(t_w)=w$ for $w\in\{\myy,-\myx_{k-1}\}$, then
	$\delta_1=\frac12\min\{t_\myy,t_{-\myx_{k-1}}\}$ is positive and, by continuity of $\theta_{\myx_k}$ and $\|\cdot\|$, there exists $\delta\in(0,\delta_1)$ such that $\myalpha'=\|\theta_{\myx_k}(\delta)-\myy\|=\|z-\myy\|>\myalpha$, where $z=\theta_{\myx_k}(\delta)$. Note that $z\in(\myx_{k},-\myx_{k-1})_{X}\subseteq(\myx_{k-1},-\myx_{k-1})_{X}$, so by Lemma~\ref{lemma: distance function around boundary in non-decreasing}, 
	\begin{equation}\label{eq:z to xk-1}
		\|\myx_{k-1}-z\|\ge\|\myx_{k-1}-\myx_{k}\|=\myalpha,
	\end{equation}
	and $z\in(\myx_k,\myy)_{X}\subseteq(\myx,\myy)_{X}$, so $z\notin\{\myx_1,\dots,\myx_k,\myy\}$.
	
	If $k=2$, let $\myalpha''=\|\myx-z\|$, otherwise let
	$\myalpha''=\myalpha(\myx,z,k-1,X)$. Observe that $\myalpha''\geq \myalpha$: for $k=2$ this is guaranteed by~\eqref{eq:z to xk-1} as $\myx_{k-1}=\myx_{1}=\myx$, and for $k\ge3$ this follows as $(\myx_1,\dots,\myx_{k-1},z)$ has first $k-2$ edges of length $\myalpha$ and the last of length at least $\myalpha$, by~\eqref{eq:z to xk-1}. We will now show that $\myalpha''\le\myalpha$, which would imply $\myalpha''=\myalpha$. The latter equality would lead to a contradiction in either of the two cases we consider $k=2$ or $k\ge3$, hence proving $\Delta(k)$.
	Indeed, if $k=2$ then we have $\|\myx-z\|=\myalpha''=\myalpha$,  $\|z-\myy\|>\myalpha$ and $t_{\myx,\myy,2}(z)>t_{\myx,\myy,2}(\myx_2)$ from $z\in(\myx_2,\myy)$ which contradicts $L_1\in\mathcal{L}_{\myx,\myy,k}^{\max}$.
	If $k\ge3$, then 
	from $\myalpha''=\myalpha(\myx,z,k-1,X)=\myalpha$ we conclude that there exists $(z_1,\dots,z_k)\in \mathcal{L}_{\myx,z,k-1}$ with all edges of length $\myalpha$. If we then consider $L_3=(z_1,\dots,z_k,\myy)$ then $L_3\in\mathcal{L}_{\myx,\myy,k}$ and $z\in(\myx_k,\myy)_X$, meaning $t_{\myx,\myy,k}(z)>t_{\myx,\myy,k}(u_k)$, a contradiction with the choice of $L_1\in\mathcal{L}_{\myx,\myy,k}^{\max}$. 
	
	We now explain why $\myalpha''\le\myalpha$. Note that $M:=(\myx_1,\dots,\myx_{k-1},z,\myy)\in L(\myx,\myy,k,X)$.
	If $k=2$ then the two edge lengths of $M$ are $\myalpha''$ and $\myalpha'$, so from the definition of $\myalpha(\myx,\myy,2,X)$ we get  $\min\{\myalpha'',\myalpha'\}\le\myalpha$; together with $\myalpha'>\myalpha$ this implies $\myalpha''=\min\{\myalpha'',\myalpha'\}\le\myalpha$.
	
	Assume $k\ge3$ and $\Delta(k-1)$ holds.
	Let $L_4=(z_1,\dots,z_k)\in\mathcal{L}_{\myx,z,k-1}^{\max}$ be any. Then $z_1=\myx$ and $z_k=z$.
	Consider $L_5=(z_1,\dots,z_k,\myy)$ which belongs to $L(\myx,\myy,k,X)$. 
	By 
	$\Delta(k-1)$ all edge lengths of $L_4$ are equal $\myalpha''$. 
	So, considering lengths of edges in $L_5$ and the definition of $\myalpha$, we again get $\min\{\myalpha',\myalpha''\}\le\myalpha$, hence $\myalpha''\le\myalpha$ as $\myalpha'>\myalpha$. 
\end{proof}

\begin{corollary}\label{corollary: existence of a polygon containing a fixed vector}
	For a Minkowski plane $X$, $n\geq 3$ and $x\in\partial B$,
	there exists $P\in E_n^{X}$ such that $x\in P$ and $e(P)=\myalpha(x,x,n,X)$.
\end{corollary}
\begin{proof}
	Apply Lemma~\ref{lemma: existence of an equilateral polygonal line containing a fixed vector} with $y=x$. 
\end{proof}

In Corollary~\ref{corollary: existence of a polygon containing a fixed vector} we have shown, independently of~\cite{Doyle} and~\cite{Wu}, that for each Minkowski plane there exists an equilateral polygon containing a fixed unit vector. It is claimed in~\cite[Lemma~2.4]{Doyle}, that for each unit vector $x$, if $x\in P\cap Q$ and $P,Q\in E_n^X$, then $e(P)=e(Q)$. This fails to hold when $(n,X)$ is a $3$-rectilinear pair, see Remark~\ref{remark: problem with 3-rectilinear} and Example~\ref{example: non-uniqueness in 3-rectilinear}, and it was shown in~\cite[Theorem~6]{Wu} that this is the only possibility for non-uniqueness of the edge length. 
We restate this result in the following lemma.

\begin{lemma}\label{lemma: edge length of polygons containing a fixed vector is constant}
	Let $X$ be a Minkowski plane, $n\geq 3$ be such that $(n,X)$ is not a $3$-rectilinear pair and $\|x\|=1$. Then $e(P)=\myalpha(x,x,n,X)$ is a constant
	over all equilateral $P\in E_n^{X}$ containing $x$ as one of its vertices. 
	Moreover, if $\|\cdot\|$ is strictly convex then $X$ has the $n$-gon uniqueness property for all $n\ge3$.
\end{lemma}

\begin{theorem}\label{theorem: rotational symmetry}
	Let $X$ be a Minkowski plane such that $\|\cdot\|$ has rotational symmetry of order $l\ge2$. If $n\geq 3$ is divisible by $l$ 
	then for any $x\in\partial B$ there exists $P\in E_n^{X}$ which has a rotational symmetry of order $l$ containing $x$ and such that $e(P)=\myalpha(x,x,n,X)$.
\end{theorem}

\begin{proof}
	Let $\symmetry$ be the rotation by $2\pi/l$ (counter-clockwise about the origin), then $y=\symmetry(x)\in\partial B$. 
	Let $x_1=x,x_{1+(n/l)}=y$;
	by Lemma~\ref{lemma: existence of an equilateral polygonal line containing a fixed vector}  define $L=(x_1,\dots,x_{n/l},y)\in L(x,y,n/l,X)$ such that 
	$\|x_{k+1}-x_k\|=\myalpha(x,y,n/l,X)$ for all $k=1,\dots,n/l$.
	For every $1\le j\le n$, let $x_j=\symmetry^k(x_{j'})$, whenever  $j=j'+k\frac{n}{l}$, $0\le k\le l-1$ and $1\le j'\le\frac{n}{l}$. Then $x=x_1\in P=(x_1,\dots,x_{n})\in E_n^{X}$, $P$ has a rotational symmetry of order $l$ by construction and  $e(P)=\myalpha(x,x,n,X)$ by
	Lemma~\ref{lemma: edge length of polygons containing a fixed vector is constant}, which is applicable as $n$ is divisible by $l$ implies $(n,X)$ is not a $3$-rectilinear pair.
\end{proof}

\section{Extremal equilateral polygons}
In this section we are going to investigate the following two questions which arise 
in light of Corollary~\ref{corollary: existence of a polygon containing a fixed vector} which states that for any Minkowski plane $X$,
$x\in\partial B$ and $n\ge3$, there is an equilateral $n$-gon $P\in E_n^X$
containing $x$, and Lemma~\ref{lemma: edge length of polygons containing a fixed vector is constant}, which says that the edge length of such $P$ depends on $x$ only, whenever $(n,X)$ is not a $3$-rectilinear pair.

\begin{question}\label{qu:uniqueness} 
	Let $X$ be a Minkowski plane, $n\ge3$ be such that $(n,X)$ is not a $3$-rectilinear pair. 
	\begin{enumerate}[label=(\roman*)]	
		\item 
		\label{qu:it:uniqueness:i:polygon}
		Does $X$ have $n$-gon uniqueness property (see Definition~\ref{def:polygon uniqueness property})?
		
		\item \label{qu:it:uniqueness:ii:edge length}
		Is $\length_n(x)=\length_n^{X}(x)=e(P_x)\colon\partial B\to[0,2]$, where $x\in P_x\in E_n^{X}$, a constant function?
	\end{enumerate}
\end{question}
Both questions have positive answers 
for all $n$
under the Euclidean norm and, by Lemma~\ref{lemma: edge length of polygons containing a fixed vector is constant}, Question~\ref{qu:uniqueness}\ref{qu:it:uniqueness:i:polygon} always has a positive answer in case of a strictly convex norm. 

In Section~\ref{section: regularity constants in polygonal norms} 
we 
establish necessary and sufficient conditions on
$m$ and $n$ 
under which
questions 
\ref{qu:it:uniqueness:i:polygon} and~\ref{qu:it:uniqueness:ii:edge length}
have positive answers for inscribing equilateral $n$-gons in the polygonal norm whose unit sphere is a regular $m$-gon, see Definition~\ref{def:polygonal}. 
See Corollary~\ref{cor:m=4, n-uniqueness of polygon} and Proposition~\ref{prop: difference between edges for P0} for~\ref{qu:it:uniqueness:i:polygon}, and Theorem~\ref{theorem:main} for~\ref{qu:it:uniqueness:ii:edge length}.
In Section~\ref{sec.lp} we also provide a partial answer to~\ref{qu:it:uniqueness:ii:edge length} for inscribing equilateral $n$-gons in the unit sphere of the $\ell_p$ norm.

\begin{remark}\label{rem:lp-nonconstant}
	An easy example demonstrating a negative answer to~\ref{qu:it:uniqueness:ii:edge length} even in the case of a strictly convex norm is the $\ell_p$-norm with $p\neq 2$: $\|(x,y)\|_p=(|x|^p+|y|^p)^{1/p}$.
	In this case
	$P=\left\{\left(\pm2^{-1/p},\pm 2^{-1/p}\right)\right\}$ and $Q=\left\{\left(\pm\sigma,\pm(1-\sigma)\right)\colon\sigma=0,1\right\}$
	are equilateral quadrilaterals inscribed in $(\mathbb{R}^2,\|\cdot\|_p)$
	but have different edge lengths.
	See Section~\ref{sec.lp} for more discussion of polygons inscribed in the unit sphere of $\ell_p$.
\end{remark}

Before we answer Question~\ref{qu:uniqueness}, we make the following observation concerning relationship between inscribed equilateral quadrilaterals and the classical James and Sch{\"a}ffer constants $J(X)$ and $S(X)$ for a normed space, see~\cite{Casini,Gao1,Gao2,Kato_etal}, which we define now. 
\begin{equation}\label{eq:James and S constants}
	J(X)=\sup_{\|x\|=\|y\|=1}\left(\min\left(\|x-y\|,\|x+y\|\right)\right)\quad\text{ and }\quad S(X)=\inf_{\|x\|=\|y\|=1}\left(\max\left(\|x-y\|,\|x+y\|\right)\right)
\end{equation}
\begin{lemma}\label{lemma: Schaffer attained for equal edge}
	Let $X$ be a finite-dimensional normed space of dimension at least $2$. There exist unit vectors $x^*,y^*$ such that 
	\begin{equation}\label{eq:Sch} 
		\|x^*-y^*\|=\|x^*+y^*\|=S(X)<2. 
	\end{equation}
\end{lemma}

\begin{proof}
	Since $X$ is finite-dimensional, there exist $\|x_0\|=\|y_0\|=1$ such that $S(X)=\max(\|x_0-y_0\|,\|x_0+y_0\|)$. If $\|x_0-y_0\|=\|x_0+y_0\|$, letting $x^*=x_0$ and $y^*=y_0$ we are done for the first two equalities in~\eqref{eq:Sch}. So suppose that $\|x_0-y_0\|\ne\|x_0+y_0\|$.
	Without loss of generality, suppose that $S(X)=\|x_0-y_0\|> \|x_0+y_0\|$ and $y_0\in[x_0,-x_0]_X$. 
	
	Define the continuous function $f:[x_0,-x_0]_X\to [-2,2]$ by $f(v)=\|x_0-v\|-\|x_0+v\|$. Note $f(x_0)=-2$ and $f(y_0)>0$, so there exists 
	$y^*\in (x_0,y_0)_X\subseteq(x_0,-x_0)_X$, 
	such that $f(y^*)=0$, i.e. $\|x_0-y^*\|=\|x_0+y^*\|$.
	Therefore, 
	by Lemma~\ref{lemma: distance function around boundary in non-decreasing}, 
	\begin{equation*}
		\|x_0-y^*\|\leq \|x_0-y_0\|=S(X).
	\end{equation*}
	At the same time, the definition of $S(X)$ implies that $S(X)\le\|x_0+y^*\|=\|x_0-y^*\|$, so letting $x^*=x_0$ we conclude that the first two equalities of~\eqref{eq:Sch} are satisfied. 
	
	To see that $S(X)<2$ first observe that $S(X)\leq 2$. Suppose, for a contradiction, that $S(X)=2$. Hence there are unit vector $x^*,y^*$ such that $P=(-y^*,x^*,y^*)\in E_3^M$ with $e(P)=2$, where $M$ is the linear span of $x^*,y^*$. By Lemma~\ref{lemma: equilateral triangle in one half implies rectilinear}, this implies that $M$ is rectilinear. Then 
	$S(X)\le S(M)\le1$ by considering the midpoints of two consecutive edges of the unit sphere of $M$,
	a contradiction with $S(X)=2$.
\end{proof}
\begin{remark}
	Note that for any normed space $X$ and any unit vectors $x,y$, the vectors $x+y$ and $x-y$ lie in the $2$-dimensional plane spanned by $x$ and $y$. Moreover, these vectors are precisely the sides of the quadrilateral with vertices $x,y,-x,-y$ inscribed in the unit sphere. Therefore, the James and Sch\"affer constants
	are closely related to extremal side lengths of such inscribed quadrilaterals.
\end{remark}

\begin{lemma}\label{lem:James constant}
	Let $X$ be a normed space with $\dim X\geq 2$. Then 
the James and Sch{\"a}ffer constants for $X$ satisfy: 
	\begin{align*}
		J(X)&=\sup\left\{\myalpha(x,x,4,M):\|x\|=1,x\in M,\dim M=2\right\}=\sup\{e(P):P\in E_4^M,\dim M=2\},\\
		S(X)&=\inf\left\{\myalpha(x,x,4,M):\|x\|=1,x\in M,\dim M=2\right\}=\inf\{e(P):P\in E_4^M,\dim M=2\}.
	\end{align*}
\end{lemma}

\begin{proof}
	To show $J(X)\le \sup\left\{J(x,x,4,M):\|x\|=1,x\in M,\dim M=2\right\}$, assume $x$ and $y$ is any pair of linearly independent vectors on the unit sphere on $X$.
	Let $M=\langle x,y\rangle$ and assume that   $y\in(x,-x)_M$. Then by considering
	the inscribed quadrilateral $\{x,y,-x,-y\}$ we get $\min(\|x-y\|,\|x+y\|)\le\myalpha(x,x,4,M)$; thus $J(X)\le \sup\left\{J(x,x,4,M):\|x\|=1,x\in M,\dim M=2\right\}$. On the other hand, applying Theorem~\ref{theorem: rotational symmetry} with $n=4$ and $l=2$, for every $\|x\|=1$ and $2$-dimensional $M$ containing $x$, there exists $y\in M$ with $\|y\|=1$ such that $\myalpha(x,x,4,M)=\|x-y\|=\|x+y\|$; this yields
	$J(X)\ge \sup\left\{\myalpha(x,x,4,M):\|x\|=1,x\in M,\dim M=2\right\}$.
	
	To show $S(X)\leq S_1(X):=\inf\{e(P):P\in E_4^M,\dim M=2\}$, let $M$ be any 2-dimensional subspace of $X$ and $P\in E_4^M$ be any. 
	Then $e(P)\ge S(M)\ge S(X)$, implying 
	$S(X)\le S_1(X)$.
	
	For a contradiction, suppose that $S(X)<S_1(X)$.
	Then there exist two unit vectors $x,y$ in $X$ 
	such that 
	\begin{equation*}
		S(X)\leq
		\max(\|x-y\|,\|x+y\|)<
		S_1(X)=
		\inf\left\{e(P):P\in E_4^M,\dim M=2\right\}\leq 2. 
	\end{equation*}
	Hence $x\neq \pm y$, so $M_0:=\langle x,y\rangle$ is $2$-dimensional. Further, let $P^*\subseteq M_0$ be the equilateral inscribed polygon in the unit sphere in $M_0$ with vertices $\{x^*,y^*,-x^*,-y^*\}$ (not necessarily in this order) where $x^*$ and $y^*$ are given by Lemma~\ref{lemma: Schaffer attained for equal edge} for the $2$-dimensional space $M_0$. Then
	\begin{equation*}
	S(M_0)\leq \max(\|x-y\|,\|x+y\|)<S_1(X)\le
	S_1(M_0)=
	\inf\{e(P):P\in E_4^{M_0}\}
	\le e(P^*)=S(M_0), 
	\end{equation*}
	a contradiction. 
\end{proof}
We now extend the notions of James and Sch\"affer constants to the case of inscribed $n$-gons.
\begin{definition}
	\label{definition:James}
	Let $X$ be a normed space and $n\geq 3$. Define the \textit{$n$-James} and \textit{$n$-Sch{\"a}ffer} constants to be the quantities $\myalpha(n,X)$ and $\mybeta(n,X)$, respectively, where
	\begin{align*}
		\myalpha(n,X)
		&=\sup\left\{e(P):P\in E_n^{M},M\subseteq X,\dim  M=2\right\}\\
		\mybeta(n,X)
		&=\inf\left\{e(P):P\in E_n^{M},M\subseteq X,\dim M=2\right\}.
	\end{align*}
\end{definition}

In case $X=M$ is $2$-dimensional, by compactness of $\partial B$ and by Corollary~\ref{corollary: existence of a polygon containing a fixed vector} the supremum in the definition of $\myalpha(n,M)$ is attained at some $P\in E_n^{M}$, hence $\myalpha(n,M)=\max\left\{e(P):P\in E_n^{M}\right\}$. However, the infimum for $\mybeta(n,M)$ may not be attained by any $P\in E_n^{M}$
if $\mybeta(n,M)=0$. This is the case, for example, with equilateral triangles $T_c$ described in Remark~\ref{remark: problem with 3-rectilinear}. 
We show in the next lemma that this is the only case when $\mybeta(n,M)=0$, and so $\mybeta(n,M)=\min\left\{e(P):P\in E_n^{M}\right\}$ whenever $(n,M)$ is not a $3$-rectilinear pair.

\begin{lemma}\label{lemma: characterisation of when beta is 0}
Let $X$ be a normed space with $\dim X\ge2$ and $n\geq 3$. Then $\mybeta(n,X)=0$ if and only if $X$ contains a $2$-dimensional subspace $M$ for which $(n,M)$ is a $3$-rectilinear pair.
\end{lemma}

\begin{proof}
	If $(n,M)$ is $3$-rectilinear for some $2$-dimensional $M\subseteq X$, then $\mybeta(n,M)=0$ 
	by 
	Remark~\ref{remark: problem with 3-rectilinear}. 
	
	Assume $(n,M)$ is not $3$-rectilinear for any $2$-dimensional subspace $M\subseteq X$ and $\mybeta(n,X)=0$. By Definition~\ref{definition:James}, for this fixed number $n$, there exists a $2$-dimensional subspace $M_0\subseteq X$ and an equilateral $P=(x_1,\dots,x_n)\in E_n^{M_0}$ such that $e(P)<1/(2n)$. This implies $\|x_j-x_1\|\le\sum_{i=1}^{j-1}\|x_{i+1}-x_i\|
	<1/2$ for all $1\le j\le n$. We now show, by induction in $k$, that 
	$x_k\in[x_1,-x_1)_{X}$ for all $1\le k\le n$. This is clearly satisfied for $k=1$. Assume it holds for $1\le k<n$, then
	by Monotonicity Lemma~\ref{lemma: distance function around boundary in non-decreasing},
	for any $z\in[-x_1,-x_k]_{X}$ we have  
	$\|z-(-x_1)\|\le \|(-x_k)-(-x_1)\|
	=\|x_{k}-x_1\|
	<1/2$. 
	However, $\|x_{k+1}-(-x_1)\|=\|2x_1+(x_{k+1}-x_1)\|>1$,
	so 
	$x_{k+1}\notin[-x_1,-x_k]_{X}$.
	Since $x_{k+1}\in(x_k,-x_k]_{X}$, by 
	Lemma~\ref{lemma: all equilateral polygons have acute visibility}, we conclude
	$x_{k+1}\in[x_k,-x_1)_{X}\subseteq[x_1,-x_1)_{X}$. 	
	Hence, $x_n\in[x_1,-x_1)_{X}$, a contradiction with Lemma~\ref{lemma: all equilateral polygons have acute visibility}, using Lemma~\ref{lemma: arc lemma}\ref{part: arc lemma part i}.
\end{proof}

Before we obtain a description of cases in which Question~\ref{qu:uniqueness}~\ref{qu:it:uniqueness:ii:edge length} has a positive answer, we establish some general important properties of the  function $\length_n^{X}$, the edge length of an equilateral $n$-gon containing $x\in\partial B^X$. We will start by showing, in Lemma~\ref{lem:lipschitz} and Theorem~\ref{theorem: l_n is 1-Lipschitz}, that outside of the $3$-rectilinear case it is Lipschitz continuous. 


\begin{lemma}\label{lem:lipschitz}
	Let $X$ be a Minkowski plane and $n\geq 3$ be such that $(n,X)$ is not a $3$-rectilinear pair. 
	If $(x_1,x_2,\dots,x_n)\in E_n^{X}$ and $y\in(x_1,x_2)_{X}$, then $|\length_n(y)-\length_n(x_1)|\le\min\{\|x_1-y\|,\|x_2-y\|\}$.
\end{lemma}
\begin{proof} 
	Let $W=(x_1,\dots,x_n)$ and $e=e(W)=\length_n(x_1)$. We first show that
	\begin{equation}\label{eq:sufficient}
		|\length_n(z)-e|\le\|x_1-z\| 
		\quad\text{for all}\quad  
		z\in(x_1,x_2)_X. 
	\end{equation}
	Fix arbitrary $z\in (x_1,x_2)_{X}$, let $P_z=(z,z_2,\dots,z_n)\in E_n^{X}$ be 
	given 
	by Corollary~\ref{corollary: existence of a polygon containing a fixed vector} and $Q_z=(z,x_2,\dots,x_n)$. By Lemma~\ref{lemma: all equilateral polygons have acute visibility}, both $W$ and $P_z$ have acute visibility.
	
	Assume first $z\in U:=(x_n,-x_n)_{X}\cap(-x_2,x_2)_{X}$, then $Q_z$ has acute visibility by Lemma~\ref{lemma: perturbation to preserve acute visibility}. Therefore, by Monotonicity Lemma~\ref{lemma: distance function around boundary in non-decreasing}, applied to $(x_1,-x_1)_X$ and $W$ for the first inequality, and applied to $(x_n,-x_n)_X$ and $Q_z$ for the second,
	\begin{equation*}
		\|x_2-z\|\le\|x_2-x_1\|=e	
		\qquad\text{and}\qquad
		\|z-x_n\|\ge\|x_1-x_n\|=e.	
	\end{equation*}
	Applying Corollary~\ref{corollary: min and max of inscribed versus equilateral} to $(P,Q):=(P_z,Q_z)$ and recalling notation for $d^+$ and $d^-$ from its statement,
	\begin{equation*}
		e-\|x_1-z\|\leq \|x_2-z\|= d^-(Q_z)\leq \length_n(z)=e(P_z)\leq d^+(Q_z)= \|z-x_n\|\leq
		e+\|x_1-z\|, 
	\end{equation*}
	hence $|\length_n(z)-e|\leq \|x_1-z\|$ whenever $z\in U$. 
	
	Consider now the case 
	$z\in (x_1,x_2)_X\setminus U$, i.e.\ $z\in[-x_n,x_2)_X\subseteq(x_1,-x_1)_X$, hence by Lemma~\ref{lemma: distance function around boundary in non-decreasing} we have $\|-x_1-z\|\le\|-x_1-(-x_n)\|=e$. Then $\length_n(z)\le 2\le \|z-x_1\|+\|z+x_1\|\le\|z-x_1\|+e$.
	To prove $\length_n(z)\ge e-\|x_1-z\|$, assume for a contradiction $\length_n(z)<e-\|x_1-z\|$.
	
	Let $(P,Q):=(P_z,Q_z)$, and apply Lemma~\ref{lemma: two polygons which spread with min smaller than max, then we have specific regions}. Its condition~\ref{eq:item:a} is satisfied for $P_z$ since $P_z$ has acute visibility, and for $Q_z$ since $W$ has acute visibility and $x_2\in (z,-x_1)_X\subseteq(z,-z)_X$. Its condition~\ref{eq:item:b} is satisfied since 
	$\max\left(\|z_2-z\|,\|z_3-z_2\|,\dots,\|z_n-z_{n-1}\|\right)=
	e(P_z)=\length_n(z)$ while 
	$\min\left(\|x_2-z\|,\|x_3-x_2\|,\dots,\|x_n-x_{n-1}\|\right)=
	\min(e,\|x_2-z\|)\ge e-\|x_1-z\|>\length_n(z)$ by assumption.
	Then $z_n\in(z,x_n)_X$, by Lemma~\ref{lemma: two polygons which spread with min smaller than max, then we have specific regions}. However, 
	$-x_n\in(x_1,z)_X$ which implies, by Lemma~\ref{lemma: arc lemma}\ref{part: arc lemma part iii}, $x_n\in(-x_1,-z)_X\subseteq(z,-z)_X$. Thus $z_n\in (z,x_n)_X\subseteq(z,-z)_X$, a contradiction with acute visibility of $P_z$, by Lemma~\ref{lemma: arc lemma}\ref{part: arc lemma part i}. 
	This proves the desired lower estimate for $\length_n(z)$, and hence we have proved $|\length_n(z)-e|\le\|x_1-z\|$ also in the case $z\in(x_1,x_2)_X\setminus U$, proving~\eqref{eq:sufficient}. 
	
	To see $|\length_n(y)-e|\leq \|x_2-y\|$, let $y\in(x_1,x_2)_X$ be any and consider the Minkowski plane $\overline{X}=(\mathbb{R}^2,\|\cdot\|_{\overline{X}})$ where $\|x\|_{\overline{X}}:= \|\symmetry(x)\|$ for $\symmetry(\begin{smallmatrix} a \\ b \end{smallmatrix})=(\begin{smallmatrix} a \\ -b \end{smallmatrix})$, a reflection in the $x$-axis. Using  $W_1:=(\symmetry(x_2),\symmetry(x_1),\symmetry(x_n),\dots,\symmetry(x_3))\in E_n^{\overline{X}}$,  $\length_n^{\overline{X}}(\symmetry(x_2))=\|\symmetry(x_2)-\symmetry(x_1)\|_{\overline{X}}=\|x_2-x_1\|=e$, $\length_n^{\overline{X}}(\symmetry(y))=\length_n^{X}(y)$ and $\symmetry(y)\in(\symmetry(x_2),\symmetry(x_1))_{\overline{X}}$, we get by~\eqref{eq:sufficient}
	\begin{equation*} 
		|\length_n^{X}(y)-e|=|\length_n^{\overline{X}}(\symmetry(y))-\length_n^{\overline{X}}(\symmetry(x_2))|\le\|\symmetry(x_2)-\symmetry(y)\|_{\overline{X}}=\|x_2-y\|.\qedhere 
	\end{equation*}
\end{proof}

\begin{theorem}\label{theorem: l_n is 1-Lipschitz}
	Let $X$ be a Minkowski plane and $n\geq 3$ be such that $(n,X)$ is not a $3$-rectilinear pair. Then the function $\length_n^X$
	is $1$-Lipschitz. 
\end{theorem}
\begin{proof} 
	To see that $|\length_n(x)-\length_n(y)|\leq \|x-y\|$ for $x,y\in\partial B$, first note by Corollary~\ref{corollary: existence of a polygon containing a fixed vector} there exists $P\in E_n^{X}$ such that $x\in P$; let $P=(x_1,x_2,\dots,x_n)$ with $x_1=x$.
	If $y\in P$, then $\length_n(x)=\length_n(y)=e(P)$, hence $|\length_n(x)-\length_n(y)|=0\leq \|x-y\|$. Suppose now $y\in (x_{j},x_{j+1})_{X}$, $1\leq j\leq n$. Then by Lemma~\ref{lem:lipschitz} $|\length_n(y)-\length_n(x)|=
	|\length_n(y)-\length_n(x_j)|
	\le\min\{\|y-x_j\|,\|y-x_{j+1}\|\}$.
	If $y\in (x_1,-x_1]_{X}$ then $x_j\in (x_1,y)_{X}\subseteq (x_1,-x_1]_{X}$ and so by the Monotonicity Lemma~\ref{lemma: distance function around boundary in non-decreasing} $\|x_j-y\|\leq \|x-y\|$, and if $y\in (-x_1,x_1)_{X}$ then $x_{j+1}\in(y,x_1)_{X}\subseteq(-x_1,x_1)_{X}$ and by the Monotonicity Lemma~\ref{lemma: distance function around boundary in non-decreasing} $\|x_{j+1}-y\|\leq \|x-y\|$. 
\end{proof}

Using the continuity of $\length_n$ we are now able to describe $\length_n(\partial B)$.

\begin{corollary}
	Let $X$ be a Minkowski plane, $n\geq 3$ be such that $(n,X)$ is not a $3$-rectilinear pair
	and $P=(x_1,\dots,x_n)\in E_n^{X}$. Then $\length_n^{X}([x_j,x_{j+1})_{X})= [\mybeta(n,X),\myalpha(n,X)]$  for every $j\in\{1,\dots,n\}$.
\end{corollary}

\begin{proof}
	Let $1\le j\le n$,
	$\myalpha=\myalpha(n,X)$ and $\mybeta=\mybeta(n,X)$. 
	It is enough to show that $\myalpha,\mybeta\in \length_n\left([x_j,x_{j+1})_{X}\right)$; the result then follows by Theorem~\ref{theorem: l_n is 1-Lipschitz} and the Intermediate value theorem. 
	
	By Corollary~\ref{corollary: existence of a polygon containing a fixed vector} and Lemma~\ref{lemma: characterisation of when beta is 0} there are $Q_\myalpha,Q_\mybeta\in E_n^{X}$ 
	such that $e(Q_\myalpha)=\myalpha$ and $e(Q_\mybeta)=\mybeta$. 
We now show that $e(Q)\in \length_n\left([x_j,x_{j+1})_{X}\right)$ for any $Q\in E_n^X$.
Assume $e(Q)\notin \length_n\left([x_j,x_{j+1})_{X}\right)$, then
$Q\cap [x_j,x_{j+1}]_{X}=\emptyset$ and $Q\cap P=\emptyset$, as $\length_n(x_j)=\length_n(x_i)$ for all $1\le i\le n$. Hence by Corollary~\ref{corollary: trapped arc for equilateral polygons}, $e(Q)=e(P)=\length_n(x_j)\in \length_n\left([x_j,x_{j+1})_{X}\right)$, a contradiction. 
\end{proof}
We now show that continuity of $\length_n$ also implies continuity of vertices forming the inscribed polygon, in any Minkowski plane where such polygons are uniquely defined.
\begin{theorem}\label{theorem: continuity of x_k}
	Let $X$ be a Minkowski plane. Assume $n\ge3$ and $X$ has the $n$-gon uniqueness property.
	If $x_1(t)\colon[0,L]\to \partial B$ is continuous and $(x_1(t),\dots,x_n(t))\in E_n^X$ for every $t$, then $x_k(t)$ is continuous on $[0,L]$, for every $1\le k\le n$.
\end{theorem}
\begin{proof}
	Let $2\le k\le n$ be fixed and $t_j,t\in[0,L]$ be such that $t_j\to t$. Note that  $x_1(t_j)\to x_1(t)$ since $x_1$ is continuous. To prove continuity of $x_k(\cdot)$, we need to show $x_k(t_j)\to x_k(t)$. For this, due to compactness of $\partial B$, it is enough to show that $x_k(t)$ is the limit of every convergent subsequence of $x_k(t_j)$. So assume, without loss of generality, that $x_k(t_j)\to x_k$ and aim to show $x_k=x_k(t)$.
	
	Since $\partial B$ is compact, there is a subsequence $t_{j_m}$ such that $x_i(t_{j_m})$ converges to some limit $x_i$, for every $1\le i\le n$, where $x_1=x_1(t)$ and $x_k$ has already been defined.
	Note that $\|x_{i+1}-x_i\|=\lim\|x_{i+1}(t_{j_m})-x_i(t_{j_m})\|=\lim\length_n(x_i(t_{j_m}))=\lim\length_n(x_1(t_{j_m}))= \length_n(x_1(t))>0$, by Theorem~\ref{theorem: l_n is 1-Lipschitz}, for each $1\le i\le n$. In particular, this implies that $x_i\ne x_{i+1}$ for all $i$. We also note that for each $i$ it holds $x_{i+1}\in[x_i,x_{i+2}]_X$, where $x_{n+1}=x_1$ and $x_{n+2}=x_2$. Indeed, if $x_{i+1}\in(x_{i+2},x_i)_X$ then there exists $j_m$ for which $x_{i+1}(t_{j_m})\in(x_{i+2}(t_{j_m}),x_i(t_{j_m}))_X$, a contradiction with $(x_1(t_{j_m}),\dots,x_n(t_{j_m}))$ being an inscribed polygon. Hence, in fact, $x_{i+1}\in(x_i,x_{i+2})_X$ for all $i$.
	
	Therefore,
	$(x_1(t),x_2,\dots,x_n)$ is an inscribed polygon and $(x_1(t),x_2,\dots,x_n)\in E_n^X$, so from the $n$-gon uniqueness property $x_k=x_k(t)$. 
\end{proof} 
We conclude this section by considering two special cases, in which more can be said about functions $x_k(t)$. These cases are of a smooth norm, $\|\cdot\|\in C^r(\R^2\setminus\{0\})$, and a norm whose unit ball $B$ is a Euclidean polygon. We first make some general remarks about smooth norms.

\begin{lemma}\label{lemma:norm_identity}
	Assume $\|\cdot\|$ is a $C^1$-smooth norm on the plane. Then  for any $x\ne0$ the linear functional $\eta_x=\nabla_x\|\cdot\|$ has norm $1$ and satisfies $\eta_x(x)=\|x\|$. 	
\end{lemma}
\begin{proof}
	Fix $x\ne0$.
	Differentiate the equality $\|tx\|=t\|x\|$ at $t=1$ to get $\eta_x(x)=\|x\|$, which also implies $\|\eta_x\|_*\ge1$.
	On the other hand, for any $y\in\R^2$, $\|x+t(y-x)\|=\|(1-t)x+ty\|\le(1-t)\|x\|+t\|y\|$ for all $t\in[0,1]$, so 
	$\frac{\|x+t(y-x)\|-\|x\|}{t}\le\|y\|-\|x\|$ for all  $t\in(0,1]$. Let $t\to0$ to get
	\begin{equation*}
		\|y\|-\eta_x(x)=
		\|y\|-\|x\|\ge\lim_{t\to0}\frac{\|x+t(y-x)\|-\|x\|}{t}=\frac{d}{dt}\|x+t(y-x)\|\Bigl|_{t=0}\Bigr.
		=\eta_x(y-x),
	\end{equation*}
	thus
	$\eta_x(y)\le\|y\|$ for any $y\in\R^2$, implying $\|\eta_x\|_*\le1$.
\end{proof}
\begin{lemma}\label{lemma:cr smooth}
	Assume $\|\cdot\|$ is a $C^r$-smooth norm on the plane, $r\ge1$. Then the unit sphere of the norm admits a regular $C^r$-smooth parametrisation. 
\end{lemma}
\begin{proof}
	Let $\theta(t)=u(t)/\|u(t)\|$, where $u(t)=(\cos t,\sin t)$ is a standard parametrisation of a Euclidean circle. Then $\theta(t)$ parametrises the unit sphere of $\|\cdot\|$. To see that $\theta\in C^r$, observe that $\|u(t)\|\ne0$ for all $t$, so the numerator of any derivative of $\theta(t)$ is $C^\infty$ and denominator is a non-zero $C^r$ function, which is a power of $\|u(t)\|$.
	
	To check that $\theta(t)$ is regular, that is, $\theta'(t)\ne0$ for all $t$, we note that by the chain rule $\theta'(t)$ is a linear combination of two vectors orthogonal in Euclidean sense: $u(t)$ and $u'(t)$, with non-zero coefficient $1/\|u(t)\|$ for $u'(t)$.
\end{proof}
\begin{theorem}\label{theorem:cr-smooth}
	Assume $n\ge3$ and $\|\cdot\|$ is a $C^r$-smooth 
	strictly convex 
	norm, $r\ge1$. 
	Let 
	$\theta$ be a $C^r$-smooth parametrisation of its unit sphere $\partial B$ 
	and
	$P_{\theta(t)}=(\theta(t),x_2(t),\dots,x_n(t))\in E_n^{\|\cdot\|}$ for all $t$. 
	Then $x_k(t)$ is $C^r$-smooth for every $2\le k\le n$.
\end{theorem}
\begin{proof}
	Note first that Lemma~\ref{lemma: edge length of polygons containing a fixed vector is constant} guarantees that $\|\cdot\|$ has an $n$-gon uniqueness property.
	Fix any $x_1\in\partial B$, without loss of generality assume that $\theta(0)=x_1$. We will show that there is an open neighbourhood $U$ of $t=0$ such that $x_k|_U\in C^r(U)$ for all $2\le k\le n$. 
	Since this statement holds for any $x_1\in\partial B$, this implies that $x_k(t)\in C^r$ globally as $\partial B$ is compact and connected, and $\|\cdot\|$ has an $n$-gon uniqueness property.

	For each $2\le k\le n$, let $x_k=x_k(0)$, let $t_k$ be such that $\theta(t_k)=x_k$ and $\theta_k(t)=\theta(t+t_k)$. Additionally, let $\theta_1(t)=\theta(t)$ and $s_1(t)=t$. We also put $\theta_{n+1}(t)=\theta_1(t)$.
	
	We use Implicit Function theorem for $C^r$-smooth mappings, see, for example~\cite[\S5 of Chapter~1]{Lang}. We let $t$ be a free variable,  
	$(y_1,\dots,y_n)=(s_2,\dots,s_n,e)$ be dependent variables and $F=(\Psi_1,\dots,\Psi_n)$, where  $\Psi_k(t;s_2,\dots,s_n,e)=\|\theta_{k+1}(s_{k+1})-\theta_k(s_k)\|-e$, $1\le k\le n$. Since the norm $\|\cdot\|$ and $\theta_k$ are  $C^r$ smooth functions, we conclude that $F$ is $C^r$ on $(t;s_2,\dots,s_n,e)\in\R\times\R^{n}$. In the definitions of $\Psi_1$ and $\Psi_n$ we have that $s_1=s_{n+1}$ are simply aliases for the free variable $t$. Using that $P=(x_1,\dots,x_n)\in E_n$, we conclude that the vector $(0;0,\dots,0,e(P))$ is a solution to the constraint $F=(0,\dots,0)$.
	
	To finish the proof, we will complete the following tasks:
	\\
	(1) We will show that the assumptions of the Implicit Function theorem hold. This would then imply that there is an open neighbourhood $U\subseteq\R$ of $t=0$ and $C^r$ smooth real-valued functions $s_k(t)$, $2\le k\le n$, and $e(t)$ defined in $U$, such that $s_k(0)=0$ for each $2\le k\le n$ and the $n$-tuple consisting of $x_k(t)=\theta_k(s_k(t))\in C^r$, $1\le k\le n$, satisfies $\|x_{k+1}(t)-x_k(t)\|=e(t)$ for all $1\le k\le n$.\\ 
	(2) We will check that there is an open neighbourhood $\tilde U\subseteq U$ of $0$ such that $x_{k+1}(t)\in (x_k(t),x_{k+2}(t))_X$ for every $1\le k\le n$ and every $t\in \tilde U$. This implies that for any $t\in \tilde U$ the $n$-tuple $(x_1(t),\dots,x_n(t))$ is an inscribed polygon, and hence it coincides with the equilateral $n$-gon  $P_{x_1(t)}$, due to $n$-gon uniqueness property, see Lemma~\ref{lemma: edge length of polygons containing a fixed vector is constant}.
	
	Note that once (1) is obtained, (2) follows from $x_{k+1}\in (x_k,x_{k+2})_X$ and continuity of all $x_i(t)$ in a neighbourhood of $0$.
	So we are left to check that the assumptions of the Implicit Function theorem are satisfied, in other words, that the kernel of the Jacobian matrix 
	\begin{equation}\label{eq:jacob-cr}
		J=D_{(s_2,\dots,s_n,e)}(\Psi_1,\dots,\Psi_n)|_{(t;s_2,\dots,s_n,e)=(0;0,\dots,0,e(P))} 
	\end{equation}
	is trivial. 
	
	Let $v_k=x_{k+1}-x_{k}$; let $\lambda_k=\theta_k'(0)$ be the tangent vector to $\partial B$ at $x_k$, $1\le k\le n$. Define further linear functionals $\eta_{v_k}=\nabla_{v_k}\|\cdot\|$. We claim that
	\begin{equation}\label{eq:aibi-general_norm} 
		a_k:=\eta_{v_k} (\lambda_k)>0
		\qquad\text{and}\qquad	
		b_k:=\eta_{v_k}(\lambda_{k+1})>0,
		\qquad
		1\le k\le n
		.
	\end{equation}
	Indeed, using acute visibility of the equilateral polygon $P$, see Lemma~\ref{lemma: all equilateral polygons have acute visibility}, and
	Monotonicity Lemma~\ref{lemma: distance function around boundary in non-decreasing}, we get that
	$\|x_{k+1}-\theta_k(t)\|$ is a decreasing function in a neighbourhood of $0$, hence differentiating gives $\eta_{v_k} (-\lambda_k)\le0$, implying $a_k\ge0$. Similarly, $b_k\ge0$ follows from the fact that $\|\theta_{k+1}(t)-x_k\|$ is an increasing function of $t$.
	
	Assume $a_k=0$ for some $1\le k\le n$, i.e.\ $\eta_{v_k}(\lambda_k)=0$. Note that letting $\eta_{x_k}=\nabla_{x_k} \|\cdot\|$ and differentiating $\|\theta_k(t)\|\equiv1$ at $t=0$ we obtain $\eta_{x_k}(\lambda_k)=0$ as well. Since both linear functionals $\eta_{v_k}$ and $\eta_{x_k}$ are defined on $\R^2$, have norm $1$ by Lemma~\ref{lemma:norm_identity} and vanish on the same non-zero vector $\lambda_k$, this implies $\eta_{v_k}=\pm\eta_{x_k}$. 
	
	However, $\eta_{v_k}=\eta_{x_k}$ is impossible, as $\eta_{v_k}(v_k)=\|v_k\|>0$ by Lemma~\ref{lemma:norm_identity} and $\eta_{x_k}(v_k)=\eta_{x_k}(x_{k+1})-\eta_{x_k}(x_k)\le1-\|x_k\|=0$, using again Lemma~\ref{lemma:norm_identity}.
	Hence $\eta_{v_k}=-\eta_{x_k}$, implying $\eta_{v_k}(v_k/\|v_k\|)=1=\|x_k\|=\eta_{x_k}(x_k)=\eta_{v_k}(-x_k)$. Note that the set $L=\{z\colon \eta_{v_k}(z)=1\}$ is a supporting line of the unit ball $B=\{\|z\|\le1\}$, so since $\|\cdot\|$ is strictly convex and both $v_k/\|v_k\|,-x_k\in L\cap\partial B$, we get $v_k/\|v_k\|=-x_k$, i.e.\ $x_{k+1}=x_k(1-\|v_k\|)$. Finally, using $\|x_{k+1}\|=\|x_k\|=1$ and $x_k\ne x_{k+1}$, we get $\|v_k\|=2$, so $x_{k+1}=-x_k$.	
	This is impossible by Remark~\ref{remark: strict acute visibility for equilaterals}.
	
	If $b_k=0$, then we similarly obtain $\eta_{v_k}=\pm\eta_{x_{k+1}}$ and reject $\eta_{v_k}=-\eta_{x_{k+1}}$. Then $\eta_{v_k}=\eta_{x_{k+1}}$ implying $v_k/\|v_k\|=x_{k+1}$ from strict convexity of $\|\cdot\|$, leading again to $x_k=-x_{k+1}$, a contradiction.
	
	We now prove that the Jacobian matrix~\eqref{eq:jacob-cr} has trivial kernel. Assume that the vector 
	$(\sigma_2,\dots,\sigma_n,\varepsilon)$ is in the kernel of the Jacobian matrix. Without loss of generality suppose $\varepsilon\ge0$.
	
	The definition of $\Psi_k$ implies $\displaystyle\frac{\partial\Psi_k}{\partial s_j}=0$ for $j\notin\{k,k+1\}$, so 
	$(\sigma_2,\dots,\sigma_n,\varepsilon)\in\ker J$ means that
	\begin{align*}
		&\frac{\partial \Psi_1}{\partial s_2}\sigma_2+
		\frac{\partial \Psi_1}{\partial e}\varepsilon=0\\
		&\frac{\partial \Psi_2}{\partial s_2}\sigma_2+
		\frac{\partial \Psi_2}{\partial s_3}\sigma_3+
		\frac{\partial \Psi_2}{\partial e}\varepsilon=0\\	
		&\dots\\
		&\frac{\partial \Psi_{n-1}}{\partial s_{n-1}}\sigma_{n-1}+
		\frac{\partial \Psi_{n-1}}{\partial s_n}\sigma_n+
		\frac{\partial \Psi_\textbf{}}{\partial e}\varepsilon=0\\	
		&
		\frac{\partial \Psi_n}{\partial s_n}\sigma_n+
		\frac{\partial \Psi_n}{\partial e}\varepsilon=0	
	\end{align*}
	where every partial derivative in the above system is evaluated at the point $(0;0,\dots,0,e(P))$.
	
	For $2\le k\le n-1$ we get, using $\frac{\partial\Psi_k}{\partial e}=-1$:
	\begin{equation}\label{eq:constant difference}
		0=\eta_{v_k}(\theta_{k+1}'(0))\sigma_{k+1}	
		-\eta_{v_k}(\theta_{k}'(0))\sigma_{k}
		-\varepsilon		
		=\eta_{v_k}(\lambda_{k+1})\sigma_{k+1}	
		-\eta_{v_k}(\lambda_{k})\sigma_{k}
		-\varepsilon		
		=b_k\sigma_{k+1}
		-a_k\sigma_k-\varepsilon,
	\end{equation}
	and for $k\in\{1,n\}$ we get:
	\begin{align}\label{eq:constant difference-n}
		0&=\eta_{v_1}(\theta_{2}'(0))\sigma_{2}-\varepsilon
		=\eta_{v_1}(\lambda_{2})\sigma_{2}-\varepsilon
		=b_1\sigma_{2}-\varepsilon, \nonumber \\
		0&=-\eta_{v_n}(\theta_n'(0))\sigma_n-\varepsilon=
		-\eta_{v_n}(\lambda_n)\sigma_n-\varepsilon=
		-a_n\sigma_n-\varepsilon.
	\end{align}
	In particular, $\varepsilon=b_1\sigma_2$.
	We first show that $\varepsilon=0$. If $\varepsilon\ne0$, then $\varepsilon>0$, therefore, using~\eqref{eq:aibi-general_norm} we get $\sigma_2>0$, then~\eqref{eq:constant difference} with~\eqref{eq:aibi-general_norm} imply that  $\sigma_{k+1}=(\varepsilon+a_k\sigma_k)/b_k>0$ for all $2\le k\le n-1$. Thus $\sigma_n>0$, which is a contradiction with the second identity of~\eqref{eq:constant difference-n}, which implies $\sigma_n=-\varepsilon/a_n<0$. 
	This proves $\varepsilon=0$, which in turn implies, using $a_k,b_k>0$ for all $1\le k\le n$ and~\eqref{eq:constant difference} with~\eqref{eq:constant difference-n}, that $\sigma_2=\dots=\sigma_n=0$.
	Therefore, the kernel of $J$ in~\eqref{eq:jacob-cr} is trivial.
\end{proof}

In subsequent sections we consider equilateral polygons inscribed in polygonal norms, which are a particular case of Minkowski plane $X$ with $B_X$ being a polygon itself, see Definition~\ref{def:polygonal}. Such norms may present a serious problem for the polygon uniqueness property, see examples in Remarks~\ref{remark: problem with 3-rectilinear} and~\ref{rem:no uniqueness property}. However, there are also many polygonal norms which do satisfy the polygon uniqueness property, as we show in Proposition~\ref{prop: difference between edges for P0}. The following theorem establishes a useful property of $x_k$ in all such cases whenever the unit sphere is a polygon.

\begin{theorem}\label{theorem:piecewise linear}
Let $X$ be a Minkowski plane, such that $B_X$ is a polygon; let $n\ge3$. Assume $X$ has the $n$-gon uniqueness property. If $\theta(t)$ is a piecewise linear parametrisation of $\partial B_X$ which is affine on each of its sides and $P(t)=(\theta(t),x_2(t),\dots,x_n(t))\in E_n^X$ for all $t$, then $x_k(t)$ is piecewise linear for all $2\le k\le n$.
\end{theorem}
\begin{proof}
If $\|\cdot\|$ is rectilinear, then the statement follows from Corollary~\ref{cor:m=4, n-uniqueness of polygon}, as the fact that $\theta$ is affine on each of the four sides of $\partial B_X$ implies that $\theta(t)$ is a rotation by an integer multiple of $\pi/2$ of $x_1(t)$, as defined in Corollary~\ref{cor:m=4, n-uniqueness of polygon}.

Assume now that $\|\cdot\|$ is not rectilinear.
In this case, let $x_1(t)=\theta(t)\colon[0,L]\to\partial B_X$ be a piecewise linear parametrisation of $\partial B_X$. For each $1\le k\le n$, denote $w_k(t)=(x_{k+1}(t)-x_k(t))/\|x_{k+1}(t)-x_k(t)\|=(x_{k+1}(t)-x_k(t))/e(t)$, where slightly abusing the notation we let $e(t)=e(P(t))$.

By Corollary~\ref{cor:increasing arg for equilateral polygons}, for each fixed $1\le k\le n$, the argument $\arg x_k(t)$ and the argument $\arg w_k(t)$ are (non-strictly) increasing functions.
	By Theorem~\ref{theorem: continuity of x_k}, 
	$x_k$, and therefore also $w_k$, are continuous functions into $\partial B_X$ for all $1\le k\le n$. Hence there is a partition $0=\tau_0<\tau_1<\dots<\tau_m=L$ of $[0,L]$, such that for every $1\le k\le n$ and every $1\le j\le m$, each image $x_k([\tau_{j-1},\tau_{j}])$ and each  $w_k([\tau_{j-1},\tau_{j}])$ is a subset of exactly one side of $\partial B_X$.
	Fix any $1\le j\le m$, let 
	$\lambda\in[0,1]$ be any; denote $t_1=\tau_{j-1}$ and $t_2=\tau_j$. For every $1\le k\le n$, consider the linear combination $y_k(\lambda)=\lambda x_{k}(t_1)+(1-\lambda)x_{k}(t_2)$ and let $P_{\lambda,t_1,t_2}=(y_1(\lambda),\dots,y_n(\lambda))$. Note that each $y_k(\lambda)$ belongs to the same side of $\partial B_X$ as $x_{k}(t_1)$ and $x_{k}(t_2)$. Observe that $P_{\lambda,t_1,t_2}\in \mathcal F_n^X$, which follows from $P(t_1),P(t_2)\in\mathcal F_n^X$.
	Moreover,
	\begin{align*}
		&\|y_{k+1}(\lambda)-y_k(\lambda)\|=
		\|
		\bigl(\lambda x_{k+1}(t_1)+(1-\lambda)x_{k+1}(t_2)\bigr)
		-
		\bigl(\lambda x_k(t_1)+(1-\lambda)x_k(t_2)\bigr)
		\|\\
		=&
		\|\lambda e(t_1)w_k(t_1)+(1-\lambda)e(t_2)w_k(t_2)\|
		=\lambda e(t_1)+(1-\lambda)e(t_2),
	\end{align*}
	where the last equality follows from the fact that $w_k(t_1)$ and $w_k(t_2)$ belong to the same side of $\partial B_X$, so $\frac{\alpha}{\alpha+\beta}w_k(t_1)+\frac{\beta}{\alpha+\beta}w_k(t_2)\in\partial B_X$ for any $\alpha,\beta\ge0$ and thus
	\begin{equation*}
		\|\alpha w_k(t_1)+\beta w_k(t_2)\|
		=(\alpha+\beta)\Bigl\|\frac{\alpha}{\alpha+\beta}w_k(t_1)+\frac{\beta}{\alpha+\beta}w_k(t_2)\Bigr\|
		=\alpha+\beta.
	\end{equation*} 
	Therefore, all edge lengths of the inscribed polygon $P_{\lambda,t_1,t_2}$ are equal to $\lambda e(t_1)+(1-\lambda)e(t_2)$, which is independent of $k$. Thus, $P_{\lambda,t_1,t_2}$ is equilateral, and from the $n$-gon uniqueness property, $P_{\lambda,t_1,t_2}=P(\lambda t_1+(1-\lambda)t_2)$. Therefore, for each $1\le k\le n$, $x_k(\lambda t_1+(1-\lambda)t_2)=y_k(\lambda t_1+(1-\lambda)t_2)=\lambda x_k(t_1)+(1-\lambda)x_k(t_2)$, so $x_k$ is linear on $[t_1,t_2]=[\tau_{j-1},\tau_j]$.
\end{proof}

\section{Equilateral polygons inscribed in polygonal norms}\label{section: regularity constants in polygonal norms}

We will now focus on answering Question~\ref{qu:uniqueness} for the particular class of Minkowski planes: those equipped with a \textit{polygonal norm}. 

\begin{definition}\label{def:polygonal}
Let $m\ge4$ be an even integer. A polygonal $m$-norm, denoted $\|\cdot\|_m$, is a norm on $\C$ whose unit sphere is a regular $m$-gon with vertices $v_k=e^{2\pi(k-1) i/m}=\omega_0^{k-1}$, $\omega_0=e^{2\pi i/m}$, $1\le k\le m$.
We let $\V_m=\{v_1,\dots,v_m\}$,
$\dih{m}$ be the dihedral group of symmetries of $\partial B_1^{\|\cdot\|_m}(0)$,
$\myV_k(t)=v_k+t\frac{v_{k+1}-v_k}{\|v_{k+1}-v_k\|_m}$ be the point in $[v_k,v_{k+1}]$ with distance $t$ from $v_k$, where $t\in[0,\|v_1-v_2\|_m]$. Finally, 
for every $x\in[v_s,v_{s+1})$ we denote $a(x)=\|x-v_s\|_m$ and $b(x)=\|x-v_{s+1}\|_m$.

\end{definition}

We will write $\partial B_r^m$ for the sphere of radius $r$ around $0$ in $\|\cdot \|_m$ and  $\partial B^m$ if $r=1$. Letting $X=(\C,\|\cdot\|_m)$, we write
$(x,y)_m$ for the arc $(x,y)_{X}$ between $x,y\in\partial B^m$; $E_n^m$ for $E_n^X$, $P\sim_m Q$ for $P\sim_X Q$, $\myalpha(n,m)$ for $\myalpha(n,X)$ and $\mybeta(n,m)$ for $\mybeta(n,X)$. As usual, $|z|$ and $\arg(z)\in(-\pi,\pi]$ denote the modulus and argument 
of $z\in\C$. 
Using $\arg(1-z)=\frac12\arg(z)-\text{sgn}(\arg(z))\frac\pi2$, for $|z|=1$, we note for future reference that 
\begin{equation}\label{eq:argument of vk-vl}
	\arg(v_{l}-v_k)\equiv \tfrac\pi2+(l+k-2)\tfrac\pi{m}\pmod{2\pi},
	\quad
	\text{for $1\le k<l\le m$}
	.
\end{equation}

\subsection*{Fundamental properties of polygonal norms}

Our first aim is to find a formula for a distance between any two points from $\partial B^m$.
\begin{lemma}\label{lemma:norm_horiz_vert}
	Let $m\geq 4$ be even and $z=t+is\in\C$.
	Then 
	\begin{equation*}
		\|z\|_m=
		\begin{cases}
			t+|s|\tan(\pi/m),&\text{ if }|\arg(z)|\le2\pi/m;\\
			s+|t|\tan(\pi/m),&\text{ if }|\arg(z)-\pi/2|\le2\pi/m\text{ and }m\equiv 0\pmod{4};\\
			s\sec(\pi/m),&\text{ if }|\arg(z)-\pi/2|\le\pi/m\text{ and }m\equiv 2\pmod{4}.
		\end{cases}	
	\end{equation*}	
\end{lemma}

\begin{proof}
	If $|\arg(z)|\le2\pi/m$ and $t>0$, then $\|z\|_m-t=|s|\tan(\pi/m)$ from
	the right triangle with vertices $z,z_1=t$ and $z_2=\|z\|_m$. 
	If $|\arg(z)-\pi/2|\le2\pi/m$ 
	and $m\equiv0\pmod 4$, 
	then 
	$z'=s+it\in\partial B_{\|z\|_m}^m$ and
	$|\arg(z')|\le2\pi/m$ imply $\|z\|_m=\|z'\|_m=s+|t|\tan(\pi/m)$. 
	Finally, if $|\arg(z)-\pi/2|\le\pi/m$ and
	$m\equiv 2\pmod{4}$,
	then $\cos(\pi/m)=s/\|z\|_m$
	from the triangle with vertices $0$, $is$ and $\|z\|_mv_{1+\frac{m-2}{4}}$.
\end{proof}

\begin{lemma}\label{lem:arg_diagonal}
	Let $m\ge4$ be even; $2\le2j\le m/2$, $x\in[v_j,v_{j+1}]$, $y_1\in[v_{1-j+m/2},v_{3-j+m/2}]_m$ and 
	$y_2\in[v_{1-j+m},v_{2-j+m}]$.
	Then $|\arg(x-y_1)|\le2\pi/m$ and   $|\arg(x-y_2)-\pi/2|\le\pi/m$.
\end{lemma}
\begin{proof}
	The desired inequalities follow from~\eqref{eq:argument of vk-vl} and
	\begin{align*}
		-\tfrac{\pi}{m}= 
		\arg(v_j-v_{1-j+m/2})\le 
		&\arg(x-y_1)
		\le \arg(v_{j+1}-v_{3-j+m/2})
		=\tfrac{2\pi}{m},\text{ and}\\
		\tfrac{\pi}{2}-\tfrac{\pi}{m}=
		\arg (v_j-v_{1-j+m})
		\le&\arg(x-y_2)
		\le\arg(v_{j+1}-v_{2-j+m})
		=\tfrac{\pi}{2}+\tfrac{\pi}{m}.\qedhere
	\end{align*}
\end{proof}

\begin{prop}\label{proposition: polygonal distance between points on unit sphere}
	Let $m\ge4$ be even, $x\in[v_1,v_2)$
	and $y\in[x,-x]_m$. If $y\in[v_k,v_{k+1}]$, then $\|x-y\|_m$ is equal to
	\begin{equation}
		\label{eq:formula for a distance in m norm}	
		\begin{cases}
			\|v_{k+1}-v_1\|_m-\Gamma_m\max\left(a,b\right)\cos\left(\frac{k\pi}{m}\right)-\Gamma_m\min\left(a,b\right)\cos\left(\frac{(k-2)\pi}{m}\right),
			&\text{ if $\frac{m}{2}\equiv k\pmod2$};\\
			\|v_{k+1}-v_1\|_m-(a+b)\sec\bigl(\tfrac{\pi}{m}\bigr)\cos\bigl(\tfrac{(k-1)\pi}{m}\bigr),
			&\text{ if $\frac{m}{2}$ odd, $k$ is even},\\
			\|v_k-v_1\|_m+(\|v_1-v_2\|_m-(a+b))\cos\bigl(\frac{(k-1)\pi}{m}\bigr),
			&\text{ if $\frac{m}{2}$ even, $k$ is odd},
		\end{cases}
	\end{equation}
	where $a=a(x)=\|v_1-x\|_m$, $b=b(y)=\|v_{k+1}-y\|_m$ 
	and 
	$\Gamma_m=\sec(\pi/m)^{\sigma_m}$ with $\sigma_m=\mathbbm{1}_{(m/2)\notin2\mathbb{Z}}$.	
\end{prop}

\begin{proof}
	If $k=1$, then $y\in[x,v_2]$, 
	and indeed $\|v_1-v_2\|-(a+b)=\|x-y\|_m$.  
	
	If $k=1+\frac{m}{2}$, use $v_j=-v_{j+m/2}$ for $j=1,2$
	to get $\|x-y\|_m=2$. This gives second or third line of~\eqref{eq:formula for a distance in m norm}, 
	using $\|v_1-v_{k}\|_m=\|v_1-v_{k+1}\|_m=2$.
	For the rest of the proof, assume $2\le k\le m/2$.
	
	\underline{Case 1: $k$ is even}
	
	Consider
	$j=\frac{k}{2}\ge1$; let $\tilde{y}\in[v_j,v_{j+1}]$, $\tilde{x}\in[v_{m+1-j},v_{m+2-j}]$ be such that 
	$\|\tilde{x}-v_{m+1-j}\|_m=\|x-v_1\|_m$ and $\|\tilde{y}-v_j\|_m=\|y-v_k\|_m$.
		Use Lemma~\ref{lem:arg_diagonal} with $2\le k=2j\le m/2$ and $(x,y_2):=(\tilde{y},\tilde{x})$ to get $|\arg(\tilde{y}-\tilde{x})-\pi/2|\le\pi/m$. 
		Then by Lemma~\ref{lemma:norm_horiz_vert},  $\|x-y\|_m=\|\tilde{y}-\tilde{x}\|_m$ can be written in terms of $t=\text{Re}(\tilde{y}-\tilde{x})$ and $s=\text{Im}(\tilde{y}-\tilde{x})$.
		Let
		$\tilde{a}=|x-v_1|=|\tilde{x}-v_{m+1-j}|$, $\tilde{b}=|y-v_{k+1}|=|\tilde{y}-v_{j+1}|$,
		and use
		$v_{j+1}-v_{m+1-j}=\omega_0^{j}-\omega_0^{-j}
		=2i\sin\bigl(\tfrac{k\pi}{m}\bigr)$
		and~\eqref{eq:argument of vk-vl} for $\arg(v_{j+1}-v_j)=\tfrac\pi2+(k-1)\tfrac\pi{m}$, 
		get
		$t=(\tilde{b}-\tilde{a})\sin\bigl(\frac{(k-1)\pi}{m}\bigr)$ and $s=2\sin\bigl(\tfrac{k\pi}{m}\bigr)-(\tilde{a}+\tilde{b})\cos\bigl(\tfrac{(k-1)\pi}{m}\bigr)$, thus
	\begin{equation*}
		\|x-y\|_m=
		\begin{cases}
			2\sin\bigl(\tfrac{k\pi}{m}\bigr)-(\tilde a+\tilde b)\cos\bigl(\tfrac{(k-1)\pi}{m}\bigr)+\bigl|\tilde a-\tilde b\bigr|\sin\bigl(\tfrac{(k-1)\pi}{m}\bigr)\tan\bigl(\tfrac{\pi}{m}\bigr),&\text{ if }\tfrac{m}2\text{ is even};\\
			\bigl(2\sin\bigl(\tfrac{k\pi}{m}\bigr)-(\tilde{a}+\tilde{b})\cos\bigl(\tfrac{(k-1)\pi}{m}\bigr)\bigr)\sec\bigl(\tfrac{\pi}{m}\bigr),&\text{ if }\tfrac{m}2\text{ is odd}.
		\end{cases}
	\end{equation*}
	It remains to note that if $m/2$ is even then $\tilde{a}=a\cos\bigl(\tfrac{\pi}{m}\bigr)$, $\tilde{b}=b\cos\bigl(\tfrac{\pi}{m}\bigr)$ and $\|v_{k+1}-v_1\|_m=\|v_{j+1}-v_{1-j+m}\|_m=|v_{j+1}-v_{1-j+m}|= 2\sin\bigl(\tfrac{k\pi}{m}\bigr)$; and if $m/2$ is odd, then $\tilde{a}=a$, $\tilde{b}=b$ and $\|v_{k+1}-v_1\|_m=\|v_{j+1}-v_{1-j+m}\|_m=|v_{j+1}-v_{1-j+m}|\sec\bigl(\tfrac{\pi}{m}\bigr)= 2\sin\bigl(\tfrac{k\pi}{m}\bigr)\sec\bigl(\tfrac{\pi}{m}\bigr)$.         
	
	\underline{Case 2: $k$ is odd,} hence $k\ge3$.
	
	Consider
	$j=\lfloor\tfrac{m}{4}\rfloor+1-\tfrac{k-1}{2}
	=\tfrac{m}{4}+1-\tfrac{k-(1-\sigma_m)}{2}
	\ge1$, let $\tilde{x}\in[v_j,v_{j+1}]$, $\tilde{y}\in[v_{j+k-1},v_{j+k}]$ be such that
	$\|\tilde{x}-v_j\|_m=\|x-v_1\|_m$ and $\|\tilde{y}-v_{j+k-1}\|_m=\|y-v_k\|_m$. 
	Note 
	$2j\le m/2$,
	hence use Lemma~\ref{lem:arg_diagonal} with  $(x,y_1):=(\tilde{x},\tilde{y})$ to get $|\arg(\tilde{x}-\tilde{y})|\le2\pi/m$, so
	by Lemma~\ref{lemma:norm_horiz_vert}, $\|x-y\|_m=\|\tilde{x}-\tilde{y}\|_m=t+|s|\tan(\tfrac{\pi}{m})$ for 
	$t=\text{Re}(\tilde{x}-\tilde{y})$, $s=\text{Im}(\tilde{x}-\tilde{y})$. 
	Since $2j+k-(1-\sigma_m)=2+m/2$ and $1\le j<j+k-(1-\sigma_m)$,
	\eqref{eq:argument of vk-vl} implies
	$u=v_j-v_{j+k-(1-\sigma_m)}$ is horizontal 
	and points in the positive direction, hence $\text{Re}(u)=|u|=\|u\|_m=\|v_1-v_{k+\sigma_m}\|_m$.
	Let $\tilde{a}=|x-v_1|$ and $\tilde b_{\sigma_m}=|y-v_{k+\sigma_m}|$.
	
	If $m/2$ is even, then $\sigma_m=0$, so 
	$2j+k=\frac{m}2+3$ and $\text{Re}(u)=\|v_1-v_k\|_m$. Using~\eqref{eq:argument of vk-vl} to calculate arguments of $(v_{j+1}-v_j)$ and $(v_{j+k}-v_{j+k-1})$ we get
	$t=\|v_1-v_k\|_m+\tilde b_0\cos\bigl(\tfrac{k\pi}{m}\bigr) -\tilde a\cos\bigl(\tfrac{(k-2)\pi}{m}\bigr)$ and
	$s=\tilde b_0\sin\bigl(\tfrac{k\pi}{m}\bigr) +\tilde a\sin\bigl(\tfrac{(k-2)\pi}{m}\bigr)
	\ge0$, so 
	$\|x-y\|_m=
	\|v_1-v_k\|_m+
	(\tilde b_0-\tilde a)\cos\bigl(\tfrac{(k-1)\pi}{m}\bigr)
	\sec\bigl(\tfrac{\pi}{m}\bigr)$.
	This proves~\eqref{eq:formula for a distance in m norm}, 
	using $\tilde{a}=a\cos\bigl(\tfrac{\pi}{m}\bigr)$ and $\tilde b_0=(\|v_{k+1}-v_k\|_m-b)\cos\bigl(\tfrac{\pi}{m}\bigr)=(\|v_1-v_2\|_m-b)\cos\bigl(\tfrac{\pi}{m}\bigr)$.
	
	If $m/2$ is odd, then $\sigma_m=1$; using~\eqref{eq:argument of vk-vl} we get 
	$t=\|v_1-v_{k+1}\|_m-(\tilde{a}+\tilde b_1)\cos\bigl(\tfrac{(k-1)\pi}{m}\bigr)$ and
	$s=(\tilde b_1-\tilde{a})\sin\bigl(\tfrac{(k-1)\pi}{m}\bigr)$, 
	which proves~\eqref{eq:formula for a distance in m norm}, using 
	$\tilde a=a$ and $\tilde b_1=b$.
\end{proof}

\begin{corollary}\label{cor: preservation of distance going around a corner}
	Let $m\geq 4$ be even, $x,y\in \partial B^m$ belong to neighbouring edges of $\partial B^m$ with common vertex $v$. If $a'=\|x-v\|_m$ and $b'=\|y-v\|_m$, then 
	\begin{equation*}
		\|x-y\|_m=
		\begin{cases}
			\max(a',b')+\cos\bigl(\tfrac{2\pi}{m}\bigr)\min(a',b'),
			&\text{ if }m\equiv0\pmod4;\\
			a'+b', &\text{ if }m\equiv2\pmod4.
		\end{cases}		
	\end{equation*}
\end{corollary}

\begin{proof}
	Follows from Proposition~\ref{proposition: polygonal distance between points on unit sphere}.
\end{proof}

The statement below quantifies Lemmas~\ref{lemma: distance function around boundary in non-decreasing} and~\ref{lemma: arc trapped} for $\|\cdot\|_m$.
\begin{lemma}\label{lemma:increasing_norm}
	Let $m\geq 4$ be even and $x\in[v_1,v_2]\subseteq \partial B^m$.
\begin{enumerate}[label=(\alph*)]
		\item\label{eq:increasing_norm:pre-a} If $y_1,y_2\in [x, v_{m/2}]_m$ are such that $y_2\in[x,y_1)_m$, then $\|x-y_2\|_m<\|x-y_1\|_m$.
		\item\label{eq:increasing_norm:a} If $x\in (v_1,v_2]$, then $\|x-v_{m/2}\|_m<\|v_1-v_{m/2}\|_m=2$.
		\item\label{eq:increasing_norm:b} If $x\in[v_1,v_2]$, then $\|x-v_{1+m/2}\|_m=2$.
		\item\label{eq:increasing_norm:c} If $z\in[v_{m/2},v_{1+m/2}]$ is such that $\|z-v_{1+m/2}\|_m=\|x-v_1\|_m$, then  $\|x-y\|_m$ is constant for $y\in [v_{m/2},z]$ and strictly increases to $2$ as $y$ runs from $z$ to $v_{1+m/2}$.
		\item\label{eq:increasing_norm:d} $\|x-y\|_m=2$ for all $y\in[v_{1+m/2},v_{2+m/2}]$. 
	\end{enumerate}
	
\end{lemma}
\begin{proof}	
	The case $m=4$ is straightforward. Suppose $m\geq 6$. 
	As $\|\myV_1(t)-y\|_m$ strictly increases on $t\in[\|x-v_1\|_m,\|v_2-v_1\|_m]$, it is enough to 
	verify~\ref{eq:increasing_norm:pre-a} 
	for $y_1,y_2\in[v_k,v_{k+1}]$ with $2\le k\le \tfrac{m}2-1$.
	We consider two cases, depending on the parity of $\tfrac{m}2-k$. In Case~1, when $\tfrac{m}2-k$ is even, we also consider 
	$y_1\in[v_{m/2},v_{1+m/2}]$, to prove~\ref{eq:increasing_norm:a}--\ref{eq:increasing_norm:c}. The claim of~\ref{eq:increasing_norm:d} holds as 
	$v_{j+m/2}=-v_j$ for $j=1,2$.
	Denote $a=\|x-v_1\|_m$, $b_j=\|y_j-v_{k+1}\|_m$ for $j=1,2$.
	
	Case 1: $k\equiv \tfrac{m}2\pmod 2$, $2\le k\le \tfrac{m}{2}$.
	By Proposition~\ref{proposition: polygonal distance between points on unit sphere}, 
	for $y_1,y_2\in[v_k,v_{k+1}]\cap[x,-x]_{m}$ 
	\begin{equation*}
		\|x-y_1\|_m-\|x-y_2\|_m=
		\begin{cases}
			(b_2-b_1)\cos\bigl(\tfrac{(k-2)\pi}{m}\bigr)\Gamma_m ,&\text{ if }b_1<b_2\le a;\\
			(b_2-b_1)\cos\bigl(\tfrac{k\pi}{m}\bigr)\Gamma_m
			,&\text{ if }a\le b_1<b_2.
		\end{cases}	
	\end{equation*}
	If $2\le k\le \tfrac{m}2-1$, then in both cases above the expression is strictly positive as $b_2>b_1$ and both cosines and $\Gamma_m$ are positive. 
	This implies $\|x-y_2\|_m<\|x-y_1\|_m$ also in the case $b_1< a< b_2$.
	If $k=\tfrac{m}2$, then statements~\ref{eq:increasing_norm:a} and~\ref{eq:increasing_norm:b} follow from Proposition~\ref{proposition: polygonal distance between points on unit sphere}; for~\ref{eq:increasing_norm:c}, if $y_2\in[v_{m/2},z]=[v_{m/2},y_1]$ then $a=b_1\le b_2$ so $\|x-z\|_m=\|x-y_2\|_m$ as $\cos\bigl(\tfrac{k\pi}{m}\bigr)=0$; and if $y_1\in(z,v_{1+m/2}]=(y_2,v_{1+m/2}]$ then $b_1< b_2=a$ so  $\|x-z\|_m<\|x-y_1\|_m$ as $\cos\bigl(\tfrac{(k-2)\pi}{m}\bigr)>0$.

	Case 2: $k\equiv 1+\tfrac{m}2\pmod2$ and $k\le \tfrac{m}2-1$. 
	Then the following is positive 
	by Proposition~\ref{proposition: polygonal distance between points on unit sphere}:
	\begin{equation*}
		\|x-y_1\|_m-\|x-y_2\|_m	
		=
		\begin{cases}
			(b_2-b_1)\sec\bigl(\tfrac{\pi}{m}\bigr)\cos\bigl(\tfrac{(k-1)\pi}{m}\bigr),&\text{if $\tfrac{m}2$ is odd and $k$ is even};\\
			(b_2-b_1)
			\cos\bigl(\tfrac{(k-1)\pi}{m}\bigr),&\text{if $\tfrac{m}2$ is even and $k$ is odd}.
		\end{cases}	\qedhere
	\end{equation*}
\end{proof}
\begin{corollary}\label{cor:increasing_norm}
	Let $m\geq 4$ be even and $x\in\partial B^m$. If  $x\in[v_1,v_2]$ and $0\le d< \|x- v_{m/2}\|_m$ then there exists a unique  $y\in[x,-x]_m$ such that $\|x-y\|_m=d$. Moreover, this point $y$ belongs to $[x,v_{m/2})_m$.
\end{corollary}
\begin{proof}
	This follows from the continuity of the norm $\|\cdot\|_m$ and Lemma~\ref{lemma:increasing_norm}\ref{eq:increasing_norm:pre-a}.
\end{proof}
\begin{corollary}\label{cor:formula_shift_for_m_any}
	Let $m\ge4$ be even and $1\le k\le m/2-1$. Assume $x\in[v_1,v_2)$, $y\in[v_k,v_{k+1})$,  $a=\|x-v_1\|_m$ and $b=\|y-v_{k+1}\|_m$. 
	Let 
	\begin{equation}\label{eq:gamma_k}
		\gamma_k
		={\cos\bigl(\tfrac{k\pi}{m}\bigr)}/{\cos\bigl(\tfrac{(k-2)\pi}{m}\bigr)}
		\text{ and }
		\gamma(k,a,b)=    \begin{cases}
			1,&\text{ if }k=1\text{ or if }k\equiv1+\tfrac{m}2\pmod{2},\\
			\gamma_k,&\text{ if }k\ge2,k\equiv \tfrac{m}2\pmod{2}\text{ and }a\ge b,\\
			\gamma_k^{-1},&\text{ if }k\ge2,k\equiv \tfrac{m}2\pmod{2}\text{ and } a< b	
			.
		\end{cases}
	\end{equation}
	Let $t,s\ge0$ be such that $x(t)=\myV_1(\|v_1-x\|_m+t)\in[v_1,v_2]$, 
	$y(s)=\myV_k(\|v_k-y\|_m+s)\in[v_k,v_{k+1}]$ and, in case $k\geq 2$, $k\equiv \tfrac{m}2\pmod{2}$ and $a<b$, additionally
	$\|x(t)-v_1\|_m\le\|y(s)-v_{k+1}\|_m$.
	Then
	$\|x(t)-y(s)\|_m=
	\|x-y\|_m$ if and only if
	$s=\gamma(k,a,b) t$. 
\end{corollary}
\begin{proof}
	The case $m=4$ follows trivially as $1\le k\le m/2-1$ implies $k=1$. Suppose $m\geq 6$. Applying Lemma~\ref{lemma:increasing_norm}\ref{eq:increasing_norm:pre-a} to $x(t)$ and $y(s)$ we get that in order to get full conclusion of Corollary~\ref{cor:formula_shift_for_m_any} it is enough to prove $\|x(t)-y(s)\|_m=\|x-y\|_m$ for $s=\gamma(k,a,b)t$.
	
	If $k\equiv1+\tfrac{m}2\pmod2$, then $s=t$ and, 
	by Proposition~\ref{proposition: polygonal distance between points on unit sphere}, $\|x(t)-y(t)\|_m-\|x-y\|_m=0$as $\|x(t)-v_1\|_m+\|y(t)-v_{k+1}\|_m=a+b$. 
	Note also that the case when $k=1$ is trivially satisfied.
	
	If $k\equiv \tfrac{m}2\pmod2$ and $k>1$, let $s=\gamma(k,a,b)t$ and 
	$\Gamma_m=\sec(\tfrac\pi{m})^{\sigma_m}$, where $\sigma_m=\mathbbm{1}_{(m/2)\notin2\mathbb{Z}}$.	
	
	\noindent If $a\ge b$, then
	$a+t> b-s$ whenever $t>0$, so by  Proposition~\ref{proposition: polygonal distance between points on unit sphere}, 
	using the first line of~\eqref{eq:formula for a distance in m norm}, 
	\begin{equation*}
		\Gamma_m^{-1}\bigl(\|x(t)-y(s)\|_m-\|x-y\|_m\bigr)=
		-t\cos\bigl(\tfrac{k\pi}{m}\bigr)+
		s\cos\bigl(\tfrac{(k-2)\pi}{m}\bigr)	
		=	-t\cos\bigl(\tfrac{k\pi}{m}\bigr)+
		\gamma_k  t\cos\bigl(\tfrac{(k-2)\pi}{m}\bigr)
		=0.
	\end{equation*} 
	If $a<b$, 
	then as long as $a+t\le b-s$,
	by the first line of~\eqref{eq:formula for a distance in m norm} of Proposition~\ref{proposition: polygonal distance between points on unit sphere}, we have 
	\begin{equation*}
		\Gamma_m^{-1}\bigl(\|x(t)-y(s)\|_m-\|x-y\|_m\bigr)
		=	
		s\cos\bigl(\tfrac{k\pi}{m}\bigr)
		-t\cos\bigl(\tfrac{(k-2)\pi}{m}\bigr)
		=
		\gamma_k^{-1}t\cos\bigl(\tfrac{k\pi}{m}\bigr)
		-t\cos\bigl(\tfrac{(k-2)\pi}{m}\bigr)
		=
		0.\qedhere 
	\end{equation*}

\end{proof}

We are now able to answer Question~\ref{qu:uniqueness}\ref{qu:it:uniqueness:i:polygon} in the affirmative in a large number of cases.

\subsection*{Uniqueness of equilateral polygons in a polygonal $4$-norm}

We first answer Question~\ref{qu:uniqueness}~\ref{qu:it:uniqueness:i:polygon} in the negative for equilateral triangles. 

\begin{example}\label{example: non-uniqueness in 3-rectilinear}
	For every $x\in\partial B^4$ there exist at least three non-equivalent inscribed equilateral triangles containing $x$. For any $x\in\partial B^4\setminus\frac12(\V_4+\V_4)$ there exists an inscribed equilateral triangle containing $x$ that possesses no symmetries.
\end{example}

\begin{proof}
	Assume first $x\in\V_4$, without loss of generality, $x=v_1=1$. Then for every $c\in (0,1]$, $x\in Q_c=(1,(1-c)+ic,(1-c)-ic)\in E_3^4$, see also Remark~\ref{remark: problem with 3-rectilinear}; clearly $Q_c\not\sim_4 Q_{c'}$ for $c\ne c'$.
	
	Assume now $x=t+is\in (v_1,v_2)$, then $t=1-s\in(0,1)$. From above, $x\in T_1:=Q_{s}\in E_3^4$. We also have $x\in T_2:=(x,v_3,v_4)\in E_3^4$ and  $x\in T_3:=(x,i,-t+is)\in E_3^4$.
	
	Note that 
	$T_1,T_2,T_3$ are 
	non-equivalent equilateral triangles, all containing $x$, and $e(T_2)=2\notin\{2s,2t\}=\{e(T_1),e(T_3)\}$.
	This does not contradict Lemma~\ref{lemma: edge length of polygons containing a fixed vector is constant} as the case of a $3$-rectilinear pair was specifically excluded.
	Moreover, if $x\ne\frac12(v_1+v_2)$, then $T_2$ has no symmetries.  
\end{proof}

\begin{figure}[ht!] 
	\begin{center} 
		        \begin{tikzpicture}
            \coordinate (A) at (1,0); 
            \coordinate (B) at (0,1); 
            \coordinate (C) at (-1,0); 
            \coordinate (D) at (0,-1); 
            \coordinate (E) at (0.6,0.4);
            \coordinate (F) at (-0.6,0.4);
            \coordinate (G) at (0.6,-0.4);
                \draw[dashed] (A)--(B)--(C)--(D)--(A);
                \draw (E)--(B)--(F)--(E);
                \draw (E)--(C)--(D)--(E);
                \draw (E)--(A)--(G)--(E);
                \foreach \n in {(A),(B),(C),(D),(E),(F),(G)}
                    \node at \n[circle,fill,inner sep=0.75pt]{};
                \node at (A)[shift={(0.2,0)}, scale=0.75]{$v_1$}; 
                \node at (B)[shift={(0,0.2)}, scale=0.75]{$v_2$};
                \node at (C)[shift={(-0.2,0)}, scale=0.75]{$v_3$};
                \node at (D)[shift={(0,-0.2)}, scale=0.75]{$v_4$};
                \node at (E)[shift={(0.15,0.1)}, scale=0.75]{$x$};
        \end{tikzpicture}
	\end{center}
	\caption{Three equilateral triangles in a rectilinear norm, all containing the same unit vector $x$.
	}
\end{figure}
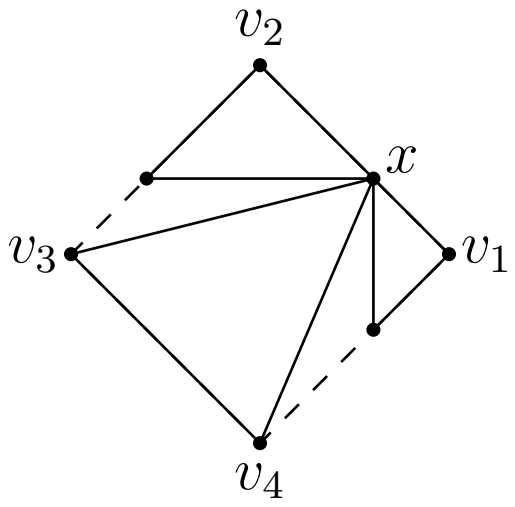

For the rest of this subsection we consider the case $n\geq m=4$. We first establish the norm regularity constants in rectilinear norms. 

\begin{theorem}\label{theorem: m=4, n>= 4, alpha=beta}
	If $n\geq 4$, then $\myalpha(n,4)=2/\left(\lceil n/4\right\rceil)$ and $\mybeta(n,4)=2/\left(\left\lfloor n/4\right\rfloor +1\right)$, i.e. $\myalpha(n,4)=\mybeta(n,4)$ if and only if $n$ is not a multiple of 4. 
\end{theorem}

\begin{proof}
	Suppose first that $n=4k$ is a multiple of $4$. Assume $t\in[0,\tfrac{2}{k}]$ is fixed. Let
	\begin{equation}\label{eq:n=4k_e}
		e_t=\begin{cases}
			(2-t)/k, &\text{if }0\le t\le2/(k+1),\\
			t,&\text{if }2/(k+1)\leq t\leq 2/k. 
		\end{cases}
	\end{equation}
	Let, for each $1\le j\le k$ and $0\le s\le 3$,  
	\begin{equation}\label{eq:n=4k_xj}
		u_{sk+j}(t)= \myV_{s+1}\left(t+(j-1)e_t\right),
	\end{equation} 
	then the following is an equilateral polygon with edge length $e_t$:
	\begin{equation}\label{eq:equi_pol_4k}
		P_t^{(n)}=P_t^{(4k)}=(u_1(t),\dots,u_{4k}(t)),
		\quad
		u_1(t)=\myV_1(t).
	\end{equation}
	To see this, use
	Corollary~\ref{cor: preservation of distance going around a corner} to verify  $\|u_k(t)-u_{k+1}\|_4=e_t$, since $\|u_{k+1}(t)-v_2\|_4=t$, and 
	$ \|u_k(t)-v_2\|_4=2-t-(k-1)e_t=e_t\ge t$ if $t\in[0,\frac2{k+1}]$, and 
	$ \|u_k(t)-v_2\|_4=e_t=t$ if $t\in[\frac2{k+1},\frac2{k}]$.
	Moreover, as all $u_j$ are continuous on $[0,2/k]$ and $u_j(2/k)=u_{j+1}(0)$ for all $1\le j\le k-1$, 
	$\myalpha(n,4)=\max_{0\le t\le 2/k} e_t=\tfrac2k$
	and 
	$\mybeta(n,\|\cdot\|_4)=\min_{0\le t\le 2/k} e_t=\tfrac2{k+1}$. 
	
	Assume now $n$ is not a multiple of 4, let $k=\lfloor n/4\rfloor$. We show 
	$\myalpha(n,4)=\mybeta(n,4)=e$, where
	\begin{equation}\label{eq:n not 4k, e}
		e=e_{2/(k+1)}=2/(k+1).
	\end{equation}
	Fix $t\in [0,e]$.
	For each $1\le j\le k+1$ and  $1\le s\le 3$, let 
	\begin{equation}\label{eq:n not divis 4 xj}
		x_j(t)= \myV_1\left(t+(j-1)e\right)
		\qquad\text{and}\qquad
		x_{s(k+1)+j}(t)=\myV_{s+1}(je).
	\end{equation}
	Note $x_{2k+2}(t)=v_3$ and $x_{3k+3}(t)=v_4$; define $P_t^{(n)}\in E_n^4$ containing $\myV_1(t)$, with $e(P_t^{(n)})=e$,
	and such that for all $x\in[v_1,v_2]$ there exists $t\in[0,e]$ with $x\in P_t^{(n)}$ as follows: 
	\begin{equation}\label{eq:equi_pol_4k+3}
		\begin{aligned}
			&P_t^{(4k+3)}=(x_1(t),\dots,x_{4k+3}(t)),\\
			&P_t^{(4k+1)}=P_t^{(4k+3)}\setminus\{v_3,v_4\}
			\quad\text{and}\quad 
			P_t^{(4k+2)}=P_t^{(4k+3)}\setminus\{v_3\}.
		\end{aligned}\qedhere
	\end{equation}
\end{proof}

We now use Theorem~\ref{theorem: m=4, n>= 4, alpha=beta} to answer Question~\ref{qu:uniqueness}\ref{qu:it:uniqueness:i:polygon} in case $m=4$. 

\begin{lemma}\label{lem:m=4, n=4k: uniqueness of polygon}
	If $n$ is divisible by $4$, then $\|\cdot\|_4$ has $n$-gon uniqueness property.  
	In this case, an equilateral polygon $P\in E_n^4$ satisfies $\symmetry(P)\sim_4 P$ for some reflection $\symmetry\in\dih{4}$ if and only if $P\sim_4 P^{(n)}_0$ or $P\sim_4 P_{2/(1+n/4)}^{(n)}$, with $P_t^{(n)}$ defined in~\eqref{eq:equi_pol_4k}.
\end{lemma}

\begin{proof}
	Let $k=n/4$; assume $x\in[v_1,v_2]$ is fixed and $x\in Q=(y_1,\dots,y_n)\in E_n^4$. The proof of Theorem~\ref{theorem: m=4, n>= 4, alpha=beta} implies that there exists $t\in[0,2/k]$ such that
	$x\in P_t^{(n)}\in E_n^4$, see~\eqref{eq:equi_pol_4k}, hence $e(Q)=e(P_t^{(n)})=e_t$, by Lemma~\ref{lemma: edge length of polygons containing a fixed vector is constant}. Thus, for $n$-gon uniqueness it is enough to assume $x=u_1(t)=y_1$ and show $Q\sim_4 P_t^{(n)}$. 
Recall that $P_t^{(n)}=(u_1(t),\dots,u_n(t))$, where $u_j(t)$ are defined by~\eqref{eq:n=4k_xj}.
	
	It is easy to get 
	$y_j=u_j(t)$ for all $1\le j\le k$, see~\eqref{eq:n=4k_xj}; then  $\|y_k-v_2\|_4=\|u_k(t)-v_2\|_4=2-t-(k-1)e_t$.
	
	If $2/(k+1)<t\le 2/k$, then $e(Q)=e_t=t$ and $\|y_k-v_2\|_4=2-kt<t=e_t$, so $y_j=u_j(t)$ first for all $k+1\le j\le 2k$, then for all $2k+1\le j\le 3k$ and all $3k+1\le j\le 4k$, using  $\|y_{2k}-v_3\|_4<e_t$, $\|y_{3k}-v_4\|_4<e_t$ and Corollary~\ref{cor: preservation of distance going around a corner}. Thus, $Q\sim_4 P_t^{(n)}$.
	
	If $0\le t<2/(k+1)$ then $\|y_1-v_1\|_4=t<e_t$, so $y_n=u_n(t)$, by Corollary~\ref{cor: preservation of distance going around a corner}, hence $y_j=u_j(t)$ for all $3k+1\le j\le4k$.  
	Repeating this argument we get $y_j=u_j(t)$ for all $2k+1\le j\le3k$ and all $k+1\le j\le2k$, using
	$\|y_{3k+1}-v_4\|_4=t<e_t$ and $\|y_{2k+1}-v_3\|_4=t<e_t$. Thus, $Q\sim_4 P_t^{(n)}$.
	
	If $t=2/(k+1)$, then $\|y_1-v_1\|_4=\|y_k-v_2\|_4=t=e_t$. Using Corollary~\ref{cor: preservation of distance going around a corner}, we conclude that $y_{k+1}=\myV_2(t_1)$ and $y_{4k}=\myV_4(2-t_2)$ with $0\le t_1,t_2\le2/(k+1)$, hence $z_1=y_{2k}\in [v_2,v_3]$ and $z_2=y_{3k+1}\in[v_4,v_1]$ with $\|z_{r}-v_{r+2}\|_4=4/(k+1)-t_r$. If $\min\{t_1,t_2\}<2/(k+1)$, then $[v_3,v_4]\cap Q$ has less than $k$ vertices; this is impossible by Corollary~\ref{cor: preservation of distance going around a corner}, since $e(Q)=2/(k+1)$. Thus $t_1=t_2=2/(k+1)$, so $y_j=u_j(t)$ for all $k+1\le j\le 2k$ and $3k+1\le j\le 4k$. Using Corollary~\ref{cor: preservation of distance going around a corner} again, we conclude $y_j=u_j(t)$ for all $2k+1\le j\le 3k$, thus $Q\sim_4 P_t^{(n)}$.
	
Assume now $P\in E_n^4$ satisfies $\symmetry(P)\sim_4 P$ for some reflection $\symmetry\in\dih{4}$. Let $t\in[0,\frac2{k}]$ be such that
$P\sim_4 P_t^{(n)}$. Assume $P\not\sim_4 P_0^{(n)}$, then $0<t<2/k$, as $P_0^{(n)}\sim_4 P_{2/k}^{(n)}$.  
In this case, $\|u_k(t)-v_2\|_4=\|u_{2k}(t)-v_3\|_4=2-t-(k-1)e_t>0$, using~\eqref{eq:n=4k_e}, and $\|u_1(t)-v_1\|_4=t>0$.
So existence of $\symmetry\in\dih{4}$ such that $\symmetry(P_t)\sim_4 P_t^{(n)}$ is equivalent to $\symmetry(u_1(t))\in\{u_k(t),u_{2k}(t)\}$, and so $2-t-(k-1)e_t=t$, thus $t=2/(k+1)$ by~\eqref{eq:n=4k_e}.
\end{proof}

\begin{lemma}\label{lem:m=4, n not 4k:uniqueness of polygon}
	Let $n\in\{4k+1,4k+2,4k+3\}$, where $k\ge1$, and $x\in\partial B^4$ belong to $[v_1,v_2]$. Then an equilateral $P\in E_n^4$ containing $x$ is unique if and only if 
	$n$ is odd and $\|x-v_1\|_4\ne 2j/(k+1)$ for all $j_0\le j\le k+1-j_0$, where $j_0\in\{0,1\}$ is such that $j_0\equiv(n+1)/2\pmod2$.
\end{lemma}
\begin{proof}
	Note first that if $x\in P\in E_n^4$, 
	then by Theorem~\ref{theorem: m=4, n>= 4, alpha=beta} and~\eqref{eq:n not 4k, e},  $e(P)=e=2/(k+1)$.
Let $t=\|x-v_1\|_m$, then using the definition of $P_t^{(n)}$ in~\eqref{eq:equi_pol_4k+3}, 
	it suffices to prove the statement of this lemma for $0\le t\leq e=2/(k+1)$. 
	
	We show first that if $n\equiv2\pmod4$ and $t\in[0,e]$ is any or if $n$ is odd and $t=e$, then there are infinitely many pairwise non-equivalent equilateral $n$-gons containing $x$; we also show that if $(n,t)=(4k+3,0)$, then there are three pairwise non-equivalent equilateral $n$-gons containing $x$. 
	
	Let $y_j^{(t)}=x_j(t)$ for all $1\le j\le 2k+1$ and $3k+4\le j\le n$, where $x_j(t)$ is defined by~\eqref{eq:n not divis 4 xj}. 
	For each $\tau\in(0,e]$, let 
	$y_{2k+2+j}^{(\tau)}=\myV_3\left(\tau+(j-1)e\right)$ for $1\le j\le k+1$; note $y_{k+1}^{(e)}=v_2$ and define
	\begin{align*}
		&Q_{\tau}^{(4k+2,t)}=(y_1^{(t)},\dots,y_{2k+1}^{(t)},y_{2k+3}^{(\tau)},\dots,y_{3k+3}^{(\tau)},y_{3k+4}^{(t)},\dots,y_{4k+3}^{(t)}),\\  
		&		Q_{\tau}^{(4k+1,e)}=Q_{\tau}^{(4k+2,e)}\setminus\{v_2\},\\
		&Q_{\tau}^{(4k+3,e)}=Q_{\tau}^{(4k+2,e)}\cup\{v_1\}
		.
	\end{align*}
	For all $(n,t)\in\{4k+2\}\times[0,e]\cup\{4k+1,4k+3\}\times\{e\}$, we have $x=y_1\in Q_\tau^{(n,t)}$, $|Q_\tau^{(n,t)}|=n$ and, by Corollary~\ref{cor: preservation of distance going around a corner},
	$Q_{\tau}^{(n,t)}\in E_n^4$ with $e(Q_{\tau}^{(n,t)})=e$. It is clear $Q_{\tau}^{(n,t)}\not\sim_4Q_{\tau'}^{(n,t)}$ for distinct $\tau,\tau'\in(0,e]$. 
	
	For $(n,t)=(4k+3,0)$, let $P_0^{(4k+4)}$ be defined as in Theorem~\ref{theorem: m=4, n>= 4, alpha=beta}, with vertices at all division points of $\partial B^4$ at distance $e=2/(k+1)$, starting at $v_1$. Then for each $s\in\{2,3,4\}$ we have $v_1\in Q_s^{(4k+3,0)}:=P_0^{(4k+4)}\setminus\{v_s\}\in E_{4k+3}^4$ and $Q_s^{(4k+3,0)}\not\sim_4 Q_{s'}^{(4k+3,0)}$ for $s\ne s'$.
	
	We now show that in all remaining cases, whenever  $(n,t)\in\{4k+1,4k+3\}\times(0,e)\cup\{(4k+1,0)\}$, the equilateral $n$-gon containing $x$ is unique. If $(n,t)=(4k+1,0)$, then assume $v_1\in Q=(y_1,\dots,y_n)\in E_n^4$ with $y_1=v_1$. Using notation of~\eqref{eq:n not divis 4 xj}, as $e(Q)=e=2/(k+1)$, we get $y_j=x_j(0)$ for all $1\le j\le k+1$ and $y_j=x_{j+2}(0)$ for $3k+2\le j\le 4k+1$.
	Therefore, $\|y_{k+1}-v_2\|_4 =\|y_{3k+2}-v_4\|=e$ and thus, 
	by Corollary~\ref{cor: preservation of distance going around a corner}, $y_{k+2}=\myV_2(t_1)$ and $y_{3k+1}=\myV_3(2-t_2)$ for $t_1,t_2\in[0,e]$. 
	Hence, for $r\in\{1,2\}$, $y_{2k+r}\in [v_{r+1},v_{r+2}]$ and $\|y_{2k+r}-v_3\|_4=2e-t_r$. By Corollary~\ref{cor: preservation of distance going around a corner}, 
	$e=\|y_{2k+1}-y_{2k+2}\|_4=2e-\min\{t_1,t_2\}$, so $t_1=t_2=e$, thus $Q\sim_4 P_0^{(4k+1)}$, see~\eqref{eq:equi_pol_4k+3}.
	
	Finally, assume $n\in\{4k+1,4k+3\}$, $Q=(y_1,\dots,y_n)\in E_n^4$, $y_1=x$ and $t\in(0,e)$. Use~\eqref{eq:n not divis 4 xj} and $e(Q)=e$ to get $y_j=x_{j+(4k+3-n)}(t)$ for $n-k+1\le j\le n$
	and $y_j=x_j(t)$ for all $1\le j\le k+1$, implying $\|y_{k+1}-v_2\|_4=e-t <e$, and so,
	by Corollary~\ref{cor: preservation of distance going around a corner}, $y_j=x_j(t)$ for $k+2\le j\le 2k+1$.

	As $\|y_{2k+1}-v_3\|_4=\|y_{n-k+1}-v_4\|_4=e=e(Q)$, conclude  
	$y_{2k+2},y_{n-k}\in[v_3,v_4]$, 
	$\|y_{2k+2}-v_3\|_4\le e,\|y_{n-k}-v_4\|_4\le e$ and $(n-k)-(2k+2)+1=n-3k-1\in\{k,k+2\}$ vertices of $Q$ between $y_{2k+2}$ and $y_{n-k}$ are all in $[v_3,v_4]$ and are $e$ apart. If $n=4k+1$, then  $|Q\cap[v_3,v_4]|=k$, hence $\|y_{2k+2}-v_3\|_4=\|y_{n-k}-v_4\|_4= e$ and $Q\sim_4 P_t^{(n)}$.
	If $n=4k+3$, then there is a unique way to find $k+2$ vertices in the edge $[v_3,v_4]$ of length $2$ with all neighbouring distances $e$, thus $Q\sim_4 P_t^{(n)}$. 
\end{proof}

\begin{corollary}
\label{cor:m=4, n-uniqueness of polygon}
The norm $\|\cdot\|_4$ has $n$-gon uniqueness property
if and only if $n$ is divisible by $4$.
In this case, the vertex functions of $P_t=(x_1(t),\dots,x_n(t))$ satisfy $x_{s(n/4)+j}(t)=\myV_{s+1}(t+(j-1)e_t)$, for $0\le s\le 3$, $1\le j\le n/4$ and $e=e_t=e(P_t)$. 
\end{corollary}
\begin{proof}
This follows from Lemma~\ref{lem:m=4, n=4k: uniqueness of polygon} and Lemma~\ref{lem:m=4, n not 4k:uniqueness of polygon}, as if $n$ is not divisible by $4$, then there are $x\in\partial B$ such that an equilateral polygon $P\in E_n^4$ is not unique.
The last statement follows from~\eqref{eq:n=4k_xj}.
\end{proof}
\subsection*{Uniqueness of equilateral polygons in polygonal $m$-norms, $m\ge6$}
In this section, we provide complete characterisations of the pairs $(n,m)$ for which the answers to Question~\ref{qu:uniqueness} are affirmative.
The case when $m=4$ has already been considered,
so for the rest of this section, we assume $m\geq 6$ is even. 

We start with the example of inscribed triangles in the case $(n,m)=(3,8)$, where we show that there is a uniqueness of an inscribed equilateral triangle in most but not all cases, and the side length is constant. Hence, this case provides a negative answer to Question~\ref{qu:uniqueness}~\ref{qu:it:uniqueness:i:polygon} and a positive answer to Question~\ref{qu:uniqueness}~\ref{qu:it:uniqueness:ii:edge length}.

\begin{example}\label{example_3_8}
	Let $(n,m)=(3,8)$. Then $\myalpha(3,8)=\mybeta(3,8)$. If $x$ is the mid-point of $[v_1,v_2]$, then there are uncountably many pairwise non-equivalent equilateral triangles containing $x$. For any other $x\in[v_1,v_2]$ there is a unique equilateral triangle containing $x$. 
\end{example}
\begin{proof}
	Using Proposition~\ref{proposition: polygonal distance between points on unit sphere}, we get that $\|v_1-v_2\|_8=2d$, where $d=\sqrt2-1$.	
	
	Assume first $x_1=u:=\tfrac12(v_1+v_2)$ is the midpoint of $[v_1,v_2]$, then $\|x_1-v_1\|_8=d$. 
	By Proposition~\ref{proposition: polygonal distance between points on unit sphere}, for $t\in[0,d]$ one has $Q_t=(u,\myV_4(t),\myV_6(t+d))\in E_3^8$ and $e(Q_t)=2-\frac{d}{\sqrt2}$. It is clear that $Q_t\not\sim_{8}Q_{t'}$ for $0\le t\ne t'\le d	$. By Lemmas~\ref{lemma: edge length of polygons containing a fixed vector is constant} and~\ref{lemma:increasing_norm}\ref{eq:increasing_norm:b} these are all possible equilateral polygons containing $x_1=u$, and $\length_3^8(u)=2-\frac{d}{\sqrt2}=1+\frac1{\sqrt2}$.
	
	Let $x_1\in[v_1,v_2]\setminus\{u\}$; by symmetry assume $a=\|x_1-v_1\|_8<\frac12\|v_1-v_2\|_8=d$.
	Let	 $w_2=\myV_3(a+d)$ and $w_3=\myV_6(d)$ be the middle of $[v_6,v_7]$. From above, $P_a=(x_1,w_2,w_3)\in E_3^8$ and $e(P_a)=2-\frac{d}{\sqrt2}$; thus $\myalpha(3,8)=\mybeta(3,8)$. Let $P=(x_1,x_2,x_3)\in E_3^8$, then 
	$\|x_2-x_1\|_8=e(P)=e(P_a)<\|x_1-v_4\|_8$, so $x_2=w_2$ by Corollary~\ref{cor:increasing_norm} (and $x_3=w_3$ if $a=0$). If $a>0$, then $x_3=w_3$ by
	Lemma~\ref{lemma:increasing_norm}\ref{eq:increasing_norm:c} and $\|x_2-v_3\|_8=d+a>d=\|w_3-v_7\|_8$. 
\end{proof} 

In the following two statements, Proposition~\ref{prop: difference between edges for P0} and Example~\ref{example: difference between edges for special cases}, we show that in the rest of the cases when $m\ge6$, we have a positive answer to Question~\ref{qu:uniqueness}~\ref{qu:it:uniqueness:i:polygon}. 

\begin{prop}\label{prop: difference between edges for P0}
	Let $m\ge6$ be even and $n\ge3$ be any.
	Then the polygonal norm $\|\cdot\|_m$ has the $n$-gon uniqueness property if and only if $(n,m)\ne(3,8)$. 
	
	Moreover, for $(n,m)\notin\{(3,6),(4,6),(5,6),(3,8),(3,10)\}$, if $P=(x_1,x_2,\dots,x_n)\in E_n^m$, $x_1\in[v_1,v_{2})$ and $x_2\in[v_{s},v_{s+1})$, where $1\le s\le m$, then 
	$s\in\{s_0-1,s_0\}$
	and, if $n$ is a factor of $m$, $s=s_0$, where $s_0=1+\lceil{m/n}\rceil$. Further, for such $(n,m)$ we have 
	$s_0\le m/2-1$ and
	$e(P)<\|x_1-v_{m/2}\|_m$.
\end{prop}
\begin{proof}
	For $(n,m)\in \{(3,6),(4,6),(5,6),(3,10)\}$ the proof of the $n$-gon uniqueness property is deferred until Example~\ref{example: difference between edges for special cases} 
	and the case $(n,m)=(3,8)$ has been considered in Example~\ref{example_3_8}. 
	For the remainder of the proof suppose that $(n,m)\not\in\{(3,6),(4,6),(5,6),(3,8),(3,10)\}$.
	Denote $d=\|v_1-v_2\|_m$. 
	
	Let us quickly check the inequality $s_0\le m/2-1$. If $n\ge m\ge6$, then this inequality is readily verified. If $3\le n<m$ and $n$ is a factor of $m$, then $s_0\le m/2-1$ holds for all $m\ge12$, and can be checked for $\{(4,8),(5,10)\}$. If $3\le n<m$ and $n$ is not a factor of $m$, then using $\lceil{m/n}\rceil\le1+m/n$ we verify $s_0\le m/2-1$ whenever $m\ge18$. Finally, for $3\le n<m\le16$ and $n$ not a factor of $m$ we note: $1+\lceil{16/n}\rceil\le1+\lceil{16/3}\rceil=7=8-1$,
	$1+\lceil{14/n}\rceil\le1+\lceil{14/3}\rceil=6=7-1$,
	$1+\lceil{12/n}\rceil\le1+\lceil{12/5}\rceil=4\le6-1$,
	$1+\lceil{10/n}\rceil\le1+\lceil{10/4}\rceil=4=5-1$,
	$1+\lceil{8/n}\rceil\le1+\lceil{8/5}\rceil=3=4-1$.
Here we excluded cases $(n,m)\in\{(3,8),(3,10)\}$ and all cases with $3\le n<m=6$.
	
	Suppose $x_1\in[v_1,v_2)$ and $P=(x_1,x_2,\dots,x_n)\in E_n^m$ be any equilateral $n$-gon containing $x_1$;
it exists by
	Corollary~\ref{corollary: existence of a polygon containing a fixed vector}.
	Note $(n,\|\cdot\|_m)$ is not $3$-rectilinear, as $m\geq 6$, so $P$ has acute visibility by Lemma~\ref{lemma: all equilateral polygons have acute visibility}. Hence  $x_2\in(x_1,-x_1]_m\subseteq(x_1,v_{2+m/2})_m$.
	
	\underline{Case 1}: $n>m$. 
	Assume $s\ge3$, then 
	$v_2,v_3\in (x_1,x_2]_m
	\cap(x_1,v_{m/2}]_m$,
	so 
	$x_2\in[v_3,x_1)_{m}$ and
	$d=\|v_3-v_2\|_m<\|x_1-x_2\|_m=e(P)$
	by Lemma~\ref{lemma: distance function around boundary in non-decreasing} and Lemma~\ref{lemma:increasing_norm}. 
	Using $d<e(P)$,
	we get that 
	$x_j\in[v_{j+1},x_1)_m$
	for each $2\le j\le n$, which implies $x_m\in[v_1,x_1)$, so $x_n\in[x_m,x_1)_m\subseteq[v_1,x_1)\subseteq[v_1,v_2)$ and thus $e(P)=\|x_n-x_1\|_m\le d$, a contradiction.
	Thus $s\in\{1,2\}=\{s_0-1,s_0\}$.
	Applying Lemma~\ref{lemma:increasing_norm}\ref{eq:increasing_norm:pre-a} with $s_0\le m/2-1$, get $e(P)=\|x_1-x_2\|_m<\|x_1-v_{m/2}\|_m$. Let $Q=(y_1,\dots,y_n)\in E_n^m$ be any equilateral polygon containing $x_1$, with $y_1=x_1$. Then $e(Q)=e(P)$ by Lemma~\ref{lemma: edge length of polygons containing a fixed vector is constant}, and, since $e(P)<\|x_1-v_{m/2}\|_m$, we get $y_2=x_2$ by Corollary~\ref{cor:increasing_norm}. By induction this implies $P\sim_m Q$.
	
	\underline{Case 2}: $n\le m$ and $n$ is a factor of $m$. 
	Then 
	$Q=(\symmetry^{k-1}(x_1))_{1\le k\le n}\in E_n^m$, where $\symmetry\in\dih{m}$ is the rotation mapping $v_1$ to $v_{1+m/n}=v_{s_0}$. 
	Since $s_0\le m/2-1$, we get $\symmetry(x_1)\in(x_1,v_{m/2})_m$, so
	by Lemma~\ref{lemma: edge length of polygons containing a fixed vector is constant} and Lemma~\ref{lemma:increasing_norm}\ref{eq:increasing_norm:pre-a},  $\|x_1-x_2\|_m=e(P)=e(Q)=\|x_1-\symmetry(x_1)\|_m<\|x_1-v_{m/2}\|_m$, thus $s=s_0$ and $x_2=\symmetry(x_1)$ by Corollary~\ref{cor:increasing_norm}. By induction this implies $P\sim_m Q$.

	\underline{Case 3}: $n<m$ and $n$ is not a factor of $m$. Note for future reference that $s_0\ge3$ as $\lceil m/n\rceil\ge2$.

	Assume $s\ge1+s_0$, so
	$x_2\notin(x_1,v_{1+s_0})_m$. By Lemma~\ref{lemma: all equilateral polygons have acute visibility}, $x_2\in (x_1,-x_1]_m$, so by Lemma~\ref{lemma: distance function around boundary in non-decreasing}, 
	$e(P)\geq \|v_{1+s_0}-v_2\|_m=\|v_{s_0}-v_1\|_m$, thus $2+(j-1)(s_0-1)\le m+1$ and $x_j\notin[x_1,v_{2+(j-1)(s_0-1)})_m$ for each $2\le j\le n$. Note that
	$n(s_0-1)\ge m+1$, hence
	$(n-1)(s_0-1)\ge m-s_0+2\ge 2+m/2$, using $s_0\le m/2$, so
	$x_n\in[v_{4+m-s_0},x_1)_m$ which implies
	$e(P)=\|x_n-x_1\|_m\le\|v_2-v_{4+m-s_0}\|_m=\|v_{s_0-1}-v_1\|_m<\|v_{s_0}-v_1\|_m\le e(P)$, using $s_0\le m/2$ and Lemma~\ref{lemma:increasing_norm}\ref{eq:increasing_norm:pre-a} for the strict inequality. This is a contradiction.
	
	Assume $1\le s\le s_0-2=\lceil{m/n}\rceil-1=\lfloor{m/n}\rfloor<m/2$, then $e(P)<\|v_1-v_{1+s}\|_m\le\|v_1-v_{s_0-1}\|_m$ by Lemma~\ref{lemma:increasing_norm}\ref{eq:increasing_norm:pre-a}, so 
	$x_2\in(x_1,v_{m/2})_m$, and, applying Lemma~\ref{lemma:increasing_norm}\ref{eq:increasing_norm:pre-a} $(n-1)$ times, $x_n\in(x_1,v_{1+(n-1)(s_0-2)}]_m$. Since $1+(n-1)(s_0-2)=1+n\lfloor{m/n}\rfloor-(s_0-2)
	\le1+m-(s_0-2)<1+m$ and $x_n\in[-x_1,x_1)_m$, from 
	Lemma~\ref{lemma: all equilateral polygons have acute visibility} and Lemma~\ref{lemma: arc lemma}\ref{part: arc lemma part i}, we get $v_1,v_{1+(n-1)(s_0-2)}\in [x_n,x_1)_m\subseteq[-x_1,x_1)_m$. Thus $1+m/2\le 1+(n-1)(s_0-2)$ and, by Lemma~\ref{lemma: arc trapped}, $e(P)=\|x_1-x_n\|_m\ge\|v_1-v_{1+(n-1)(s_0-2)}\|_m$. 
	Finally, use Lemma~\ref{lemma: distance function around boundary in non-decreasing} and $1+(n-1)(s_0-2)\le1+m-(s_0-2)
	<1+m$ to conclude 
	$e(P)\ge  
	\|v_1-v_{1+m-(s_0-2)}\|_m
	=
	\|v_{s_0-1}-v_1\|_m>e(P)$, 
	a contradiction.
\end{proof}

In Example~\ref{example: difference between edges for special cases} we complete justification of Proposition~\ref{prop: difference between edges for P0} verifying the uniqueness of equilateral polygons in a number of cases excluded from the proof provided above.
We additionally prove certain symmetry properties of inscribed $n$-gons in each of the cases; this will be of importance in the proof of the main result of this section Theorem~\ref{theorem:main}.

\begin{example}\label{example: difference between edges for special cases}
	For each $(n,m)\in\{(3,6),(4,6),(5,6),(3,10)\}$ it holds $\myalpha(n,m)\neq \mybeta(n,m)$.
	Moreover, in each of these cases, for any
	$x\in [v_1,v_2]_m$ 
	there is a unique $P_{\|x-v_1\|_m}\in E_n^m$ containing $x$ and this polygon has rotational symmetry of order $\gcd(n,m)$.
	Moreover,
	there is $T\in(0,\|v_1-v_2\|_m)$ such that the edge length $e(P_a)$ is a strictly decreasing function of $a\in[0,T]$, and there is a reflection $\symmetry_{n,m}\in\dih{m}$ such that $\symmetry_{n,m}(P_T)\sim_m P_T$. 
\end{example}
\begin{proof} 
	For each $(n,m)$ as above
	we will choose $I_{(n,m)}\in\bigl\{[0,\frac12\|v_1-v_2\|_m],[\frac12\|v_1-v_2\|_m,\|v_1-v_2\|_m]\bigr\}$. Then, for any $x_1\in[v_1,v_2]$ with $a=\|x_1-v_1\|_m\in I_{(n,m)}$, we will define an equilateral polygon $P_a=(w_1,\dots,w_n)\in E_n^m$ with $w_1=x_1$ and rotational symmetry of order $\gcd(n,m)$. We then show that if $x_1\in P\in E_n^m$ then $P\sim_{m}P_a$.  
	By symmetry, this proves the statement for all $x_1\in[v_1,v_2]$. 
	Existence of $T>0$ such that $e(P_a)|_{[0,T]}\downarrow$ implies $\myalpha(n,m)\neq \mybeta(n,m)$.
	Calculations of lengths and of $e(P_a)$ are done using Proposition~\ref{proposition: polygonal distance between points on unit sphere} and Corollary~\ref{cor: preservation of distance going around a corner}.
	Reflections will be chosen as follows:
	\begin{equation*}
		\symmetry_{n,6}\in\dih{6}\text{ is such that } \symmetry_{n,6}(v_3)=v_4;\qquad 
		\symmetry_{3,10}\in\dih{10}\text{ is such that } \symmetry_{3,10}(v_4)=v_5.
	\end{equation*}
	Assume $P=(x_1,\dots,x_n)\in E_n^m$ is any. Then, in each case below, $e(P)=e(P_a)$, by Lemma~\ref{lemma: edge length of polygons containing a fixed vector is constant}.
	
	\noindent\underline{$(n,m)=(3,6)$}: 
	Note $\|v_1-v_2\|_6=1$. For $a\in I:=[\frac12,1]$,
	let $w_j=\myV_{2j-1}(a)$ then $P_a=(w_1,w_2,w_3)\in E_3^6$, $w_1=x_1$ and $e(P_a)=1+a$, hence $e(P_a)=2-a$ for $a\in[0,\frac12]$, so 
	$T=\frac12$ and $\symmetry_{3,6}$ satisfy the conclusions of this Example. We now check $P\sim_m P_a$ in all cases. 
	
	If $a=1$, then $e(P)=2$, so  $x_2,x_3\in[v_4,v_6]_6=[w_4,w_6]_6$. However $\|x_2-x_3\|_6=2$ so $x_j=w_j$ for $j=2,3$. 
	
	If $a\in(\frac12,1)$, then  $w_2\in[v_3,v_4]$ and $\|w_2-v_4\|_6=1-a<a=\|x_1-v_1\|_6$, so by Lemma~\ref{lemma:increasing_norm}\ref{eq:increasing_norm:c} 
	$x_2=w_2$, and similarly $x_3=w_3$. 
	
	If $a=\frac12$, then  $x_2\in[v_3,w_2]$ and $x_3\in[w_3,v_6]$. 
	Thus $x_j=w_j$, $j=2,3$, as
	$\|x_2-x_3\|_m=\frac32$. 
	
	\noindent\underline{$(n,m)=(4,6)$}: Let $I=[0,\frac12]$, $w_2=\myV_2(r(a))$, where
	$r(a)=\begin{cases}
		(1+a)/2,&\text{ if }0\le a\le 1/3;\\
		2a,&\text{ if }1/3\le a\le 1/2.
	\end{cases}$
	\\	
	Define $w_3=-x_1$, $w_4=-w_2$. Then by Proposition~\ref{proposition: polygonal distance between points on unit sphere} one can see that  $P_a=(x_1,w_2,w_3,w_4)\in E_4^6$ and $e(P_a)=\begin{cases}
		(3-a)/2,&\text{ if }0\le a\le 1/3;\\
		1+a,&\text{ if }1/3\le a\le 1/2.
	\end{cases}$
	In particular, $T=\frac13$ and $\symmetry_{4,6}$ work.
	
	If $a=\frac12$, then $e(P_{1/2})=\frac32$. Let $u_j$ be the middle of $[v_j,v_{j+1}]$, then by Lemma~\ref{lemma:increasing_norm}, $x_2\in[v_3,u_3]$ and $x_4\in[u_5,v_6]$. Using $\|x_2-x_3\|_6=\|x_3-x_4\|_6=\frac32$ and applying Lemma~\ref{lemma:increasing_norm} and Corollary~\ref{cor: preservation of distance going around a corner}, we get $x_3\in[u_4,u_5]_6\cap[u_3,u_4]_6=\{u_4\}=\{w_3\}$ and hence $x_j=w_j$ for $j=2,3,4$.
	
	If $a\in[0,\frac12)$, then $e(P_a)<2-a=\|x_1-v_3\|_6$, so $x_2=w_2$ by Corollary~\ref{cor:increasing_norm}.

	If $a\in[0,\frac13)$, then 
	$\|w_4-v_6\|_6=\|w_2-v_3\|_6=\frac{1-a}{2}>a$, so apply Lemma~\ref{lemma:increasing_norm}\ref{eq:increasing_norm:c} starting at $x_1$ but going clockwise to get $x_4=w_4$. Finally, by Corollary~\ref{cor:increasing_norm} starting at $x_4$ and going in clockwise direction, since $\|x_4-v_4\|_6=\|w_4-v_4\|_6=\frac{3+a}{2}>e(P_a)=\|x_4-w_3\|_6$, we get $x_3=w_3$.

	If $a=\frac13$, then  $\|x_1-x_4\|_6=\|x_2-x_3\|_6=\frac43$ and Lemma~\ref{lemma:increasing_norm}\ref{eq:increasing_norm:c} give $x_3\in[v_4,w_3]$ and $x_4\in[w_4,v_6]$. By Corollary~\ref{cor: preservation of distance going around a corner}, $\|x_3-w_3\|_6+\|x_4-w_4\|_6=\|x_3-x_4\|_6-\frac43=0$, so $x_3=w_3$ and $x_4=w_4$.

	If $a\in(\frac13,\frac12)$, then apply Lemma~\ref{lemma:increasing_norm}\ref{eq:increasing_norm:c} starting at $x_2=w_2$ (in the counter-clockwise direction). Since $2>\|x_2-x_3\|_6=\|x_2-w_3\|_6=1+a>2-2a=\|x_2-v_4\|_6$, we get $x_3=w_3$. Finally, by Corollary~\ref{cor:increasing_norm} starting at $x_3=w_3$ and  $e(P)=1+a<2-a=\|x_3-v_6\|_6$, we obtain $x_4=w_4$. 
	
	\underline{$(n,m)=(5,6)$}:
	Let $I=[0,\frac12]$, below we define $P_a=(x_1,w_2,w_3,w_4,w_5)\in E_5^6$ and calculate $e(P_a)$, so that it is clear that $T=\frac16$ and $\symmetry_{5,6}$ work.
	Let $r_1^j(a)=\frac{6-j}{5}a+\frac{j-1}{5}$, $r_2^j(a)=ja$.
	
	If $a\in[0,\frac16]$, let $w_j=\myV_j(r_1^j(a))$ for $2\le j\le 5$. Then  $P_a\in E_5^6$ and $e(P_a)=\tfrac{6-a}{5}$, a decreasing function on $[0,\frac16]$. 
	If $x_1\in P\in E_n^m$, then $x_j=w_j$
	by Corollary~\ref{cor:increasing_norm} applied subsequently to vertices of $P$.
	
	If $a\in[\frac16,\frac15]$, let $w_j=\myV_j(r_2^j(a))$ for all $2\le j\le 5$. Then  $P_a\in E_5^6$ and $e(P_a)=1+a$. If $P\in E_n^m$  then $x_j=w_j$ for $j\le4$ by Corollary~\ref{cor:increasing_norm}; if $a<\frac15$ then $x_5=w_5$ too.
	If $a=\frac15$ then
	$w_5=v_6$ and, by Lemma~\ref{lemma:increasing_norm}\ref{eq:increasing_norm:c}, $x_5\in[v_6,v_1]$. Since $\|x_5-x_1\|_6=\frac65$, we have $x_5\in[v_5,v_6]$, thus $x_5=v_6=w_5$.
	
	Let $\symmetry'\in\dih{6}$ be the rotation by $-\pi/3$, then for $a\in(\frac15,\frac12]$,  define
	\begin{equation}\label{eq:(5,6)}
		P_a=\left\{
		\begin{array}{lll}
			\symmetry'(P_{(5/4)(a-1/5)}),&\text{if }  a\in(\frac15, \frac13),&e(P_a)=\tfrac{5-a}{4}\\
			\symmetry'(P_{a/2}),&\text{if } a\in[\frac13, \frac25],&e(P_a)=1+\tfrac{a}{2}\\
			(\symmetry')^2(P_{(5/3)(a-2/5)}),&\text{if } a\in(\frac25, \frac12],&e(P_a)=\tfrac{4-a}{3}.
		\end{array}	
		\right.
	\end{equation}
	In these cases, $\|x_1-x_5\|_6=e(P_a)<1+a=\|x_1-v_6\|_6$, so by Lemma~\ref{lemma:increasing_norm}\ref{eq:increasing_norm:pre-a}  applied to $x_1$ in the clockwise direction from $v_2$, we get $x_5=w_5$, hence $P\sim_6 P_a$ for $a\in(\frac15, \frac25]$ from $ \tfrac54(a-\tfrac15)\in[0, \frac16]$ and $ \frac{a}2\in[\frac16,\frac15]$; in the case $a\in(\frac25, \frac12]$ we have $\|x_5-v_6\|_6=\|w_5-v_6\|_6=\tfrac45\cdot\tfrac53(a-\tfrac25)+\tfrac15>\tfrac15\ge e(P_a)$, so $x_4=w_4$ by Lemma~\ref{lemma:increasing_norm}\ref{eq:increasing_norm:pre-a} applied to $x_5=w_5$ in the clockwise direction.

	\underline{$(n,m)=(3,10)$}:
	Let $d=\|v_1-v_2\|_{10}$, $I=[0,\frac{d}2]$. Below we define $P_a=(x_1,w_2,w_3)\in E_3^{10}$ and calculate $e(P_a)$, so that it is clear that $T=\frac{d}4$ and $\symmetry_{3,10}$ work.
	Let $r_1^j(a)=\frac{4-j}{3}a+\frac{j-1}{3}d$,
	$r_2^j(a)=ja$.
	
	If $a\in[0,\frac{d}4]$, let $w_2=\myV_4(\frac{2a}3+\frac{d}3)$, $w_3=\myV_7(\frac{2d}3+\frac{a}3)$, so 
	$P_a\in E_3^{10}$ and $e(P_a)=2-\tfrac{2d+a}{3}\sec\tfrac\pi{10}\cos\tfrac{3\pi}{10}$, a decreasing function on $[0,\frac{d}4]$.
	If $x_1\in P\in E_{3}^{10}$, we get $x_j=w_j$ by Lemma~\ref{lemma:increasing_norm}\ref{eq:increasing_norm:pre-a} and Corollary~\ref{cor:increasing_norm}, as $w_2\in(x_1,v_5)_{10}$, $w_3\in(w_2,v_8)_{10}$. 
	
	If $a\in[\frac{d}4,\frac{d}3]$, let $w_2=\myV_4(2a)$, $w_3=\myV_7(3a)$, so $P_a\in E_{3}^{10}$ and $e(P_a)=2+(a-d)\sec\frac\pi{10}\cos\frac{3\pi}{10}$. 
	If $x_1\in P\in E_3^{10}$, then $x_j=w_j$ for
	$ a\in[\frac{d}4,\frac{d}3)$, by Lemma~\ref{lemma:increasing_norm}\ref{eq:increasing_norm:pre-a} and Corollary~\ref{cor:increasing_norm}. If $a=\frac{d}3$ then $x_2=w_2$ and $w_3=v_8$, so by Lemma~\ref{lemma:increasing_norm}(c) get $x_3\in[v_8,v_9]\cap[v_7,v_8]$, thus finally $x_3=v_8=w_3$. 
	
	If $a\in[\frac{d}3,\frac{d}2]$, we get $x_1\in P_a=\symmetry''(P_{\frac{3a}2-\frac{d}2})\in E_3^{10}$, where $\symmetry''\in\dih{10}$ is the rotation by $-3\pi/5$. 
	If $x_1\in P\in E_3^{10}$, 
	use $\|x_1-v_5\|_{10},\|x_1-v_8\|_{10}>e(P)$ and 
	Corollary~\ref{cor:increasing_norm} from $x_1$ in the
	clockwise and counterclockwise directions to get $x_j=w_j$ for $j=2,3$.
\end{proof}

\begin{notation}
	\label{not:rho}
	\label{n: defining rho and isometry group}
	Fix an even integer $m\geq 6$ and an integer $n\ge3$ with $(n,m)\not=(3,8)$. Let $t\in[0,\|v_1-v_2\|_m]$ be arbitrary. 		
	Use Proposition~\ref{prop: difference between edges for P0} 
	to uniquely define $P_t=(x_1(t),\dots,x_n(t))\in E_n^m$ with $x_1(t)=\myV_1(t)$, see Definition~\ref{def:polygonal} for  $\myV_1(t)$.
	
	Denote the vertices of $P_0$ by $(z_1,\dots,z_n)$, where $z_j=x_j(0)$ for all $1\le j\le n$, so that $z_1=v_1$. 
	Let $s(j)\in\{1,\dots,n\}$ be such that $z_j\in[v_{s(j)},v_{1+s(j)})$.
\end{notation} 

\begin{remark}\label{rem: continuity of x_k}
	Note that whenever $m\ge6$ is even, $n\ge3$ and $(n,m)\ne(3,8)$, Proposition~\ref{prop: difference between edges for P0}, together with the fact that 
	$x_1(t)=\myV_1(t)\colon[0,\|v_1-v_2\|]\to\partial B^m$ is continuous, allows one to use Theorem~\ref{theorem: continuity of x_k}, to conclude that all $x_k(t)$, vertex functions of $P_t$, are continuous.
	Alternatively,
	since we are talking about polygonal norms, continuity of all $x_k(t)$ also follows from Theorem~\ref{theorem:piecewise linear}.
\end{remark}

\begin{remark}\label{rem:gcd}
	Let $m\ge6$ be even and $n\ge3$ be such that $(n,m)\neq (3,8)$, so $\|\cdot\|_m$ has the $n$-gon uniqueness property by Proposition~\ref{prop: difference between edges for P0}. If $v_{s_1},v_{s_2}\in P\in E_n^m$ and $\symmetry\in\dih{m}$ is a reflection with $\symmetry(v_{s_1})=v_{s_2}$, then $P\cap \symmetry(P)\ne\emptyset$ implies, by the uniqueness property, $P\sim_m \symmetry(P)$, thus $P$ is symmetric via $\symmetry$. In particular, for $s_1=s_2=s$, we get that if $v_s\in P$, then $P$ has a line of symmetry through the origin and $v_s$, so $P_0$ is symmetric with respect to the complex conjugation $\symmetry_{\C}$, and $P_{\|v_1-v_2\|_m}$ is 
	invariant under reflection through the line defined by $[0,v_2]$. We will use this observation in Definition~\ref{def:Tnm}.
	
	Let	$l=\gcd(m,n)$ and $P_0=(z_1,\dots,z_n)$ with $z_1=v_1$, then $z_{1+n/l}=v_{1+m/l}$ and $z_i\notin\V_m$
	for any $2\le i\le n/l$ (this condition is vacuous if $n$ divides $m$). 
	Then $P_0$ is symmetric with respect to the reflection
	$\symmetry\in\dih{m}$ such that 
	$\symmetry(v_1)=v_{1+m/l}$, so 
	\begin{equation}\label{eq:symmetry P0}
		\symmetry(z_i)=z_{2-i+n/l}
		\text{ and }
		\symmetry(v_k)=v_{2-k+m/l}
		\quad\text{for all }
		1\le i\le 1+n/l \text{ and } 1\le k\le 1+m/l. 	
	\end{equation}    
\end{remark}

	Recall notation $a(x),b(x)$ from Definition~\ref{def:polygonal} and $s(j)$ from Notation~\ref{not:rho}.
	\begin{lemma}\label{lem: characterisation for a=b}
		Let $m\geq 6$ be even, $n\geq 3$ be such that $(n,m)\neq (3,8)$ and $l=\gcd(n,m)$. Then the equilateral polygon $P_0\in E_n^m$, defined in Notation~\ref{n: defining rho and isometry group}, has two consecutive vertices 
		$z_j$ and $z_{j+1}$ with $a(z_j)=b(z_{j+1})$ 
		if and only if $n/l$ is odd and $j=\frac{1}{2}\left(1+\frac{n}{l}\right)$. 
	\end{lemma}
	
	\begin{proof}
		Let $\symmetry\in\dih{m}$ be the reflection as in Remark~\ref{rem:gcd}, $\symmetry(z_1)=\symmetry(v_1)=v_{1+m/l}=z_{1+n/l}$. 
		
		Suppose first that $n/l$ is odd and $j=\frac{1}{2}\left(1+\frac{n}{l}\right)$. Then $\|z_j-v_{s(j)}\|_m=\|z_{j+1}-v_{1+s(j+1)}\|_m$
		follows from~\eqref{eq:symmetry P0} with $i=j$. 
		This establishes the ``if'' direction.
		
		For ``only if'', suppose that $\|z_i-v_{s(i)}\|_m=\|z_{i+1}-v_{1+s(i+1)}\|_m$ for some $1\le i\le n/l$. Let $\symmetry'\in\dih{m}$ be the reflection such that $\symmetry'(v_{s(i)})=\symmetry'(v_{1+s(i+1)})$, then $\symmetry'(z_i)=z_{i+1}$, so $\symmetry'(P_0)\sim_m P_0$ by Proposition~\ref{prop: difference between edges for P0}. 
		Moreover, $\symmetry'(v_k)=v_{1+s(i)+s(i+1)-k}$ for $1\le k\le s(i)+s(i+1)$, so
		$v_{s(i)+s(i+1)}=\symmetry'(v_1)\in \symmetry'(P_0)\sim_m P_0$, which implies, by Remark~\ref{rem:gcd}, $s(i)+s(i+1)\ge1+m/l$.
		
		Assume for a contradiction that $n/l$ is even, then $m/l$ is odd as $l=\gcd(n,m)$ and $\symmetry(z_{1+n/(2l)})=z_{1+n/(2l)}$, from~\eqref{eq:symmetry P0}, so $s:=s(1+n/(2l))=\frac12(1+m/l)$ by Remark~\ref{rem:gcd}.
		If $i\leq n/(2l)$, then $s(i)\le s(i+1)\leq s$, so $1+m/l\le s(i)+s(i+1)\le 1+m/l$, and thus $s(i)=s(i+1)=s$. This means both $z_i,z_{i+1}\in[v_s,v_{s+1}]$ and moreover $z_i,z_{i+1}\in[v_s,z_{1+n/(2l)}]$, thus $\|z_i-v_{s(i)}\|_m<\|z_{1+n/(2l)}-v_{s}\|_m=\frac12\|v_{s+1}-v_s\|_m\le\|z_{i+1}-v_{s+1}\|_m$, a contradiction. If $1+n/(2l)\le i\le n/l$, then for $j=1-i+n/l$ consecutive vertices $z_j$ and $z_{j+1}$ satisfy assumptions of the lemma and also $1\le j\le n/(2l)$ which, as we have just shown, leads to a contradiction.
		
		Thus $n/l$ is odd. Let $j=1-i+n/l$, then consecutive vertices $z_j$ and $z_{j+1}$ also satisfy assumptions of the lemma, so if $i\ne\frac12(1+n/l)$, then we may assume $1\le i< \frac12(1+n/l)$.
		
		Hence $s(i)+ s(i+1)\leq s(i)+s(j)=1+m/l$, which together with earlier obtained $1+m/l\leq s(i)+s(i+1)$ implies $s(i)+s(i+1)=1+m/l$. 
		Thus, $\symmetry(v_{s(i)})=v_{1+s(i+1)}$ and so using $\|z_i-v_{s(i)}\|_m=\|z_{i+1}-v_{1+s(i+1)}\|_m$ we get $\symmetry(z_i)=z_{i+1}$, thus $i=\frac{1}{2}(1+n/l)$ from~\eqref{eq:symmetry P0}. 
	\end{proof}
	
	\begin{definition}\label{def:Tnm}
		Let $m,n$ be such that either $m\ge 6$ is even and $n\ge 3$, or $m=4$ and $n$ is divisible by $4$. Assume also that $(n,m)\ne(3,8)$.
		Define
		\[
		\T{n,m}:=
		\inf\left\{t\in (0,\|v_2-v_1\|_m]\colon P_t\sim \symmetry(P_t)\text{ for some reflection $\symmetry\in\dih{m}$}\right\}.
		\]
		Here $P_t\in E_n^m$ is the (unique) equilateral $n$-gon containing $M_1(t)$. 
	\end{definition}
	
	\begin{lemma}\label{lem:x_k(t) stay on the same edge before rho}
		Let $m\geq 6$ be even and $n\geq 3$ be such that $(n,m)\ne (3,8)$ and 
		$0\leq t_1<t_2\leq \|v_1-v_2\|_m$. Then $x_j(t_2)\in (x_j(t_1),-x_j(t_1)]_m$ for each $1\le j\le n$. 
		Moreover, for each $1\le j\le n$ and
		all
		$0\le t<\T{n,m}$, it holds $x_j(t)\in[v_{s(j)},v_{s(j)+1})$  
		and
		\begin{equation}\label{eq:keep_sign}
			0\ne\sgn(a(x_j(t))-b(x_{j+1}(t)))
			=
			\begin{cases}
				\sgn(a(z_j)-b(z_{j+1})),&\text{if }a(z_j)\ne b(z_{j+1});\\
				1,&\text{if }a(z_j)= b(z_{j+1}).
			\end{cases}. 
		\end{equation}
		Here we use Notation~\ref{not:rho} for $x_j(t)$, $z_j$ and $s(j)$, and Definition~\ref{def:polygonal} for $a(z)$ and $b(z)$.
	\end{lemma}
	
	\begin{proof}
		Let $x_0(t)\equiv v_1$ on $t\in I:=[0,\|v_1-v_2\|_m]$. Then  $\phi_j(t):=\sum_{i=1}^{j}\mathcal{H}^1([x_{i-1}(t),x_{i}(t)]_m)$, for each $1\le j\le n$, is continuous on $I$ by 
		Remark~\ref{rem: continuity of x_k}.
		If $\phi_j(t)=\phi_j(t')$ then $x_j(t)=x_j(t')$, so $t=t'$ by Proposition~\ref{prop: difference between edges for P0} and Lemma~\ref{lem:polygon uniqueness property}.
		Hence all $\phi_j$ are injective, and thus strictly monotone. 
		Since $\phi_j(\|v_1-v_2\|_m)>\phi_j(0)$ for all $j$, we conclude all $\phi_j$ are strictly increasing on $I$. Hence if $t_1<t_2$ are from $I$, then $\phi_j(t_2)>\phi_j(t_1)$, so $x_j(t_2)\in(x_j(t_1),-x_j(t_2))_{m}$, implying $x_j(t_2)\in(x_j(t_1),-x_j(t_1)]_{m}$, by Lemma~\ref{lemma: arc lemma}\ref{part: arc lemma part new}.
		To verify the `moreover' part, assume $0< t<\T{n,m}$. Since $x_j$ is continuous by Remark~\ref{rem: continuity of x_k} and $x_j(0)=z_j$, we get $x_j(t)\in(z_j,z_{j+1}]_{m}\subseteq(z_j,-z_j]_{m}$, where the latter inclusion is by Lemma~\ref{lemma: all equilateral polygons have acute visibility}. It follows that if $x_j(t)\notin [v_{s(j)},v_{s(j)+1})_m$, then $x_j(t')=v_{s(j)+1}\in\V_m$ for some $0<t'\le t$.
		Hence there is a reflection $\symmetry\in \dih{m}$ such that $\symmetry(P_{t'})\sim_m P_{t'}$, so $t\ge t'\ge \T{n,m}$, a contradiction. 
		If $a(z_j)= b(z_{j+1})$, then $a(x_j(t))>a(z_j)=b(z_{j+1})> b(x_{j+1}(t))$.
		If $a(z_j)\ne b(z_{j+1})$, then 
		$a(x_j(t))= b(x_{j+1}(t))$ implies existence of reflection $\symmetry\in\dih{m}$ such that $\symmetry(x_j(t))=x_{j+1}(t)$ so $t\ge\T{n,m}$, a contradiction, while $0\ne\sgn(a(x_j(t))- b(x_{j+1}(t)))\ne\sgn(a(z_j)- b(z_{j+1}))$ implies existence of $t'\in(0, t)\subseteq(0,\T{n,m})$ such that $a(x_j(t'))= b(x_{j+1}(t'))$ which, as we have just shown, is also impossible.
	\end{proof}

	\begin{lemma}\label{lem:Tnm}
		Let $m\geq 6$ be even and $n\geq 3$ be such that $(n,m)\neq (3,8)$. Then $\T{n,m}\in(0,\frac{1}{2}||v_2-v_1\|_m]$
		and there exists a reflection $\symmetry_0\in \dih{m}$ such that $\symmetry_0(P_{\T{n,m}})\sim P_{\T{n,m}}$.
		If $n$ is a factor of $m$, then $\T{n,m}=\frac{1}{2}\|v_2-v_1\|_m$.
	\end{lemma}
	
	\begin{proof}
Note that  $P_{\frac{1}{2}\|v_2-v_1\|_m}\sim_m \symmetry\left(P_{\frac{1}{2}\|v_2-v_1\|_m}\right)$ from the polygon uniqueness property, Proposition~\ref{prop: difference between edges for P0}, for the reflection $\symmetry=\symmetry_{v_1,v_2}\in\dih{m}$ which maps $v_1$ to $v_2$ as $x_1\left(\frac{1}{2}\|v_2-v_1\|_m\right)=\symmetry\left(x_1\left(\frac{1}{2}\|v_2-v_1\|_m\right)\right)$, so $\T{n,m}\leq \frac{1}{2}\|v_2-v_1\|_m$.
		
Let $0\ne t_k\in[\T{n,m},\|v_1-v_2\|_m]$ be such that $t_k\searrow \T{n,m}$ and for each $k$ there is a reflection $\symmetry_k\in \dih{m}$ such that $\symmetry_k(P_{t_k})\sim_m P_{t_k}$. By passing to a subsequence, if necessary, let a reflection $\symmetry_0\in \dih{m}$ be such that $\symmetry_k=\symmetry_0$ for every $k\ge 1$, thus $\symmetry_0(P_{\T{n,m}})\sim P_{\T{n,m}}$. 
		
Assume for a contradiction $\T{n,m}=0$, then $\symmetry_0(P_0)\sim_m P_0$ and $\symmetry_0(P_t)\sim_m P_t$ for all $t=t_k\searrow0$. Let $1\le j\le n$ be such that $x_j(0)=\symmetry_0(x_1(0))=\symmetry_0(v_1)=v_s\in\V_m$, then $y_k=x_j(t_k)\in(v_s,-v_s]_m\cap P_{t_k}$ for all $k\ge1$, by Lemma~\ref{lem:x_k(t) stay on the same edge before rho}. By continuity of $x_j(t)$, Remark~\ref{rem: continuity of x_k}, 
$\|y_k-v_s\|_m\to0$. At the same time, $\|x_1(t_k)-v_1\|_m=t_k\to0$ too.
Hence there is $K_0\ge1$ such that 
$y_k\in P_{t_k}\cap (v_s,v_{s+1})$ 
and 
$x_1(t_k)\in(v_1,v_2)$ thus
$y_k'=\symmetry_0(x_1(t_k))\in P_{t_k}\cap(v_{s-1},v_s)$ for all $k\geq K_0$ and $\|y_k'-v_s\|_m\to0$ (if $s=1$ then $v_{s-1}=v_0$ is $v_m$).
It follows $y_k\ne y_k'$ and $y_k,y_k'\in P_{t_k}\cap (v_{s-1},v_{s+1})_m$, so using Lemma~\ref{lemma: arc trapped}, $e(P_{t_k})\le\|y_k-y_k'\|_m\to0$ as $k\to\infty$, a contradiction as $\lim e(P_{t_k})=e(P_0)>0$ by Theorem~\ref{theorem: l_n is 1-Lipschitz}.
This proves $T(n,m)>0$.		
		
If $n$ is a factor of $m$, we have  $x_k(\T{n,m})=M_{1+(k-1)\frac{m}{n}}(\T{n,m})=\symmetry_k(x_1(\T{n,m}))$ is a rotation by $2\pi\frac{(k-1)m/n}{m}$ of $x_1(\T{n,m})$, for each $1\leq k\leq n$. Let $\symmetry_0(x_1(\T{n,m})=x_j(\T{n,m})$, 
		then
		$\|x_1(\T{n,m})-v_{1}\|_m=\|x_j(\T{n,m})-\symmetry_0(v_{1})\|_m=\|\symmetry_j^{-1}(x_j(\T{n,m}))-\symmetry_j^{-1}\symmetry_0(v_{1})\|_m=\|x_1(\T{n,m})-v_{2}\|_m$, implying $T=\frac12\|v_1-v_2\|_m$.
	\end{proof}

	\begin{lemma}\label{lemma: vertex sufficiently close to corner}
		Let $m\geq 6$ be even and $n\geq 3$ be such that $(n,m)\neq (3,8)$. Then for each $P\in E_n^m$ there exists $x\in P$ such that $\|x-v\|_m\leq \T{n,m}$ for some $v\in\V_m$.
	\end{lemma}
	
	\begin{proof}
For each $t\in[0,\|v_2-v_1\|_m]$ let $f(t):=\min_{1\le k\le n,1\le j\le m}\|x_k(t)-v_j\|_m$, where $x_k(t)$ are defined in Notation~\ref{n: defining rho and isometry group}. By the continuity of the norm $\|\cdot\|_m$ and of the functions $x_k$, Remark~\ref{rem: continuity of x_k}, we conclude that $f$ is continuous. 
Also, for every $t\in[0,\|v_2-v_1\|_m]$, we have $t=\|x_1(t)-v_1\|_m\ge f(t)$ and there is a rotation $\symmetry_t\in\dih{m}$ such that either $\symmetry_t(P_{f(t)})\sim_m P_t$ or
$\symmetry_t(S_{v_1,v_2}P_{f(t)})\sim_m P_t$, where $S_{v_1,v_2}$ is a reflection mapping $v_1$ to $v_2$.

Assume that $M=\{t\in[0,\|v_2-v_1\|_m]\colon f(t)>\T{n,m}\}$ is non-empty, let $t_0=\inf M$, then $t_0\ge f(t_0)\ge\T{n,m}>0$. On the other hand,
	$(0,\inf M)=(0,t_0)$ is disjoint from $M$, so $f(t)\le\T{n,m}$ for all $t\in(0,t_0)$, implying
$f(t_0)\le\T{n,m}$. Hence $f(t_0)=\T{n,m}$ and so $t_0\notin M$.
 
By Lemma~\ref{lem:Tnm}
there is a reflection $S_0\in\dih{m}$ such that $P_{T(n,m)}\sim_m S_0(P_{T(n,m)})$.
Then either $P_{t_0}\sim_m 
\symmetry_{t_0}(P_{f(t_0)})=
\symmetry_{t_0}(P_{T(n,m)})\sim_m
\symmetry_{t_0}S_0P_{T(n,m)}$ or
$P_{t_0}\sim_m 
\symmetry_{t_0}(S_{v_1,v_2}P_{f(t_0)})$. In any case, $P_{t_0}\sim_m\symmetry S(P_{T(n,m)})$, where $\symmetry\in\dih{m}$ is a rotation and $S\in\dih{m}$ is a reflection. 

Consider $u=x_1(\T{n,m})\in P_{T(n,m)}$, then $w:=\symmetry Su\in P_{t_0}$.
 Let $1\le k\le n$ and $1\le s\le m$ be such that
$w=x_k(t_0)\in[v_s,v_{s+1})$, then $\|w-v_{s+1}\|_m=\T{n,m}$. By Lemma~\ref{lem:x_k(t) stay on the same edge before rho} and Remark~\ref{rem: continuity of x_k}, there is $\delta_0>0$ such that $x_{k}(t_0+\delta)\in(w,v_{s+1})$ for all $\delta\in(0,\delta_0)$, so $f(t_0+\delta)\le \|x_k(t_0+\delta)-v_{s+1}\|_m <\|w-v_{s+1}\|_m=\T{n,m}$ for any such $\delta$.
This means  $(t_0,t_0+\delta_0)\cap M=\emptyset$. Together with the earlier established $t_0\notin M$, we get $[t_0,t_0+\delta_0)\cap M=\emptyset$.
This is a contradiction with $t_0=\inf M$.

Therefore, $M=\emptyset$, and hence $f(t)\le\T{n,m}$ for every $t\in[0,\|v_2-v_1\|_m]$, which means that the conclusion of the lemma is satisfied for every $P_t$ with $t\in[0,\|v_2-v_1\|_m]$. Polygon uniqueness property proved in Proposition~\ref{prop: difference between edges for P0} then completes the proof.
\end{proof}

	\begin{corollary}\label{cor:T alpha beta}
		For each even $m\geq 6$ and $n\geq 3$ with $(n,m)\neq (3,8)$,
		\begin{align*}
			&\myalpha(n,m)=\max\{e(P_t)\colon 0\le t\le \T{n,m}\},\\
			&\mybeta(n,m)=\min\{e(P_t)\colon 0\le t\le \T{n,m}\}.
		\end{align*}
	\end{corollary}
	\begin{proof}
By Lemma~\ref{lemma: vertex sufficiently close to corner},
for every $P\in E_{n}^{m}$, there exists $\symmetry\in\dih{m}$ such that $\symmetry(P)\sim_m P_t$ for some $t\in[0,\T{n,m}]$, hence $e(P)=e(P_t)$.
	\end{proof}	

\subsection*{Equality of regularity constants  \texorpdfstring{$\myalpha(n,m)=\mybeta(n,m)$}{alpha=beta}}\label{section-alpha=beta}

We are now able to give a complete characterisation of the collection of pairs $(n,m)$ which provide a positive answer to Question~\ref{qu:uniqueness}~\ref{qu:it:uniqueness:ii:edge length}. 
In the statement of Theorem~\ref{theorem:main}, $\myV_1(t)$ is the point defined in Definition~\ref{def:polygonal}; namely, the point on $[v_1,v_2]$ at distance $t$ from $v_1$.

\begin{theorem}\label{theorem:main}
	Let $m\ge 4$ be even and $n\geq 3$, assume $(n,m)\ne(3,4)$. Then $\myalpha(n,m)=\mybeta(n,m)$ if and only if	
	\begin{equation}\label{eq:main theorem condition}
		\begin{cases}
			m\equiv0\pmod4&\text{and } 
			m/\gcd(m,n)\text{ is even, or}	
			\\
			m\equiv2\pmod4,&n< m\text{ and }
			n\equiv2\pmod4,\text{ or}\\
			m\equiv2\pmod4 &\text{and } n\ge m.
		\end{cases}	
	\end{equation}	 
	Moreover, whenever the pair $(n,m)$ does not satisfy~\eqref{eq:main theorem condition},
	the edge length of an equilateral polygon with $n$ vertices inscribed in $\|\cdot\|_m$ and containing $\myV_1(t)$ is a strictly decreasing function when restricted on $[0,\T{n,m}]$.
\end{theorem}

\begin{proof}
If $m=4$, then Theorem~\ref{theorem: m=4, n>= 4, alpha=beta} implies that the equality $\myalpha(n,4)=\mybeta(n,4)$ is equivalent to the condition that $m/\gcd(m,n)=4/\gcd(4,n)$ is even, which is what the first line of~\eqref{eq:main theorem condition} says. For the moreover part, if $(n,4)$ does not satisfy~\eqref{eq:main theorem condition}, then  
$n$ is divisible by $4$. In this case Lemma~\ref{lem:m=4, n=4k: uniqueness of polygon} implies that $\|\cdot\|_4$ has the $n$-gon uniqueness property and, together with Definition~\ref{def:Tnm}, we have $\T{n,4}=2/(1+n/4)$. In this case the formula~\eqref{eq:n=4k_e} for the edge length $e_t$ of $P_t$ from the proof of Theorem~\ref{theorem: m=4, n>= 4, alpha=beta} shows that $f(t)=e(P_t)$ is strictly decreasing on $[0,T(n,4)]$. 

If $(n,m)=(3,8)$, then by Example~\ref{example_3_8} we have that $\myalpha(3,8)=\mybeta(3,8)$, and this case is covered by the first line of~\eqref{eq:main theorem condition}. 

If $(n,m)\in\{(3,6),(4,6),(5,6),(3,10)\}$, then conditions of~\eqref{eq:main theorem condition} are not met and Example~\ref{example: difference between edges for special cases} shows
$\myalpha(n,m)\ne\mybeta(n,m)$. 
In Example~\ref{example: difference between edges for special cases}, in each of these cases, we provided a value of $T>0$ and
a reflection $\symmetry\in\dih{m}$ such that $\symmetry(P_T)\sim_m P_T$ and $e(P_t)$ strictly decreases on $[0,T]$. Therefore, this value $T$ is the desired $T(n,m)$.

If $m\equiv2\pmod4$ and $n\ge m$, let $P\in E_n^m$ be any equilateral $n$-gon. Using the polygonal uniqueness property of $\|\cdot\|_m$, by Lemma~\ref{lem:polygon uniqueness property}, $P\cap [v_j,v_{j+1}]\ne\emptyset$ for all $j$, as $n\ge m$ implies that the equilateral $n$-gon containing $v_j$ would have an edge $[v_j,q]\subseteq[v_j,v_{j+1}]$. Thus by Corollary~\ref{cor: preservation of distance going around a corner}, 
	$ne(P)=m\|v_2-v_1\|_m$, so $\myalpha(n,m)=\mybeta(n,m)=\frac mn\|v_2-v_1\|_m$.
	
	For the rest of the proof suppose $m\geq 6$, and that the last line of~\eqref{eq:main theorem condition} is not satisfied, in other words, whenever $m\equiv2\pmod4$, assume additionally that $n<m$.

Note also that in all remaining cases we may use Notation~\ref{n: defining rho and isometry group} for
the equilateral $n$-gons $P_t=(x_1(t),\dots, x_n(t))$, $0\le t\le\|v_1-v_2\|_m$,  and $P_0=(z_1,\dots,z_n)$, and
denote the side of $\partial B^m$ containing $z_j$ by $[v_{s(j)},v_{1+s(j)})$. 
	Let 
	\begin{equation}\label{eq:def_k}
		\kappa=\begin{cases}
			1+m/n,\quad\text{if }n\text{ is a factor of }m;\\
			\text{element of }\{\lceil m/n \rceil,1+\lceil m/n \rceil \}\text{ which has the same parity as }m/2, \text{ otherwise}.
		\end{cases}
	\end{equation}
	Clearly, $\kappa\ge2$ if $n$ is a factor of $m$ or if $m\equiv0\pmod4$. However, if $m\equiv2\pmod4$ then $n<m$, so $\kappa\ge\lceil m/n \rceil\ge2$ too.
	Together with Proposition~\ref{prop: difference between edges for P0}, we get
	\begin{equation}\label{eq:inequality kappa and Qj}
		2\le \kappa\le m/2-1
		\quad\text{and}\quad 
		1\le Q_j:=1+s(j+1)-s(j)\le m/2-1
		\text{ for all }
		j=1,\dots,n.
	\end{equation}
Here to see the last inequality, re-number the vertices $v_i$ of $\partial B^m$ as $\tilde v_i:=v_{i+s(j)-1}$, so that $[\tilde v_1,\tilde v_2)$ contains $z_j$, then $s(j+1)-s(j)$ is $s-1$ from Proposition~\ref{prop: difference between edges for P0}, thus implying $Q_j=s\le m/2-1$.

In particular, letting
	$\gamma_\kappa=\cos\bigl(\tfrac{\kappa\pi}{m}\bigr)/\cos\bigl(\tfrac{(\kappa-2)\pi}{m}\bigr)$ be defined as in~\eqref{eq:gamma_k}, with $k=\kappa$, we conclude
	\begin{equation}\label{eq:gammak in(0,1)}
		\gamma_\kappa
		\in(0,1).
	\end{equation} 
	We break the proof into several cases. 
	In cases where conditions in~\eqref{eq:main theorem condition} are not met, we show  
	\begin{equation}\label{eq:equivalent condition}
		\forall\, t\in I:=(0,\T{n,m})\ \ \exists\, \delta>0
		\text{ s.t. }
		e(P_{t'})<e(P_t) \text{ whenever } t'\in(t,t+\delta)\subseteq I.
	\end{equation}
	By Theorem~\ref{theorem: l_n is 1-Lipschitz} $f(t)=e(P_t)$ is continuous on $[0,\T{n,m}]$, so using~\eqref{eq:equivalent condition}, we get that for any $0<\tau<\tau'<\T{n,m}$ the minimum of $f|_{[\tau,\tau']}$ is attained only at $\tau'$, hence $f(\tau)>f(\tau')$, so $f$ is strictly decreasing on $(0,\T{n,m})$. 
	Applying continuity of $f$ again, we obtain that $f$ is strictly decreasing on $[0,\T{n,m}]$, which
	establishes the `moreover' part of the theorem
	and $\myalpha(n,m)\ne\mybeta(n,m)$.
	
	For future reference, all $P_t$ have rotational symmetry of order $l:=\gcd(n,m)$, by Theorem~\ref{theorem: rotational symmetry} and Proposition~\ref{prop: difference between edges for P0}.

	\underline{Case~1: $n$ is a factor of $m$}
	In this case $Q_1=\kappa$ by Proposition~\ref{prop: difference between edges for P0}.
	
	\underline{Case~1a:}
	First, suppose that one of the first two conditions in~\eqref{eq:main theorem condition} holds. Then 
	$Q_1=\kappa\equiv 1+m/2\pmod2$. 
	By Corollary~\ref{cor:formula_shift_for_m_any},
	$\|x_1(t)-x_2(t)\|_m=\|z_1-z_2\|_m$ for any $t\in[0,\|v_1-v_2\|_m]$, hence $\myalpha(n,m)=\mybeta(n,m)$, using Corollary~\ref{cor:T alpha beta} and Lemma~\ref{lem:Tnm}.
	
	\underline{Case~1b:}
	Now, suppose that the conditions in~\eqref{eq:main theorem condition} are not met; 
	then $Q_1=\kappa\equiv m/2\pmod2$. Recall
	$\kappa\ge2$ by~\eqref{eq:inequality kappa and Qj}
	and $\T{n,m}=\frac12\|v_2-v_1\|_m$ by Lemma~\ref{lem:Tnm}.
	We now prove~\eqref{eq:equivalent condition}. 
	
	Fix any $t\in I$, let $\delta=\delta_t\in(0,\gamma_\kappa(\T{n,m}-t))$ and $t'\in (t,t+\delta)\subseteq I$. Then $t<t'<t+\gamma_\kappa^{-1}(t'-t)<\T{n,m}$, by~\eqref{eq:gammak in(0,1)}. 
	For $i=1,2$, let $x_i=x_i(t)$, $y_i=x_i(t')$, set also $\tilde y_2=x_2(t+\gamma_\kappa^{-1}(t'-t))$. Using rotational symmetry of $P_t$ and $P_{t'}$ we have $\|x_2-v_{1+m/n}\|_m=t$ and $\|y_2-v_{1+m/n}\|_m=t'$. Hence 
	$a(x_1)<\frac12\|v_1-v_2\|_m<b(x_2)$,
	$a(y_1)<\frac12\|v_1-v_2\|_m<b(y_2)$ so, by
	Corollary~\ref{cor:formula_shift_for_m_any},
	$\|x_1-x_2\|_m=\|y_1-\tilde y_2\|_m$. 
	Note $y_2\in(y_1,\tilde y_2)$, thus $e(P_{t'})=\|y_1-y_2\|_m<\|y_1-\tilde y_2\|_m=\|x_1-x_2\|_m=e(P_{t})$, where the strict inequality follows from Lemma~\ref{lemma:increasing_norm}, as $Q_1=\kappa\le m/2-1$ from~\eqref{eq:inequality kappa and Qj}.

	\underline{Case~2: $n$ is not a factor of $m$}
	
	Fix again any $t\in I$. 
	By Lemma~\ref{lem:x_k(t) stay on the same edge before rho},
	$x_j:=x_j(t)\in (z_j,v_{1+s(j)})\subseteq(v_{s(j)},v_{1+s(j)})$ and~\eqref{eq:keep_sign} holds
	for all $1\le j\le n$.
	By Corollary~\ref{cor:formula_shift_for_m_any}, 
	there exists
	$\delta=\delta_t\in(0,\T{n,m}-t)$ such that for 
	each $t'\in(t,t+\delta)$ and all $j=1,\dots,1+n/l$, 
	there are
	$y_j\in(v_{s(j)},v_{1+s(j)})$ with the following properties:
	\begin{align}
		&y_1=x_1(t'),\label{eq:yj-i}\\
		&\|y_{j+1}-y_j\|_m=\|x_{j+1}-x_j\|_m=e(P_t)
		\quad\text{ for all }j=1,\dots,n/l,\label{eq:yj-ii}\\
		&y_j\in(x_j,v_{1+s(j)})\quad\text{ for all }j=1,\dots,1+n/l,\label{eq:yj-0}\\
		&\sgn(a(y_{j})-b(y_{j+1}))=\sgn(a(x_{j})-b(x_{j+1}))
		\quad\text{ for all }j=1,\dots,n/l.\label{eq:yj-iii}
	\end{align}
	The collection of $(y_j)_{1\le j\le n}$ depends on $t$ and $t'$ but we omit these parameters from the notation as $t,t'\in I$ are fixed.
	We also consider the quantities
	\begin{equation}\label{eq:def_F_i}
		F_j=
		{\|y_{j+1}-x_{j+1}\|_m}/{\|y_j-x_j\|_m},
		\quad
		j=1,\dots,n/l.
	\end{equation}	
	By rotational symmetry of $P_0$, $z_1=v_1$ and $z_{1+n/l}=v_{1+m/l}$, as well as
	\begin{equation}\label{eq:product of Fj determines shift}
		\|y_{1+n/l}-v_{1+m/l}\|_m=t+\|y_{1+n/l}-x_{1+n/l}\|_m=
		t+\|y_1-x_1\|_m\prod_{j=1}^{n/l}F_j=t+(t'-t)\prod_{j=1}^{n/l}F_j.
	\end{equation}
	
	Let reflection $\symmetry\in \dih{m}$ map $v_1$ to $v_{1+m/l}$. By Remark~\ref{rem:gcd}, $\symmetry(P_0)\sim_m P_0$, $\symmetry(z_{j})=z_{(n/l)+2-j}$ 
	and
	$z_j\notin\V_m$ for all $2\le j\le n/l$, 
	hence $s(2)+s(n/l)=1+m/l$, so
	$Q_{n/l}-Q_1=\bigl((1+m/l)-s(n/l)\bigr)-\bigl(s(2)-1\bigr)=1$, thus 	
	$Q_1\not\equiv Q_{n/l}\pmod2$. 
	As $a(z_1)=0<b(z_2)$ and $a(z_{n/l})<\|v_2-v_1\|_m=b(z_{1+n/l})$, 
	we get $a(x_j)<b(x_{j+1})$ and $a(y_j)<b(y_{j+1})$ for $j\in\{1,n/l\}$, 
	by~\eqref{eq:keep_sign}, \eqref{eq:yj-0} and~\eqref{eq:yj-iii}.
	The one among $Q_1$ and $Q_{n/l}$, which has the same parity as $m/2$, is equal to $\kappa$, by Proposition~\ref{prop: difference between edges for P0}, so by $\kappa\ge2$ from~\eqref{eq:inequality kappa and Qj} and
	Corollary~\ref{cor:formula_shift_for_m_any}, 
	$\{F_1,F_{n/l}\}=\{1,\gamma_\kappa^{-1}\}$ and therefore
	$F_1F_{n/l}=
	\gamma_\kappa^{-1}$.
	Further, if an index $j>1$ is such that $(j+1)\le(n/l)+2-(j+1)$, i.e.\ if $j\le n/2l$, then using Corollary~\ref{cor:formula_shift_for_m_any} with~\eqref{eq:keep_sign} and~\eqref{eq:yj-iii},
	we conclude that 
	$F_j F_{1+(n/l)-j}=1$. Hence,
	\begin{equation}\label{eq:prod_Fi}
		\prod_{j=1}^{n/l}F_j=
		\begin{cases}
			\gamma_{\kappa}^{-1},&\text{ if }	n/l \text{ is even},\\ 
			\gamma_\kappa^{-1}F_{(1+n/l)/2},&\text{ if }	n/l \text{ is odd}.	
		\end{cases}	
	\end{equation}
	In Case~2a below, we show that 
	$\prod_{j=1}^{n/l}F_j=1$
	which implies, by~\eqref{eq:product of Fj determines shift},
	$\|y_{1+n/l}-v_{1+m/l}\|_m=t'$ hence $y_{1+n/l}=x_{1+n/l}(t')$, and so
	rotations of $(y_j)_{1\le j\le 1+n/l}$ form an equilateral polygon starting at $x_1(t')$ with edge length $e(P_t)$, so $e(P_{t'})=e(P_{t})$,
	for all $t'\in(t,t+\delta_t)$, by the polygon uniqueness property of $\|\cdot\|_m$, implying that $e(P_{t})$ is constant on $(0,\T{n,m})$, hence on $[0,\T{n,m}]$, thus $\myalpha(n,m)=\mybeta(n,m)$ by Corollary~\ref{cor:T alpha beta}.
	In Case~2b, we show $\prod_{j=1}^{n/l}F_j=\gamma_\kappa^{-1}$ so $\prod_{j=1}^{n/l}F_j>1$ by~\eqref{eq:gammak in(0,1)}, which by~\eqref{eq:product of Fj determines shift} implies $\|y_{1+n/l}-v_{1+m/l}\|_m>t'$. This is enough to get~\eqref{eq:equivalent condition} as 
	if $e(P_{t'})\ge e(P_{t})$, apply Lemma~\ref{lemma: two polygons which spread with min smaller than max, then we have specific regions} to $(y_j)_{1\le j\le 1+n/l}$ and $(x_j(t')
	)_{1\le j\le 1+n/l}$ to conclude $y_j\in(v_{s(j)},x_j(t')]\subseteq (v_{s(j)},v_{1+s(j)})$ for each $2\le j\le 1+n/l$, implying $\|y_{1+n/l}-v_{1+m/l}\|_m\le\|x_{1+n/l}(t')-v_{1+m/l}\|_m=t'$, a contradiction.

	\underline{Case~2a:}
	If at least one of the first two conditions of~\eqref{eq:main theorem condition} is satisfied, then 	
	$n/l$ is odd and $m/l\equiv m/2\pmod2$.
	Hence
	by~\eqref{eq:prod_Fi}, $\prod_{j=1}^{n/l}F_j=\gamma_\kappa^{-1}F_{r}$, where $r=(1+n/l)/2$. 
	Note that $\symmetry(z_{r})=z_{r+1}$, thus 
	$Q_{r}=(m/l+1-s(r))-s(r)+1\equiv m/l\equiv m/2\pmod2$, implying
	$Q_r=\kappa\ge2$ by Proposition~\ref{prop: difference between edges for P0}, \eqref{eq:def_k} and~\eqref{eq:inequality kappa and Qj}.
	By Lemma~\ref{lem: characterisation for a=b},
	$a(z_j)-b(z_{j+1})=0$ if and only if $j=r$,  so using~\eqref{eq:keep_sign} and~\eqref{eq:yj-iii}, we get 
	$F_{r}=\gamma_\kappa$ by Corollary~\ref{cor:formula_shift_for_m_any}. 
	Thus, $\prod_{j=1}^{n/l}F_j=\gamma_\kappa^{-1}\gamma_\kappa=1$.
	
	\underline{Case~2b:} If the conditions of~\eqref{eq:main theorem condition} are not met, then $n/l$ is even or $n/l$ is odd and $m/l\equiv 1+m/2\pmod2$.
	If $n/l$ is even, then $	\prod_{j=1}^{n/l}F_j=\gamma_\kappa^{-1}$ from~\eqref{eq:prod_Fi}.
	If $n/l$ is odd, then
	by~\eqref{eq:prod_Fi} again, $\prod_{j=1}^{n/l}F_j=\gamma_\kappa^{-1}F_{r}$, $r=(1+n/l)/2$. In this case
	$Q_{r}\equiv m/l\equiv 1+m/2\pmod2$. 	
	By
	Corollary~\ref{cor:formula_shift_for_m_any} we get that 
	$\|x_{r}-y_{r}\|_m=\|x_{r+1}-y_{r+1}\|$, hence $F_{r}=1$, so $\prod_{j=1}^{n/l}F_j=\gamma_\kappa^{-1}$.
\end{proof}
Theorem~\ref{theorem:main} now allows us to deduce Corollary~\ref{cor: calcul alpha beta} which strengthens Corollary~\ref{cor:T alpha beta}. 
\begin{corollary}\label{cor: calcul alpha beta}
If $m,n$ are such that either $m\ge 6$ is even and $n\ge 3$, with $(n,m)\ne(3,8)$, or $m=4$ and $n$ is divisible by $4$, then
	$\myalpha(n,m)=e(P_0)$ and $\mybeta(n,m)=e(P_{\T{n,m}})$.
In all remaining cases, namely, when either $(n,m)=(3,8)$ or when $m=4$ and $n$ is not divisible by $4$, it holds that $\myalpha(n,m)=\mybeta(n,m)$.
\end{corollary}

\section{Generalised James and Sch\"affer constants in $\ell_p$} 
\label{sec.lp}
In this section we address the question about $n$-James and $n$-Sch\"affer constants in $\ell_p$ spaces. Note that cases $p\in\{1,\infty\}$ give the rectilinear norm which was completely described in Section~\ref{section-alpha=beta}.
We state and partly prove the following conjecture, which addresses the remaining cases. In this section we use $\|\cdot\|_p$ to denote the $\ell_p$ norm.
\begin{conjecture}\label{conj:lp}
	Let $X=(\R^2,\|\cdot\|_p)$ be a Minkowski plane, where $1<p<\infty$ and let
	$n\ge3$.
	Then $\myalpha(n,X)=\mybeta(n,X)$ if and only if $p=2$ or $n=6$.
\end{conjecture}
It is straightforward that under any of the conditions listed above $\myalpha(n,X)=\mybeta(n,X)$. This follows from 
the celebrated result~\cite[Proposition~34]{survery1Mink}  that in any Minkowski plane, any unit vector $x$ is contained in an equilateral hexagon whose side length is equal to $1$, based on finding a unit vector $y$ with $\|x-y\|=1$ and then letting $P=(x,y,y-x,-x,-y,x-y)$. 

We prove that  $\myalpha(n,X)\ne\mybeta(n,X)$ if $n\in\{4,8\}$ or $n$ is divisible by $4$ and $p$ is not an even integer.

\begin{theorem}\label{theorem: lp-norm n divisible by 4}
	Let $X=(\R^2,\|\cdot\|_p)$ be a Minkowski plane, where $1<p<\infty$ is not an even integer.
	If $n\ge4$ is divisible by $4$, then 
	$\myalpha(n,X)\ne\mybeta(n,X)$.
\end{theorem} 

To prove this theorem, we use that the unit ball of $\ell_p$ norm has a rotational symmetry of order $4$, hence by Theorem~\ref{theorem: rotational symmetry} it is enough to analyse the lengths of edges when connecting points $(x,y)$ and $(-y,x)$ with $n/4$ edges of equal length.

\begin{theorem}\label{thm:IFT} 
	Let $X=(\R^2,\|\cdot\|_p)$ be a Minkowski plane, where $1<p<\infty$. 
	Let $k\ge1$ and $z_0,z_1,\dots z_{k-1},z_k\in \partial B_X$ be the points in the first quadrant of the plane such that $z_0=(1,0)$ and $z_k=(0,1)$ be given by their coordinates, and $\|z_i-z_{i-1}\|_p$ is the same for all $1\le i\le k$. 
	
	Then there exists an open neighbourhood $U$ of $z_0$ 
	and a collection of real-analytic mappings $z_i(x,y)\colon U\to \partial B_X$, for all $1\le i\le k-1$, such that letting $z_0(x,y)=(x,y)$ and $z_k(x,y)=(-y,x)$ for every $(x,y)\in U$, we get that for all $1\le i\le k$ and every fixed $(x,y)\in U$ the norms $\|z_i(x,y)-z_{i-1}(x,y)\|_p$ are equal, and this common value $d_k(x,y)=\|z_i(x,y)-z_{i-1}(x,y)\|_p$ is also a real-analytic function $U\to\R$ of $(x,y)$.
\end{theorem}	
\begin{proof}
	Denote by $\rho(v)$ the function $\|v\|_p^p$, where $v\in\R^2$. In this proof we will either apply $\rho$ to vectors $v=(v_1,v_2)$ in the first quadrant, for which $\rho(v)=(v_1)^p+(v_2)^p$, or to differences $w-u=(w_1-u_1,w_2-u_2)$ for which we would know $w_1<u_1$ and $w_2>u_2$, so $\rho(w-u)=(u_1-w_1)^p+(w_2-u_2)^p$. In both cases $\rho$ is a real-analytic function at $v$ or at $w-u$, respectively.
	
	Let $(x,y)$ be free variables, put
	$Z_0=(x,y)$ and $Z_k=(-y,x)$; and let $2k-2$ coordinates of points in the $(k-1)$-tuple $Z=(Z_1,\dots,Z_{k-1})$ be dependent variables. Let the smooth functions 
	$\Phi_i$, $\Psi_i$, $1\le i\le k-1$ be defined as follows:
	\begin{align*}
		\Phi_i&=\|Z_i\|_p^p-1=\rho(Z_i)-1,\\
		\Psi_i&=\|Z_{i+1}-Z_i\|_p^p-\|Z_{i}-Z_{i-1}\|_p^p=\rho({Z_{i+1}-Z_i})-\rho({Z_{i}-Z_{i-1}}).
	\end{align*}	
	Then $\Phi_i=\Psi_i=0$ for all $1\le i\le k-1$ are the constraints that determine the position of the required $z_i(x,y)$. When $(x,y)=(1,0)$, then $z_i(1,0):=z_i$ form a solution to these $2k-2$ constraints. As explained above, $\Phi_i$ and $\Psi_i$ are real-analytic, as each $Z_i$ is in a small neighbourhood of $z_i$.
	
	To prove this theorem, we use the Implicit Function theorem for real-analytic functions, see~\cite[Theorem~2.3.5]{Krantz}, for which
	it is enough to show that the Jacobian matrix
	$D_{Z}(\Phi_1,\dots,\Phi_{k-1},\Psi_1,\dots,\Psi_{k-1})$ is invertible at  $Z=(z_1,\dots,z_{k-1})$.
	
	Let $z_i=((z_i)_1,(z_i)_2)$ be the coordinates of the initial solution and let $\lambda_i=(-\bigl((z_i)_2\bigr)^{p-1},\bigl((z_i)_1\bigr)^{p-1})$.
	Then 
	\begin{equation}\label{eq:direction-lambda}
		(\lambda_i)_1<0<(\lambda_i)_2.
	\end{equation}
	Note that the vector $\lambda_i$ is tangent to $\partial B_X=\{z:\rho(z)=1\}$ at $z_i$, that is, orthogonal to the gradient $\nabla_{z_i}\rho=p(\bigl((z_i)_1 \bigr)^{p-1},\bigl((z_i)_2 \bigr)^{p-1})$ as 
	\begin{equation}\label{eq:tangent}
		\nabla_{z_i}\rho\cdot\lambda_i=0.
	\end{equation}
	Assume a vector ${u}=({u}_1,\dots,{u}_{k-1})\in(\R^2)^{k-1}$ lies in the kernel of the Jacobian matrix, that is,  
	\begin{equation}\label{eq:jacobian}
		D_Z(\Phi_1,\dots,\Phi_{k-1},\Psi_1,\dots,\Psi_{k-1})|_{Z=(z_1,\dots,z_{k-1})}\cdot {u}=[0]_{2k-2}.
	\end{equation}
	Calculating the derivative of $\Phi_i$ at $Z=(z_1,\dots,z_{k-1})$, we get $\nabla_{z_i}\rho\cdot{u}_i=0$, 
	for each $1\le i\le k-1$, so
	using~\eqref{eq:tangent} and $\nabla_{z_i}\rho\ne0$, there exist $t_i\in\R$ such that
	\begin{equation}\label{eq:tangent_zi}
		{u}_i=t_i\lambda_i, \qquad
		1\le i\le k-1	
		.
	\end{equation}
	Introduce the following notation: $v_i=z_i-z_{i-1}$ and $\eta_i=\nabla_{v_i}\rho$, and note that
	\begin{equation}\label{eq:direction-eta}
		(v_i)_1<0<(v_i)_2,\qquad\text{and}\qquad  
		(\eta_i)_1<0<(\eta_i)_2,
	\end{equation}
	using that $\rho(v_i)=(-(v_i)_1)^p+((v_i)_2)^p$.	
	Note for future reference that~\eqref{eq:direction-lambda} and~\eqref{eq:direction-eta} imply that \begin{equation}\label{eq:aibi}
		a_i=\eta_i\cdot\lambda_i,\ b_i=\eta_{i+1}\cdot\lambda_i>0 \qquad 
		\text{for all} \qquad 
		1\le i\le k-1.
	\end{equation} 
	
	Calculating the derivative of $\Psi_i$ at $Z=(z_1,\dots,z_{k-1})$ and noting that $Z_0$ and $Z_k$ do not depend on dependent variables, we get for $1\le i\le k-1$
	\begin{equation*}
		\nabla_{v_{i+1}}\rho\cdot({u}_{i+1}-{u}_{i})-	
		\nabla_{v_i}\rho\cdot({u}_i-{u}_{i-1})=0,
	\end{equation*}
	where we let ${u}_0={u}_k=(0,0)$ to account for derivatives of $\Psi_1$ and $\Psi_k$.
	So we formally let $t_0=t_k=0$ to keep~\eqref{eq:tangent_zi} satisfied also for $i\in\{0,k\}$.
	Then all expressions, for all $1\le i\le k$,
	\begin{equation*}
		\nabla_{v_i}\rho\cdot({u}_i-{u}_{i-1})
		=\eta_i\cdot{u}_i-\eta_i\cdot{u}_{i-1}
		=t_i(\eta_i\cdot \lambda_i)
		-t_{i-1}(\eta_i\cdot \lambda_{i-1})
		=t_ia_i-t_{i-1}b_{i-1}
	\end{equation*}
	are equal to the same constant $c$.
	In particular, $c=t_1a_1$.
	Using~\eqref{eq:tangent_zi}, we may also assume without loss of generality, as both $u$ and $-u$ belong to the kernel of the Jacobian matrix and since $\lambda_1\ne0$, that $t_1\ge0$. If $t_1>0$ then $c=t_1a_1>0$, which implies $t_ia_i-t_{i-1}b_{i-1}=c>0$ for all $2\le i\le k$, and therefore $t_i>0$ for all $1\le i\le k$, a contradiction since $t_k=0$.
	
	Thus, $t_1=0$ which implies $c=t_1a_1=0$, so $t_ia_i=t_{i-1}b_{i-1}$ for all $2\le i\le k$, implying $t_i=0$ for all $0\le i\le k$. Thus, ${u}_i=(0,0)$ for all $1\le i\le k-1$ from~\eqref{eq:tangent_zi}, so the kernel of the Jacobian matrix is trivial.
\end{proof}
\begin{lemma}\label{lem:derivative}
	Let $X=(\R^2,\|\cdot\|_p)$ be a Minkowski plane, where $1<p<\infty$, and let $k\ge1$.
	Assume an open neighbourhood $U$ of $(1,0)$ is given by Theorem~\ref{thm:IFT} and the real-analytic function $d_k(x,y)$ is defined in $U$ as in the conclusion by Theorem~\ref{thm:IFT}. Then 
	$\frac{d}{dx}d_k(x,y)\Bigl|_{(1,0)\Bigr.}>0$.
\end{lemma}
\begin{proof}
	We will use notation from Theorem~\ref{thm:IFT} with $y=0$.	
	Let $Z_0(x)=(x,0)$ and $Z_k(x)=(0,x)$; for any $1\le i\le k-1$ let $Z_i(x)=Z_i(x,0)\in\partial B_X$ be such that all adjacent pairwise distances between $Z_i(x)$ are equal $d_k(x,0)$. Let $z_i=((z_i)_1,(z_i)_2)=Z_i(1)$, $\lambda_i=(-\bigl((z_i)_2\bigr)^{p-1},\bigl((z_i)_1\bigr)^{p-1})$, $v_i=z_i-z_{i-1}$,  $\rho(v)=\|v\|_p^p$ and $\eta_i=\nabla_{v_i}\rho$.
	Note that inequalities~\eqref{eq:direction-lambda}, \eqref{eq:direction-eta} and~\eqref{eq:aibi} are still satisfied for all $1\le i\le k-1$.

	Let $\Delta(x)=d_k(x,0)^p$. Then for any $1\le i\le k$, the value of $\rho(Z_i(x)-Z_{i-1}(x))$ is the same and equals $\Delta(x)$, so
	\begin{equation*}
		\Delta'(1)=
		\eta_i\cdot({u}_i-{u}_{i-1}),
		\qquad\text{for all }
		1\le i\le k,
	\end{equation*}
	where ${u}_i=Z_i'(1)$. Since $\rho(Z_i(x))\equiv1$ for any $1\le i\le k-1$, we get $\nabla_{z_i} \rho\cdot {u}_i=0$, so~\eqref{eq:tangent_zi} is satisfied for all $1\le i\le k-1$.
	Hence, using $u_i=t_i\lambda_i$ for $1\le i\le k-1$ and calculating separately 
	${u}_0=Z_0'(1)=(1,0)$ and ${u}_{k}=Z_k'(1)=(0,1)$, we get 	
	\begin{align}\nonumber
		\Delta'(1)&=
		\eta_i\cdot{u}_i-\eta_i\cdot{u}_{i-1}
		=t_i(\eta_i\cdot \lambda_i)
		-t_{i-1}(\eta_i\cdot \lambda_{i-1})
		=t_ia_i-t_{i-1}b_{i-1}, \quad\text{for }2\le i\le k-1;\\
		\label{eq:ti}
		\Delta'(1)&=
		\eta_1\cdot{u}_1-\eta_1\cdot{u}_0
		=t_1(\eta_1\cdot \lambda_1)
		-\eta_1 \cdot (1,0)
		=t_1a_1-(\eta_1)_1>t_1a_1;\\
		\nonumber
		\Delta'(1)&=
		\eta_k\cdot{u}_k -\eta_k\cdot{u}_{k-1}=
		\eta_k\cdot(0,1) -t_{k-1}(\eta_k\cdot\lambda_{k-1})=
		(\eta_k)_2-t_{k-1}b_{k-1}
		>-t_{k-1}b_{k-1},
	\end{align}
	using~\eqref{eq:direction-eta} for the last two inequalities.
	
	To prove that the horizontal derivative of $d_k(x,y)$ at $(1,0)$ is strictly positive, it is enough to show that $\Delta'(1)>0$, as $\Delta'(1)=pd_k(1,0)^{p-1}\frac{d}{dx}d_k(x,y)\Bigl|_{(1,0)}$ and $d_k(1,0)>0$.
	
	Assume $\Delta'(1)\le0$, then using~\eqref{eq:aibi} and $0\ge\Delta'(1)>t_1a_1$, get $t_1< 0$. Apply~\eqref{eq:aibi} and the first line of~\eqref{eq:ti} to get that $t_i< 0$ for all $2\le i\le k-1$, a contradiction with $0\ge\Delta'(1)>-t_{k-1}b_{k-1}$. 
\end{proof}

\begin{proof}[Proof of Theorem~\ref{theorem: lp-norm n divisible by 4}]
	Let $n=4k$.
	Let $U$ be an open neighbourhood of $(1,0)$ given by Theorem~\ref{thm:IFT} for this given $k\ge1$, so that the common value for the $\ell_p$-length $d_k(x,y)$ is real-analytic in $U$. 	
	For any $|t|\le1$, let $V(t)=((1-|t|^p)^{1/p},t)\in\partial B_X$. Let $\delta>0$ be such that $B_{2\delta}((1,0))\subset U$ and whenever $|t|<\delta$,
	\begin{equation}\label{eq:V(t)-expansion}
		V(t)=(1,t)-\frac{|t|^p}{p}(1,0)+\alpha(t)(1,0)\in B_{2\delta}((1,0)),
	\end{equation}
	where $\alpha(t)=O(|t|^{2p})$ at $t=0$.
	Note that $d_k(1,-t)=d_k(1,t)$ as $(1,-t)$ may be obtained as a reflection of $z_k=(-t,1)$ through the line $y=x$. Therefore, 
	the Taylor series expansion for the smooth real-analytic function $d_k(1,t)$ in powers of $t$ in a small neighbourhood of $0$ has only even powers:
	\begin{equation}\label{eq:even-powers}
		d_k(1,t)=\sum_{i=0}^\infty a_{2i}t^{2i}.	
	\end{equation}
	Similarly, using that $d_k(x,y)=d_k(x,-y)$ for any $(x,y)\in B_{2\delta}((1,0))$ with $y>0$ and differentiating with respect to the first component $x$ gives that $d_k^{x}(1,t)=\frac{d}{dx}d_k(x,y)$ is an even real-analytic function in $U$, so $d_k^x(x,y)(1,t)=d_k^x(1,0)+O(t^2)$.
	
	Fix any non-negative $\tau<\delta$, then $(1,\tau)\in B_{2\delta}((1,0))$, and so 
	the horizontal interval $[V(\tau),(1,\tau)]$ lies in $B_{2\delta}((1,0))$. Define $f(x)=d_k(x,\tau)$. Since $V(\tau)\in \partial B_X$ we have $e_{4k}(V(\tau))=d_k(V(\tau))=f(1-\frac{|\tau|^p}{p}+\alpha(\tau))$ using~\eqref{eq:V(t)-expansion}. Let 
	$\beta=-\frac{|\tau|^p}{p}+\alpha(\tau)$, then
	we can write
	\begin{equation}\label{eq:e4k}
		e_{4k}(V(\tau))-d_k(1,\tau)
		=f(1+\beta)-f(1)
		=\int_1^{1+\beta} f'(x)dx
		=\beta\int_0^1 f'(1+\beta s)ds
		.
	\end{equation}
	Note that $f\in C^\infty$, so in particular $f''$ is continuous, hence there is $L<\infty$ such that $|f''(\xi)|\le L$ for every $|\xi|\le2\delta$, implying, for any $s\in[0,1]$,
	\begin{equation*}
		\left|f'(1+ \beta s ) -f'(1)\right| 	
		\le
		L |\beta||s|\le L|\beta|.
	\end{equation*}
	Hence, using $|\alpha(\tau)|<|\tau|^p/p$ and $\beta=-\frac{|\tau|^p}{p}+\alpha(\tau)$, 
	\begin{equation*}
		\left| \int_0^1 f'(1+\beta s)ds -f'(1)\right|\le L|\beta|\le 2L \frac{|\tau|^p}{p},
	\end{equation*}	
	so 
	\begin{equation*}
		\beta \int_0^1 f'(1+\beta s)ds
		=-\frac{|\tau|^p}{p}f'(1)+o(|\tau|^p).
	\end{equation*}
	Together with~\eqref{eq:even-powers} and~\eqref{eq:e4k} this gives 
	\begin{equation*}
		e_{4k}(V(t))=d_k(1,t)
		-\frac{|t|^p}{p}d_x(1,0)+o(|t|^p)
		=
		\sum_{i=0}^\infty a_{2i}t^{2i}
		-\frac{|t|^p}{p}d_x(1,0)+o(|t|^p).
	\end{equation*}
	Recall from Lemma~\ref{lem:derivative} that  $d_x(1,0)>0$. 
	In case $a_{2i}=0$ for all $1\le i< p/2$, using that $p/2$ is not an integer by assumptions of Theorem~\ref{theorem: lp-norm n divisible by 4}, this implies that $e_{4k}(V(t))\approx a_0-\frac1pd_x(1,0)t^p$ for small $t>0$, so $e_{4k}(V(t))$ strictly decreases in a small neighbourhood of $0$; in case there exists $1\le i_0< p/2$ with $a_{2i_0}\ne0$, this implies that $e_{4k}(V(t))$ either strictly increases (if $a_{2i_0}>0$) or strictly decreases (if $a_{2i_0}<0$) in a small neighbourhood of $0$. In any case, $e_{4k}(V(t))$ is not a constant function.
\end{proof}
\begin{lemma}
	Let $X=(\R^2,\|\cdot\|_p)$ be a Minkowski plane, where $1<p<\infty$ and $p\ne2$. Then
	$\myalpha(4,X)\ne\mybeta(4,X)$.  Moreover, let 
	$e_{4}(z)$ denote the edge length of the equilateral quadrilateral inscribed in the unit sphere and containing 
	$z$. Let further $\phi_p(\alpha)$ be the unit vector with $\arg\phi_p(\alpha)=\alpha$,   for $\alpha\in[0,\pi/4]$. Then 
	$e_{4}(\phi_p(\alpha))|_{[0,\pi/4]}$ is an increasing function if $p>2$, and is a decreasing function if $1< p<2$. 
\end{lemma}	
\begin{proof}
	Assume $z=x+iy$ is a unit vector in the first quadrant, with $x>0,y\ge0$; then by Theorem~\ref{theorem: rotational symmetry} the next vertex of the equilateral quadrilateral containing $z$ is $z'=-y+ix$. Therefore, $e_{4}(z)^p=|x+y|^p+|x-y|^p=
	x^p((1+t)^p+(1-t)^p)$, where $t=y/x$. Note that $1+t^p=1/x^p$, so  
	$e_{4}(z)^p=\frac{(1+t)^p+(1-t)^p}{1+t^p}=:f(t)$. Since $f$ is continuous, it is enough to show that the restriction of $f(t)$ to $[0,1)$ is an increasing function when $p>2$, and is a decreasing function when 	$1<p<2$.
	Letting $q=p-1$, we get
	\[
	f'(t)\frac{(1+t^p)^2}p=
	(1+t)^q(1-t^q)-(1-t)^q
	(1+t^q).\]
	The statement about $f$ would then follow from the following inequalities: for all $t\in[0,1)$,
	\begin{equation}\label{eq:e4}
		\frac{1-t^q}{(1-t)^q}\ge1\ge\frac{1+t^q}{(1+t)^q},\text{ if }q>1,
		\quad\text{and}\quad 
		\frac{1-t^q}{(1-t)^q}\le1\le\frac{1+t^q}{(1+t)^q},\text{ if }0\le q<1.
	\end{equation}
	To verify~\eqref{eq:e4}, consider $f_1(t)=1-t^q-(1-t)^q$ and $f_2(t)=1+t^q-(1+t)^q$. 
	Note that
	$f_1(0)=f_1(1)=0$ and $f_1'(t)=q(-t^{q-1}+(1-t)^{q-1})$. This means that if $p-2=q-1>0$, then $f_1|_{[0,\frac12]}$ increases and $f_1|_{[\frac12,1]}$ decreases, meaning $f_1|_{[0,1]}\ge0$; if $-1<p-2=q-1<0$, then $f_1|_{[0,\frac12]}$ decreases and $f_1|_{[\frac12,1]}$ increases, implying $f_1|_{[0,1]}\le0$.
	For $f_2$, we use $f_2(0)=0$, together with $f_2'(t)<0$ if $p-2=q-1>0$ and $f_2'(t)>0$ if $p-2=q-1<0$, to get $f_2|_{[0,1]}\le0$ if $q>1$ and 
	$f_2|_{[0,1]}\ge0$ if $q<1$.	
\end{proof}

\begin{lemma}
	Let $X=(\R^2,\|\cdot\|_p)$ be a Minkowski plane, where $1<p<\infty$ and $p\ne2$.
	Then
	$\myalpha(8,X)\ne\mybeta(8,X)$.  
\end{lemma}

\begin{proof}

	Let $P$ denote the equilateral $8$-gon containing the vertices $z_0=(1,0)$ and $(2^{-1/p},2^{-1/p})$. Then its edge length can be found as
	\begin{equation}\label{eq:e8z0} 
		e_8(z_0)=((1-2^{-1/p})^p+1/2)^{1/p}.
	\end{equation}
	
	Consider now the equilateral $8$-gon $Q$ containing the vertices $\omega_0=(a,b)$, $(b,a)$ and $(a,-b)$, where 
	\begin{equation*}
		a=b\left(1+2^{1-1/p}\right)\quad\text{ and }\quad b=\dfrac{1}{(1+(1+2^{1-1/p})^p)^{1/p}}.
	\end{equation*}
	Then, 
	\begin{equation}\label{eq:e8om0}
		e_8(\omega_0)=\dfrac{2}{\left(1+(1+2^{1-1/p})^p\right)^{1/p}}. 
	\end{equation}
	We claim that $e_8(\omega)<e_8(z_0)$ whenever $p\ge4$. Indeed,  $2^{-1/p}>2^{-1/4}>\frac{3.2}4	>\frac{\sqrt{17}-1}{4}$ for $p\ge4$. Therefore, $2^{-1/p}>2/(1+2^{1-1/p})$. Hence, using~\eqref{eq:e8z0} and~\eqref{eq:e8om0},
	\begin{equation*}
		e_8(z_0)
		>2^{-1/p}>\dfrac{2}{1+2^{1-1/p}}>
\dfrac{2}{(1+(1+2^{1-1/p})^p)^{1/p}}=
		e_8(\omega_0).
	\end{equation*}
	Since there are no even integers in $(1,2)\cup(2,4)$, we conclude $\myalpha(8,X)\ne\mybeta(8,X)$ by Theorem~\ref{theorem: lp-norm n divisible by 4}.
\end{proof}

\bibliographystyle{plain}
\bibliography{bibliography}

\end{document}